\documentclass[11pt]{amsart}

\usepackage{amsfonts, amsmath, amssymb, amsthm, stmaryrd, color, enumerate, relsize}
\usepackage{url} 
\usepackage{here}
\usepackage{bbm}
\usepackage[all]{xy}
\usepackage{amscd}
\usepackage{graphicx}
\usepackage{array}
\usepackage{mathrsfs}

\usepackage{latexsym}
\usepackage{mathtools}
 \usepackage[new]{old-arrows}
\usepackage[colorlinks=true, linkcolor=blue]{hyperref}

\numberwithin{equation}{section}
\newtheorem{theorem}{Theorem}
\numberwithin{theorem}{section}
\newtheorem{lemma}[theorem]{Lemma}
\newtheorem{corollary}[theorem]{Corollary}
\newtheorem{proposition}[theorem]{Proposition}

\newtheorem{definition}[theorem]{Definition}

\newtheorem{hypothesis}[theorem]{Hypothesis}

\theoremstyle{definition}
\newtheorem{remark}[theorem]{Remark}

\author{Ryotaro Sakamoto}

\address{R.S.: Department of Mathematics\\University of Tsukuba\\1-1-1 Tennodai\\Tsukuba\\Ibaraki 305-8571\\Japan}
\email{rsakamoto@math.tsukuba.ac.jp}

\author{Masato Kurihara}

\address{M.K.: Department of Mathematics\\Keio University\\3-14-1 Hiyoshi\\ Kohoku-ku\\Yokohama\\Kanagawa 223-8522\\Japan}
\email{kurihara@math.keio.ac.jp}

\date{\today}

\begin{document}

\title[]{Rigidity of Euler systems}

\begin{abstract}
In this paper, we show that, under mild hypotheses,
the module of Euler systems for a general $p$-adic Galois
representation is free of rank 1 over an appropriate Iwasawa algebra. 
As an application, we describe the image of the homomorphism
from the module of Euler systems to the module of Kolyvagin systems
in terms of Tamagawa factors.
This result is closely related to refined non-vanishing
conjectures for Kolyvagin systems.
\end{abstract}

\maketitle

\section{Introduction}

Euler systems play a fundamental role in the study of the
arithmetic of Galois representations.
While the arithmetic applications of Euler systems have been
extensively studied, much less is known about the structure of
the module of Euler systems associated with a given Galois
representation.
In particular, it is natural to ask whether there exist
two essentially distinct Euler systems for a fixed
Galois representation and, more generally, how the
structure of the module of Euler systems can be described. 
The aim of this paper is to address these questions for general
$p$-adic Galois representations.

The first of these questions was already considered by
Coleman in the context of cyclotomic units.
Motivated by his earlier work on the archimedean
characterization of cyclotomic units \cite{Coleman1985},
Coleman formulated a conjecture on circular distributions. 
In terms of Euler systems, Coleman's conjecture predicts
that, up to torsion, every Euler system satisfying certain
congruence relations is a multiple of the Euler system
of cyclotomic units
(see Seo \cite{Seo2001,Seo2003} and Burns and Seo
\cite{BurnsSeo2021}).
A generalization of Coleman's conjecture to arbitrary
number fields was subsequently proposed by Burns, Daoud,
Sano and Seo \cite{BDSS}.
More recently, Bullach, Burns, Daoud and Seo \cite{BBDS}
formulated the Scarcity Conjecture, which predicts,
roughly speaking, that every Euler system for $\mathbb{G}_m$
over a number field satisfying certain auxiliary conditions
is a multiple of the Rubin--Stark Euler system.

The present work grew out of an attempt to understand
the results on the scarcity of Euler systems obtained by
Bullach, Burns, Daoud and Seo \cite{BBDS}
and Dasgupta, Kakde and Silliman \cite{DKS}
in their work on the equivariant Tamagawa number conjecture.
We show that, under mild hypotheses, the module of Euler
systems of a suitable rank for a general $p$-adic Galois
representation is free of rank 1 over an appropriate
Iwasawa algebra.
In other words, there exists an Euler system from which
every Euler system of the same rank can be obtained
by multiplication by a unique element of the Iwasawa algebra.
We refer to this property as the rigidity of Euler systems rather than their scarcity. 
Moreover, we describe the module of Euler systems explicitly
in terms of the determinant modules associated with
global Galois cohomology.
As an application, we determine the image of the Kolyvagin
derivative homomorphism in terms of local Tamagawa factors.

\subsection{Main results}

Let $p$ be an odd prime number and let $\mathcal{O}$ be
the ring of integers of a finite extension of
$\mathbb{Q}_p$ with uniformizer $\pi$.
Let $k$ be a number field and let $T$ be a finitely
generated free $\mathcal{O}$-module endowed with a
continuous action of $G_k$ that is unramified outside
a finite set of primes.
Fix a finite set $S$ of primes of $k$ containing all
primes above $p$ and all primes at which $T$ is ramified. 
Let $k_\infty/k$ be a multiple $\mathbb{Z}_p$-extension
in which no prime of $k$ splits completely.
Let $\mathcal{K}$ be the maximal pro-$p$ abelian extension
of $k$ unramified at all primes in $S$, and let $\Omega$ denote the set of all finite extensions of $k$ contained in $\mathcal{K}$.
For each $K\in\Omega$, put
\[
S_K:=S\cup S_{\mathrm{ram}}(K/k),\qquad
\Lambda_K:=\mathcal{O}[[\operatorname{Gal}(k_\infty K/k)]], \qquad \mathbb{T}_K:=T\otimes_{\mathcal{O}}\Lambda_K^\iota, 
\]
where $\iota$ denotes the involution of $\Lambda_K$
induced by inversion on $\operatorname{Gal}(k_\infty K/k)$.
We also put $\Lambda_{\mathcal{K}}
:=\mathcal{O}[[\operatorname{Gal}(k_\infty\mathcal{K}/k)]]$. 
For a nonnegative integer $s$, let $\operatorname{ES}_{s}(T)$ be the module of   Euler systems of rank $s$ for $T$. 
We refer to Definition \ref{def:euler_system} for the 
definition of Euler systems. 
The set $\operatorname{ES}_{s}(T)$ is naturally
endowed with the structure of a $\Lambda_{\mathcal{K}}$-module. 
Following the approach of Burns and Sano
\cite{BurnsSano2021}, we consider the inverse limit of determinant modules: 
\[
\Delta_{\mathcal{K}}(T)
:=
\varprojlim_{K\in\Omega}
{\det}_{\Lambda_K}^{-1}
{\mathbf{R}\Gamma}(G_{k,S_K},\mathbb{T}_K).
\]
The $\Lambda_{\mathcal{K}}$-module $\Delta_{\mathcal{K}}(T)$ is free of rank 1. 
Put 
\[
r:=-\chi({\mathbf{R}\Gamma}(G_{k,S},T))
=\sum_{v\mid\infty}
\operatorname{rank}_{\mathcal{O}}
H^0(G_{k_v},T^*(1)), 
\]
where the second equality follows from the global Euler characteristic formula.  

If $\operatorname{rank}_{\mathbb{Z}_{p}} \operatorname{Gal}(k_{\infty}/k) \geq 2$ or $H^0(G_{k}, T/\pi T) = 0$, then there is a canonical
$\Lambda_{\mathcal{K}}$-homomorphism
\[
\mathcal{E}\colon
\Delta_{\mathcal{K}}(T)\to\mathrm{ES}_r(T). 
\]
For each prime ${\mathfrak{q}}$ of $k$, let
$P_{\mathfrak{q}}(X)\in{\mathcal{O}}[X]$ denote the Frobenius polynomial of $T$ at ${\mathfrak{q}}$.
We put
\[
F_T:=\prod_{{\mathfrak{q}}\in S\setminus S_{\mathrm{ram}}(k_\infty/k)}
P_{\mathfrak{q}}(\mathrm{Fr}_{\mathfrak{q}}^{-1})\in\Lambda_{\mathcal{K}}.
\]
We now state our  main result.
The precise formulations of the hypotheses appearing
in the statement are given in Sections \ref{sec:galois-cohomology}, \ref{sec:euler-systems}, and \ref{sec:without_mu}.

\begin{theorem}[{Theorems~\ref{thm:structure_of_the_module_of_euler_systems}
and~\ref{mu:thm:structure}}]\label{intro:main}
Suppose that $r>0$ and that one of the following holds: 
\begin{itemize}
\item[(i)] Hypotheses \ref{hyp_k_infty},
\ref{hyp_V_infty}, \ref{hyp_red}, \ref{hyp_tors}
and~\ref{hyp_mu=0} hold.

\item[(ii)] Hypotheses \ref{hyp_tors}
and~\ref{mu:hyp:arithmetic} hold, and $T[1/p]$ is irreducible as a $G_{k_\infty}$-module. 
\end{itemize}
Then $\mathrm{ES}_r(T)$ is free of rank 1 over
$\Lambda_{\mathcal{K}}$.
Moreover, one has
\[
\mathcal{E}(\Delta_{\mathcal{K}}(T))
=
F_T\cdot\mathrm{ES}_r(T).
\]
\end{theorem}

We briefly outline the proof of Theorem~\ref{intro:main}. 
In Section~\ref{sec:euler-systems}, we prove Theorem~\ref{intro:main}(i) by refining and generalizing the arguments of \cite{Sakamoto2022}, where the structure of modules of Euler systems was studied. 

First, we establish a rank reduction argument for higher rank Euler systems in a general setting (see Section~\ref{sec:reduction}). 
The idea of rank reduction goes back to Rubin \cite[\S6]{Rubin1996} and Perrin-Riou \cite[\S1.2.3]{Perrin-Riou1998} and was subsequently developed by B\"uy\"ukboduk \cite{Buyukboduk2009a,Buyukboduk2009b,Buyukboduk2010}.
The key new ingredient in our approach is the observation that, under Hypothesis~\ref{hyp_red}, the natural homomorphism
\[
\varprojlim_{L\in\Omega}
\operatorname{Hom}_{\Lambda_L}
(H^1(G_{k,S_L},\mathbb{T}_L),\Lambda_L)
\to 
\operatorname{Hom}_{\Lambda_K}
(H^1(G_{k,S_K},\mathbb{T}_K),\Lambda_K)
\]
has pseudo-null cokernel for every $K\in\Omega$
(see Propositions~\ref{prop:res_split} and~\ref{prop:multivariable_dual_lifting}).
This allows us to deduce the Euler system bound for arbitrary positive rank from the rank-one case treated in \cite{rubinbook} under essentially the same hypotheses (see Proposition~\ref{prop:euler_system_bound}).

Next, in Section~\ref{sec:det}, we show that a generator of $\operatorname{im}(\mathcal{E})$ captures the $0$-th Fitting ideal of $H^2(G_{k,S_K},\mathbb{T}_K)$ for every $K\in\Omega$ (see Proposition~\ref{prop:determinant_euler_system_controls_H^2} for details).
From this, we deduce the inclusion $\mathcal{E}(\Delta_{\mathcal{K}}(T)) \subset F_T \cdot \mathrm{ES}_r(T)$ (see Proposition~\ref{prop:existence_of_primitive_euler_system}).

With these preparations in place, we prove Theorem~\ref{intro:main}(i). 
Take an Euler system $e = (e_K)_{K\in\Omega} \in \operatorname{ES}_r(T)$ such that $F_Te \cdot \Lambda_{{\mathcal{K}}} = \mathcal{E}(\Delta_{{\mathcal{K}}}(T))$. 
Combining the higher rank Euler system bound (Proposition~\ref{prop:euler_system_bound}) with the fact that $F_T e_K$
captures the $0$-th Fitting ideal of $H^2(G_{k,S_K},\mathbb{T}_K)$ (Proposition~\ref{prop:determinant_euler_system_controls_H^2}),
we deduce that, for any $(c_K)_{K\in\Omega}\in\mathrm{ES}_r(T)$
and any $K\in\Omega$, there exists $\alpha_K\in \operatorname{Quot}(\Lambda_K)$ such that
\[
c_K=\alpha_K e_K
\qquad\text{and}\qquad
\mathfrak{a}\alpha_K\subset\Lambda_K[1/p],
\]
where $\mathfrak{a} := \varprojlim_{K \in \Omega}\prod_{\mathfrak{q} \in S_{\operatorname{ram}}(k_{\infty}/k)}\operatorname{Fitt}_{\Lambda_{K}}^{0}(H^2(G_{k_{\mathfrak{q}}}, \mathbb{T}_{K})) \subset \Lambda_{\mathcal{K}}$. 
Using Hypothesis~\ref{hyp_mu=0}, we further deduce that
$\mathfrak{a}\alpha_K \subset \Lambda_K$.
Since  $\operatorname{Hom}_{\Lambda_{\mathcal{K}}}
(\operatorname{Hom}_{\Lambda_{\mathcal{K}}}
(\mathfrak{a},\Lambda_{\mathcal{K}}),\Lambda_{\mathcal{K}})
=\Lambda_{\mathcal{K}}$ (see Lemma~\ref{lem:local_dual}), it follows that $\alpha_K\in\Lambda_K$ for every $K\in\Omega$, and hence $\mathrm{ES}_r(T)=\Lambda_{\mathcal{K}}e\cong\Lambda_{\mathcal{K}}$.

The proof of Theorem~\ref{intro:main}(ii) is given in Section~\ref{sec:without_mu} (see Theorem \ref{mu:thm:structure}).
The main difference from Theorem~\ref{intro:main}(i) is that Hypothesis~\ref{hyp_mu=0} is not required.
In the proof of Theorem~\ref{intro:main}(i), we used Hypothesis~\ref{hyp_mu=0} to deduce that $\mathfrak{a}\alpha_K \subset \Lambda_K$.
The key to the proof of Theorem~\ref{intro:main}(ii) is to establish this inclusion under Hypothesis~\ref{mu:hyp:arithmetic} using the theory of Kolyvagin systems.
The arguments in Section~\ref{sec:without_mu} were inspired by the work of Bullach and Burns
\cite[\S\S6--8]{BullachBurns2026}, who developed a theory of
Euler and Kolyvagin systems in the setting of Nekov\'a\v{r}'s
Selmer complexes.

\subsection{Applications}

As an application of Theorem~\ref{intro:main}, we obtain,
for example, the following results.

\begin{theorem}[{Corollary \ref{cor:char-mu}}]
Let $k$ be a CM field which is abelian over $\mathbb{Q}$ and let $k_\infty$ be the compositum of all ${\mathbb{Z}}_p$-extensions of $k$. 
Suppose that $T = {\mathbb{Z}}_p(1)$. 
\begin{itemize}
    \item[(1)] One has $r = [k:\mathbb{Q}]/2$, and the $\Lambda_{\mathcal{K}}$-module $\mathrm{ES}_r({\mathbb{Z}}_p(1))$ is free of rank 1.
    \item[(2)] If $S = \{{\mathfrak{p}} \mid p\}$, then $\mathcal{E} \colon \Delta_{{\mathcal{K}}}(\mathbb{Z}_{p}(1)) \stackrel{\sim}{\to} \mathrm{ES}_r({\mathbb{Z}}_p(1))$ is an isomorphism. 
\end{itemize}
\end{theorem}

\begin{theorem}[{Corollary \ref{cor:elliptic-wmu}, Remark \ref{rem:basis-elliptic}}]\label{intro:thm:elliptic}
Let $E$ be an elliptic curve over $\mathbb{Q}$ satisfying   $\mathrm{SL}_2(\mathbb{Z}_p) \subset \operatorname{im}(G_{\mathbb{Q}} \to \operatorname{Aut}(T_{p}(E)))$. 
Let $k=\mathbb{Q}$ and let $\mathbb{Q}_\infty/\mathbb{Q}$ be the cyclotomic
$\mathbb{Z}_p$-extension. 
Then 
\begin{itemize}
    \item[(1)] The $\Lambda_{\mathcal{K}}$-module $\mathrm{ES}_1(T_p(E))$ is free of rank 1. 
    \item[(2)] Let $c^{\mathrm{Kato}} = (c^{\mathrm{Kato}}_K)_{K\in\Omega}$
denote Kato's Euler system, where $c^{\mathrm{Kato}}_K$
interpolates $(S_{\mathrm{ram}}(K/\mathbb{Q})\cup\{p\})$-imprimitive
$L$-values for each $K\in\Omega$.
Then the Iwasawa main conjecture for $E/\mathbb{Q}_\infty$ implies that
$c^{\mathrm{Kato}}$ is a basis of $\operatorname{ES}_1(T_p(E))$. 
\end{itemize}
\end{theorem}

We next describe an application of Theorem~\ref{intro:main} to the theory of Kolyvagin systems. 
Let $\mathcal{F}_{\mathrm{can}}$ denote the canonical
Selmer structure on $T$ in the sense of Mazur and
Rubin \cite{MRkoly}.
If $r>0$ and Hypothesis~\ref{mu:hyp:arithmetic} holds, the theory
of higher rank Euler, Kolyvagin and Stark systems
developed in \cite{BSSgeneral}, together with the
character-twisting argument in this paper, gives
a homomorphism
\[
\mathcal{D}\colon
\mathrm{ES}_r(T)\to
\mathrm{KS}_r(T,\mathcal{F}_{\mathrm{can}}).
\]
We define the Tamagawa ideal of $T$ by
\[
\operatorname{Tam}(T):= \prod_{{\mathfrak{q}}}
\mathrm{Fitt}_{{\mathcal{O}}}^0
\bigl(
H^1(I_{\mathfrak{q}},T^*(1))_{\mathrm{tors}}^{\mathrm{Fr}_{\mathfrak{q}}=1}
\bigr).
\]

\begin{theorem}[{Theorem~\ref{thm:Kolyvagin_derivative_image}}]\label{intro:derivative-image}
Suppose that 
\begin{itemize}
    \item $r>0$, 
    \item $T[1/p]$ is irreducible as a
$G_{k_\infty}$-module, 
\item  Hypotheses   \ref{hyp_tors} and \ref{mu:hyp:arithmetic} hold. 
\end{itemize}
If $H^2(G_{k_{\mathfrak{q}}},T)$ is finite for every prime $\mathfrak{q}\in S$, then
\[
\operatorname{im}(
\mathcal{D}\colon\mathrm{ES}_r(T)
\to\mathrm{KS}_r(T,\mathcal{F}_{\mathrm{can}})) = \prod_{\mathfrak{q}\in S_{\mathrm{ram}}(k_{\infty}/k)}P_{\mathfrak{q}}(1) \cdot \operatorname{Tam}(T)\cdot\mathrm{KS}_r(T,\mathcal{F}_{\mathrm{can}}).
\]
\end{theorem}

In their study of refined non-vanishing conjectures for
Kolyvagin systems, Burungale, Castella, Grossi and Skinner
\cite{BCGS2026}, and subsequently Castella and Sano
\cite{CastellaSano2026}, established, for an elliptic curve $E$
over $\mathbb{Q}$, precise relations between the divisibility
of Kato's Kolyvagin system for $E$, the Tamagawa numbers of $E$,
and the validity of the Iwasawa main conjecture for $E/\mathbb{Q}_\infty$.
Theorem~\ref{intro:derivative-image}
gives an alternative proof of their formulas for the
divisibility index of Kato's Kolyvagin system and,
more generally, extends the relation between divisibility
and Tamagawa factors to the setting of general $p$-adic
Galois representations.

To explain how these results follow from
Theorem~\ref{intro:derivative-image}, take $k=\mathbb{Q}$ and $T=T_p(E)$ and suppose that the
hypotheses of Theorem~\ref{intro:derivative-image} are satisfied. 
We deduce from the Iwasawa main conjecture for $E/\mathbb{Q}_\infty$ and 
Theorem~\ref{intro:thm:elliptic}(2) that
Kato's Euler system $c^{\mathrm{Kato}}$ is a basis of
$\mathrm{ES}_1(T)$ over $\Lambda_{\mathcal{K}}$.
Hence, Theorem~\ref{intro:derivative-image} gives
\[
\mathbb{Z}_p\cdot\mathcal{D}(c^{\mathrm{Kato}})
=
P_p(1)\operatorname{Tam}(T_p(E))\cdot\mathrm{KS}_1(T_p(E)).
\]
For the Tate module of an elliptic curve,
the ideal $P_p(1)\operatorname{Tam}(T_p(E))$ is given by
\[
P_p(1)\operatorname{Tam}(T_p(E))
=
\biggl(
\#E(\mathbb{Q}_p)[p^\infty]
\prod_{\substack{\ell\mid N_{E}\\ \ell\ne p}}c_\ell(E)
\biggr)\mathbb{Z}_p,
\]
where $N_{E}$ denotes the conductor of $E$ and
$c_\ell(E)$ denotes its Tamagawa number at $\ell$.
Hence the formula for the divisibility index of
Kato's Kolyvagin system agrees with the formula in
\cite[Remark~3.3.4]{BCGS2026} and
\cite[(2.16) and (2.17)]{CastellaSano2026}.

\subsection*{Acknowledgment}
M.K. was supported by JSPS KAKENHI Grant Number JP26K06731.
R.S. was supported by JSPS KAKENHI Grant Number JP24K16886.  

\subsection*{Declaration of AI use}
During the preparation of this paper, the authors used ChatGPT
to assist with language editing and to improve the clarity of the
mathematical exposition.

\section{Preliminaries}\label{section:algebraic_preliminaries}

\subsection{Exterior biduals}
For any Noetherian ring $R$ and any $R$-module $M$, we write  $M^*$ for the $R$-dual of $M$; 
\[
M^{*} := \operatorname{Hom}_{R}(M,R).
\]
For any integer $s \geq 0$, we define the $s$-th exterior bidual of $M$ by
\[
\bigcap^{s}_{R}M := \left(\bigwedge^{s}_{R}M^{*}\right)^{*}. 
\]
The pairing $\bigwedge^{s}_{R}M  \otimes \bigwedge^{s}_{R}M^* \to R$ given by $(x_1 \wedge \cdots \wedge x_s) \otimes (f_1 \wedge \cdots \wedge f_s) \mapsto \det(f_{i}(x_{j}))_{i,j}$ induces 
 a canonical $R$-homomorphism 
\[
\bigwedge^{s}_{R}M  \to \bigcap^{s}_{R}M. 
\]
If $s > 0$, then any $R$-homomorphism $f \colon M_1 \to M_2$ induces an $R$-homomorphism $f^{(s)} \colon \bigwedge^s_R M_1 \to M_2 \otimes_R \bigwedge^{s-1}_R M_1$ defined by 
\[
f^{(s)} \colon m_1 \wedge \cdots \wedge m_s \mapsto \sum_{i=1}^s (-1)^{i-1}f(m_i) \otimes m_1 \wedge \cdots \wedge m_{i-1} \wedge m_{i+1} \wedge \cdots \wedge m_s. 
\]
Moreover, if $M_1$ is a finitely generated  $R$-module and $M_2$ is a finitely generated flat $R$-module, then 
the $R$-homomorphism 
\[
M_2^* \otimes_R \bigwedge^{s-1}_{R} M_1^* \to \bigwedge^{s}_{R} M_1^*; \quad x \otimes y_1 \wedge \cdots \wedge y_{s-1} \mapsto (x\circ f) \wedge y_1 \wedge \cdots \wedge y_{s-1}
\]
induces an $R$-homomorphism 
\[
f^{(s)} \colon \bigcap^{s}_{R}M_1 \to M_2^{**} \otimes_R \bigcap^{s-1}_{R} M_1 
\]
since $(M_2^* \otimes_R {\bigwedge}^{s-1}_{R} M_1^*)^* \stackrel{\sim}{\gets}  M_2^{**} \otimes_R {\bigcap}^{s-1}_{R} M_1$. 
Naturality of evaluation gives a commutative diagram: 
\begin{align*}
\xymatrix{
\bigwedge^{s}_{R}M_1 \ar[r]^-{f^{(s)}} \ar[d] & M_2 \otimes_R \bigwedge^{s-1}_{R} M_1 \ar[d]
\\
\bigcap^{s}_{R}M_1 \ar[r]^-{f^{(s)}} & M_2^{**} \otimes_R \bigcap^{s-1}_{R} M_1. 
} 
\end{align*}

\begin{proposition}\label{prop:determinant_to_exterior_bidual}
Suppose that $R$ satisfies Serre's condition (S$_2$) and condition (G$_1$) in \cite[Definition B.1]{sakamoto23}; that is, $R_{{\mathfrak{r}}}$ is Gorenstein for every prime ideal ${\mathfrak{r}}$ of $R$ with $\mathrm{height}({\mathfrak{r}}) \le 1$. 
Let 
    \[
  f \colon F_1 \to F_2 
    \]
    be an $R$-homomorphism between finitely generated projective $R$-modules. 
\begin{itemize}
\item[(1)] For any positive integer $s>0$, there exists a canonical $R$-isomorphism 
\[
\bigcap^{s}_R \ker(f) \stackrel{\sim}{\to} \ker\left(f^{(s)} \colon \bigwedge^{s}_R F_1 \to F_2 \otimes_R \bigwedge^{s-1}_R F_1\right). 
\]
In particular, for any homomorphism $R \to S$ of Noetherian rings satisfying (G$_1$) and (S$_2$), we have a canonical $R$-homomorphism 
\[
\bigcap^{s}_R \ker(f) \to \bigcap^{s}_S \ker(f \otimes_R S). 
\]
\item[(2)] 
Suppose that $F_1$ and $F_2$ are free $R$-modules of  ranks $r_1$ and $r_2$, respectively.  
If $r_1 \geq r_2$, then there exists a canonical $R$-homomorphism 
\[
z(f) \colon \det(F_1) \otimes_R \det(F_2^*) \to \bigcap^{r_1 - r_2}_R \ker(f). 
\]
Moreover, if $d$ generates $\mathrm{im}(z(f))$, then 
\[
\mathrm{Fitt}^0_R(\mathrm{coker}(f)) \subset d\left(\bigwedge^{r_1-r_2}_R \ker(f)^*\right)
\]
and the quotient  $d(\bigwedge^{r_1-r_2}_R \ker(f)^*)/\mathrm{Fitt}^0(\mathrm{coker}(f))$ is a pseudo-null $R$-module. 
\item[(3)] Suppose that $F_1$ and $F_2$ are free $R$-modules of  ranks $r_1$ and $r_2$, respectively.  If $r_{1} \geq r_{2}$, then we have 
\[
\operatorname{Fitt}_R^0(\operatorname{coker}(f))\bigcap^{r_1 - r_2}_R \ker(f) \subset \operatorname{im}(z(f)).
\]
\end{itemize}

\end{proposition}
\begin{proof}
    Assertion (1) is proved in \cite[Lemma B.6]{sakamoto23}. 
    Suppose that $F_1$ and $F_2$ are free $R$-modules of  ranks $r_1$ and $r_2$, respectively, and that $r_1 \geq r_2$. 
    When $r_{2}>0$, 
    for any element $x \otimes y_1 \wedge \cdots \wedge y_{r_2} \in  \det(F_1) \otimes_R \det(F_2^*)$, we define 
    \[
    z(f)(x \otimes y_1 \wedge \cdots \wedge y_{r_2} ) := (y_{r_2} \circ f)^{(r_1-r_2+1)} \circ \cdots \circ (y_1 \circ f)^{(r_1)}(x) \in \bigwedge^{r_1 - r_2}_R F_1. 
    \]
    For $r_2=0$, put $z(f)(x):=x$. 
    If $r_1=r_2$, then $z(f)(x\otimes y)=y((\det f)(x))$. 
    Hence $\operatorname{im}(z(f))=\operatorname{Fitt}_R^0(\operatorname{coker}(f))$, proving (2) and (3) since $\bigcap_R^0\ker(f)=R$.
    Assume $r_1>r_2$.
    When $r_2>0$, since $(y_1 \circ f) \wedge \cdots \wedge (y_{r_2} \circ f) \wedge (y \circ f) = 0$ for any element $y \in F_2^*$, it follows that
\[
f^{(r_1-r_2)} \circ z(f) = 0.
\]
Hence, assertion (1) induces an $R$-homomorphism
\[
z(f) \colon \det(F_1) \otimes_R \det(F_2^*) 
\to \bigcap^{r_1 - r_2}_R \ker(f).
\]
   Take a generator $d$ of the image $\mathrm{im}(z(f))$. By construction, we have 
   \[
   d\left(\bigwedge^{r_1-r_2}_R F_1^*\right) = \mathrm{Fitt}^0_R(\mathrm{coker}(f)). 
   \]
   Hence     
   \[
\mathrm{Fitt}^0_R(\mathrm{coker}(f)) \subset d\left(\bigwedge^{r_1-r_2}_R \ker(f)^*\right). 
\]
By definition, there exists an exact sequence of $R$-modules 
    \[
    F_1^* \to \ker(f)^* \to \mathrm{Ext}_R^2(\mathrm{coker}(f), R) \to 0. 
    \] 
Since $R_{{\mathfrak{r}}}$ is Gorenstein for any height-one prime ideal ${\mathfrak{r}}$ of $R$ by condition (G$_1$), it follows that $\mathrm{Ext}_R^2(\mathrm{coker}(f), R)$ is a pseudo-null $R$-module. Consequently, the cokernel of the $R$-homomorphism 
$\bigwedge^{r_1-r_2}_R F_1^*  \to  \bigwedge^{r_1-r_2}_R \ker(f)^*$ 
is also pseudo-null. In particular, the quotient 
\[
d\left(\bigwedge^{r_1-r_2}_R \ker(f)^*\right) \bigg/ \mathrm{Fitt}^0(\mathrm{coker}(f))
\]
is a pseudo-null $R$-module. 

Let us prove assertion (3). 
Let $x_1,\ldots,x_{r_1}$ be a  basis of $F_1$ and
let $y_1,\ldots,y_{r_2}$ be a  basis of $F_2^*$. 
For any subset $J\subset\{1,\ldots,r_1\}$ of cardinality $r_2$, write
\[
x_J := \bigwedge_{j\in J}x_j,\qquad
\Delta_J := ((y_{1} \circ f)\wedge\cdots\wedge
(y_{r_2} \circ f))(x_J).
\]
Then for any $x\in\bigcap_R^{r_1-r_2}\ker(f)$, claim (1) implies that  
$\Delta_J x = \pm z(f)((x \wedge x_J)\otimes(y_1\wedge\cdots\wedge y_{r_2}))  \in \operatorname{im}(z(f))$.  
Since $\operatorname{Fitt}_R^0(\operatorname{coker}(f))$ is generated by $\Delta_J$ for $J \subset\{1,\ldots,r_1\}$ with $\#J = r_2$, the assertion follows.
\end{proof}

\subsection{Characteristic ideal}

In this section, we recall the definition of characteristic ideals
and some of their properties that will be used later.
Characteristic ideals over general Noetherian rings are defined
in \cite[Appendix~C]{sakamoto23}, where several of their
properties are also established. 

Let $R$ be a Noetherian ring and $M$ a finitely generated $R$-module.
Consider an exact sequence of $R$-modules
\[
0 \to N \to R^{s} \to M \to 0, \qquad (s \geq 1).
\]
Define the characteristic ideal ${\operatorname{Char}}_{R}(M)$ of $M$ by 
\[
{\operatorname{Char}}_{R}(M) := {\rm im}\left({\bigcap}_{R}^{s}N \to {\bigcap}_{R}^{s}R^{s} = R \right). 
\]
The characteristic ideal is independent of the chosen presentation $0 \to N \to R^s \to M \to 0$ (see \cite[Remark~C.5]{sakamoto23}).

\begin{proposition}\label{prop:char}
Suppose that $R$ satisfies Serre's condition (S$_2$) and condition (G$_0$); that is, $R_{{\mathfrak{r}}}$ is Gorenstein for every minimal prime ideal ${\mathfrak{r}}$ of $R$. 
    \begin{itemize}
        \item[(1)] The characteristic ideal ${\operatorname{Char}}_{R}(M)$ is reflexive, that is, ${\operatorname{Char}}_{R}(M)  \stackrel{\sim}{\to} {\operatorname{Char}}_{R}(M)^{**}$. 
        \item[(2)] If $M$ is pseudo-isomorphic to an $R$-module $N$, then  ${\operatorname{Char}}_{R}(M) = {\operatorname{Char}}_{R}(N)$. 
        \item[(3)] One has ${\operatorname{Fitt}}_{R}^{0}(M) \subset {\operatorname{Char}}_{R}(M)$. 
    \end{itemize}
\end{proposition}
\begin{proof}
    Assertion (1) follows from \cite[Proposition~C.10]{sakamoto23}. 
    Assertion (2) follows from \cite[Remark~C.12(i)]{sakamoto23}. 
     Assertion (3) follows from \cite[Proposition~C.7(i)]{sakamoto23}. 
\end{proof}

\begin{lemma}\label{lem:bidualeq}
Suppose that $R$ satisfies Serre's condition (S$_2$) and condition (G$_0$). 
Let $I$ and $J$ be ideals of $R$. If $IR_{{\mathfrak{r}}} \subset JR_{{\mathfrak{r}}}$ for every prime ideal ${\mathfrak{r}}$ of $R$ with $\mathrm{height}({\mathfrak{r}}) \leq 1$, then  $I^{**} \subset J^{**}$. 
\end{lemma}
\begin{proof}
    This is \cite[Lemma~C.11]{sakamoto23}. 
\end{proof}

\section{Galois cohomology} \label{sec:galois-cohomology}

\subsection{Settings}

For any field $F$, we fix a separable closure $\overline{F}$ of $F$ and denote by
\[
G_{F} := \operatorname{Gal}(\overline{F}/F)
\]
the absolute Galois group of $F$.
Let $k$ be a number field, and fix a finite set $S$ of  primes of $k$ such that $S_{p}(k) \subset S$, where $S_{p}(k)$ denotes the set of primes of $k$ lying above $p$. 
For any algebraic extension $K/k$, we denote by $S_{\mathrm{ram}}(K/k)$ the set of primes at which $K/k$ is ramified.

Let ${\mathcal{O}}$ be the ring of integers of a finite extension of ${\mathbb{Q}}_p$, with uniformizer $\pi$ and residue characteristic $p>2$. 
Let $T$ be a finitely generated free ${\mathcal{O}}$-module endowed with a continuous action of $G_{k,S}$. 
Here $G_{k,S}$ denotes the Galois group of the maximal extension of $k$
unramified outside $S$ and all the archimedean places of $k$. 

Let $k_{\infty}/k$ be a multiple ${\mathbb{Z}}_p$-extension such that no prime of $k$ splits completely in $k_{\infty}$. 
Let ${\mathcal{K}} \subset \overline{k}$ denote the maximal pro-$p$ abelian extension
of $k$ that is unramified at all primes in $S$ and at all the archimedean
places of $k$. 
Define the set of fields 
\[
\Omega := \{ K \mid k \subset K \subset {\mathcal{K}}, \, [K : k] < \infty \}.
\]
For each field $K \in \Omega$, we set
\[
S_{K} := S \cup S_{\rm ram}(K/k),
\qquad
\Lambda_{K} := {\mathcal{O}}[[\operatorname{Gal}(k_{\infty}K/k)]]. 
\]
Since $\operatorname{Gal}(k_{\infty}/k)$ is a free ${\mathbb{Z}}_p$-module, there exists a non-canonical isomorphism 
\begin{align}\label{eq:isom_coeff_ring_K}
\Lambda_{K} \cong \Lambda_k[\Delta_K], \qquad \Delta_K := \operatorname{Gal}(k_\infty K/k_\infty).    
\end{align}
Let $\iota \colon \Lambda_K \stackrel{\sim}{\to} \Lambda_K$ denote the involution  induced by $g \mapsto  g^{-1}$ on $\operatorname{Gal}(k_{\infty}K/k)$. 
We define $\Lambda_K^\iota$ as follows: 
As a set, $\Lambda_K^\iota := \Lambda_K$.  
The $\Lambda_K$-module structure on $\Lambda_K^\iota$
is defined via $\iota$, 
and $G_k$ acts through $G_k \twoheadrightarrow \operatorname{Gal}(k_\infty K/k)$ (see \cite[Section~8.2.4 and Proposition~8.4.4.1(i)]{nekovar06}). 
We then put 
\[
{\mathbb{T}}_{K} := T \otimes_{{\mathcal{O}}} \Lambda_K^\iota. 
\]
For any $\Lambda_K$-module $M$, we write $M^\iota$ for the $\Lambda_K$-module obtained by twisting the $\Lambda_K$-action via $\iota$.
For notational simplicity, we put 
\[
\Lambda:={\mathcal{O}}[[\operatorname{Gal}(k_\infty/k)]],\qquad
{\mathbb{T}}:=T\otimes_{{\mathcal{O}}}\Lambda^\iota.
\] 
We also define
\[
\Lambda_{{\mathcal{K}}} := {\mathcal{O}}[[\operatorname{Gal}(k_{\infty}{\mathcal{K}}/k)]], \qquad \mathbb{T}_{{\mathcal{K}}} := \varprojlim_{K \in \Omega}\mathbb{T}_{K}.  
\]

\subsection{Local Galois cohomology}

\subsubsection{Unramified local Galois cohomology}

For any prime $\mathfrak{q}$ of $k$, we denote by ${\rm Fr}_{\mathfrak{q}}$ 
the arithmetic Frobenius at $\mathfrak{q}$ and by $I_{\mathfrak{q}} \subset G_{k_{\mathfrak{q}}}$ the inertia subgroup at $\mathfrak{q}$, as usual.

\begin{definition}
Let ${\mathfrak{q}}$ be a prime of $k$. 
For each continuous $p$-adic $G_{k_{\mathfrak{q}}}$-module $A$ considered below, we define the unramified complex  ${\mathbf{R}\Gamma}_{\rm ur}(G_{k_{\mathfrak{q}}}, A)$ by 
\[
A^{I_{\mathfrak{q}}} \stackrel{1-\mathrm{Fr}_{\mathfrak{q}}^{-1}} \to A^{I_{\mathfrak{q}}}, 
\]
placed in degrees $0$ and $1$. 
Since ${\mathbf{R}\Gamma}_{\rm ur}(G_{k_{\mathfrak{q}}}, A) = {\mathbf{R}\Gamma}(G_{k_{\mathfrak{q}}}/I_{\mathfrak{q}}, A^{I_{\mathfrak{q}}})$, we have a natural homomorphism ${\mathbf{R}\Gamma}_{\rm ur}(G_{k_{\mathfrak{q}}}, A)  \to {\mathbf{R}\Gamma}(G_{k_{\mathfrak{q}}}, A)$. We define ${\mathbf{R}\Gamma}_{/{\rm ur}}(G_{k_{\mathfrak{q}}}, A)$ by 
\[
{\mathbf{R}\Gamma}_{/{\rm ur}}(G_{k_{\mathfrak{q}}}, A) := \mathrm{Cone}({\mathbf{R}\Gamma}_{\rm ur}(G_{k_{\mathfrak{q}}}, A) \to {\mathbf{R}\Gamma}(G_{k_{\mathfrak{q}}}, A)). 
\]
We set 
\[
H^i_{\rm ur}(G_{k_{\mathfrak{q}}}, A) := H^i({\mathbf{R}\Gamma}_{\rm ur}(G_{k_{\mathfrak{q}}}, A)), \qquad 
H^i_{/{\rm ur}}(G_{k_{\mathfrak{q}}}, A) := H^i({\mathbf{R}\Gamma}_{/{\rm ur}}(G_{k_{\mathfrak{q}}}, A)). 
\]
\end{definition}

\subsubsection{Notes on local Iwasawa cohomology}

\begin{lemma}\label{lem:local_H^2_exact_sequence}
For a field $K\in\Omega$ and a prime ${\mathfrak{q}}$ of $k$, there is an exact sequence
\begin{align*}
\mathrm{Ext}_{\Lambda_K}^{2}
 (H^{2}(G_{k_{\mathfrak{q}}},{\mathbb{T}}_K^*(1)),\Lambda_K)
&\to H^{2}(G_{k_{\mathfrak{q}}},{\mathbb{T}}_K)
\to\mathrm{Ext}_{\Lambda_K}^{1}
 (H^{1}(G_{k_{\mathfrak{q}}},{\mathbb{T}}_K^*(1)),\Lambda_K)\\
&\to\mathrm{Ext}_{\Lambda_K}^{3}
 (H^{2}(G_{k_{\mathfrak{q}}},{\mathbb{T}}_K^*(1)),\Lambda_K)\to0.
\end{align*}
If ${\mathfrak{q}}\nmid p$, then
$\mathrm{Ext}_{\Lambda_K}^3(H^2(G_{k_{\mathfrak{q}}},{\mathbb{T}}_K^*(1)),\Lambda_K)=0$. 
Moreover, for every prime ${\mathfrak{q}}$, the $\Lambda_K$-module $H^2(G_{k_{\mathfrak{q}}},{\mathbb{T}}_K)$ is torsion and $H^{2}(G_{k_{\mathfrak{q}}},{\mathbb{T}}_K)
\to\mathrm{Ext}_{\Lambda_K}^{1} (H^{1}(G_{k_{\mathfrak{q}}},{\mathbb{T}}_K^*(1)),\Lambda_K)$  is a pseudo-isomorphism. 
\end{lemma}
\begin{proof}
Fix an isomorphism $\Lambda_K\cong\Lambda[\Delta_{K}]$ as in \eqref{eq:isom_coeff_ring_K}. 
Then one has a natural isomorphism 
\begin{align}\label{eq:isom_functors_non-canonical_K}
\operatorname{Hom}_\Lambda(M,\Lambda)&\stackrel{\sim}{\to}
 \operatorname{Hom}_{\Lambda_K}(M,\Lambda_K); \quad 
f\mapsto\left(x\mapsto
 \sum_{\sigma\in \Delta_{K}} f(\sigma x)\sigma^{-1}\right).
\end{align}
Hence, for any $i \geq 0$, we obtain an isomorphism 
\[
\mathrm{Ext}^i_{\Lambda_K}(M,\Lambda_K)
\cong\mathrm{Ext}^i_\Lambda(M,\Lambda).
\]
Since ${\mathfrak{q}}$ does not split completely in $k_\infty$, it follows that 
$H^0(G_{k_{\mathfrak{q}}},{\mathbb{T}}_K^*(1))=0$ by \cite[Lemma B.3.2]{rubinbook}.
Local duality gives the spectral sequence \cite[(8.11.2.4)]{nekovar06}  
\[
E_2^{i,j} := \mathrm{Ext}_{\Lambda_K}^{i}
 (H^{2-j}(G_{k_{\mathfrak{q}}},{\mathbb{T}}_K^*(1)),\Lambda_K) \ \Rightarrow \ H^{i+j}(G_{k_{\mathfrak{q}}},{\mathbb{T}}_K). 
\]
Only the cases $j=0,1$ occur. 
The differential $E_2^{1,1}\to E_2^{3,0}$ and the vanishing of local Galois cohomology in degree 3 give the asserted exact sequence.

Suppose now that ${\mathfrak{q}}\nmid p$, and choose a decomposition subgroup
$D\subset\operatorname{Gal}(k_\infty K/k)$ at ${\mathfrak{q}}$.
Then $D$ has ${\mathbb{Z}}_p$-rank 1.
Choose an open subgroup $D_0\cong{\mathbb{Z}}_p$ of $D$.
The ring ${\mathcal{O}}[[D]]$ is finite free over ${\mathcal{O}}[[D_0]]$, and hence 
\[
\mathrm{Ext}_{{\mathcal{O}}[[D]]}^i(N,{\mathcal{O}}[[D]])
\cong\mathrm{Ext}_{{\mathcal{O}}[[D_0]]}^i(N,{\mathcal{O}}[[D_0]])=0
\qquad(i\geq3)
\]
for every finitely generated ${\mathcal{O}}[[D]]$-module $N$, since
${\mathcal{O}}[[D_0]]$ is regular local of dimension 2.
Consequently, 
$\mathrm{Ext}_{\Lambda_K}^3(H^2(G_{k_{\mathfrak{q}}},{\mathbb{T}}_K^*(1)),\Lambda_K)=0$.

Finally, $\Lambda_K$ is Gorenstein, and $(\Lambda_K)_{{\mathfrak{r}}}$ has
injective dimension at most 1 whenever $\mathrm{ht}({\mathfrak{r}})\leq1$.
Thus, for $i=2,3$, one has 
\[
\mathrm{Ext}_{\Lambda_K}^i(H^2(G_{k_{\mathfrak{q}}},{\mathbb{T}}_K^*(1)),\Lambda_K)_{{\mathfrak{r}}}=0.
\]
Hence $H^{2}(G_{k_{\mathfrak{q}}},{\mathbb{T}}_K)
\to\mathrm{Ext}_{\Lambda_K}^{1} (H^{1}(G_{k_{\mathfrak{q}}},{\mathbb{T}}_K^*(1)),\Lambda_K)$  is a pseudo-isomorphism. 
At a minimal prime ${\mathfrak{r}}$, one has 
$\mathrm{Ext}_{\Lambda_K}^1(H^1(G_{k_{\mathfrak{q}}},{\mathbb{T}}_K^*(1)),\Lambda_K)_{{\mathfrak{r}}}=0$
as well. 
Thus $H^2(G_{k_{\mathfrak{q}}},{\mathbb{T}}_K)$ is torsion.
\end{proof}

For each $K \in \Omega$, we define 
\[
\mathfrak{p}_K := \ker(\Lambda_{K} \to \Lambda/\pi\Lambda). 
\]
Here $\pi \in \mathcal{O}$ denotes a uniformizer. 
Note that $\mathfrak{p}_K$ is the unique height-one prime ideal
of $\Lambda_K$ containing $p$. 
For any $\Lambda_{K}$-module $M$, we put 
\[
M_{\mathfrak{p}_{K}} := M \otimes_{\Lambda_{K}} (\Lambda_{K})_{\mathfrak{p}_{K}}. 
\]

\begin{proposition}\label{prop:local_H^2_mu=0}
 For any $K\in\Omega$ and any prime ${\mathfrak{q}}$ of $k$, we have $H^2(G_{k_{\mathfrak{q}}},{\mathbb{T}}_K)_{\mathfrak{p}_K}=0$. 
\end{proposition}

\begin{proof}
By local Tate duality, we have a natural isomorphism
of $\Lambda_K$-modules
\[
H^2(G_{k_{\mathfrak{q}}},\mathbb{T}_K)
\cong \mathbb{T}_K(-1)_{G_{k_{\mathfrak{q}}}}.
\]
Since $\mathfrak{q}$ does not split completely in
$k_\infty/k$, the image of $G_{k_{\mathfrak{q}}}$ in
$\operatorname{Gal}(k_{\infty}/k)$ is infinite.
Hence there exists $\sigma\in G_{k_{\mathfrak{q}}}$
acting trivially on $T(-1)/\pi T(-1)$ whose image
$\gamma$ in $\operatorname{Gal}(k_{\infty}/k)$ is nontrivial.
Then the image of $\det_{\Lambda_K}(1-\sigma\mid\mathbb{T}_K(-1))$
in $\Lambda_K/\mathfrak{p}_K \cong \Lambda/\pi \Lambda$ is $(1-\gamma^{-1})^{\operatorname{rank}_{\mathcal{O}}T}
\neq 0$. 
Thus $1-\sigma$ is an automorphism of
$\mathbb{T}_K(-1)_{\mathfrak{p}_K}$, which implies that $H^2(G_{k_{\mathfrak{q}}},\mathbb{T}_K)_{\mathfrak{p}_K}
=0$. 
\end{proof}

\begin{definition}
Define the Frobenius characteristic polynomial for $T$ at $\mathfrak{q}$ by
\[
P_{\mathfrak{q}}(x) := \det(1 - x \cdot {\rm Fr}_{\mathfrak{q}}^{-1} \mid  T^*(1)^{I_{\mathfrak{q}}}) \in {\mathcal{O}}[x].
\]
\end{definition}

\begin{proposition}\label{prop:local_characteristic_ideal_H^2}
Let $K \in \Omega$ be a field.  
Let ${\mathfrak{q}}$ be a prime of $k$ unramified in $k_{\infty}K$, 
so that $\mathrm{Fr}_{\mathfrak{q}} \in \Lambda_K$. 
Then we have
\[
{\operatorname{Char}}_{\Lambda_K}(H^2(G_{k_{\mathfrak{q}}}, {\mathbb{T}}_K))
= {\operatorname{Char}}_{\Lambda_K}( 
\mathrm{Ext}_{\Lambda_K}^{1}(H^{1}(G_{k_{\mathfrak{q}}}, {\mathbb{T}}_K^*(1)), \Lambda_K)) = 
P_{{\mathfrak{q}}}(\mathrm{Fr}_{\mathfrak{q}}^{-1}) \Lambda_K.
\]
In particular, $P_{{\mathfrak{q}}}(\mathrm{Fr}_{\mathfrak{q}}^{-1})$ is a regular element of $\Lambda_K$. 
\end{proposition}
\begin{proof}
It follows from 
 Proposition \ref{prop:char}(2) and Lemma \ref{lem:local_H^2_exact_sequence} 
that  
\[
{\operatorname{Char}}_{\Lambda_K}(H^2(G_{k_{\mathfrak{q}}}, {\mathbb{T}}_K))
= {\operatorname{Char}}_{\Lambda_K}( 
\mathrm{Ext}_{\Lambda_K}^{1}(H^{1}(G_{k_{\mathfrak{q}}}, {\mathbb{T}}_K^*(1)), \Lambda_K)). 
\]
Put $M:=H^1(I_{\mathfrak{q}},\mathbb{T}_K^*(1))^{\mathrm{Fr}_{\mathfrak{q}}=1}$.  
For any regular element $s\in\Lambda_K$, since
$I_{\mathfrak{q}}$ acts trivially on $\Lambda_K$,
the natural map $\mathbb{T}_K^*(1)^{I_{\mathfrak{q}}} \otimes_{\Lambda_{K}} \Lambda_{K}[1/p] \to \left(
\mathbb{T}_K^*(1)/s\mathbb{T}_K^*(1)
\right)^{I_{\mathfrak{q}}} \otimes_{\Lambda_{K}} \Lambda_{K}[1/p]$ is surjective. 
Thus $M  \otimes_{\Lambda_{K}} \Lambda_{K}[1/p]$ is a torsion-free  $\Lambda_K[1/p]$-module. 
It follows that $\mathrm{Ext}_{\Lambda_K}^{i}(M,\Lambda_K)  \otimes_{\Lambda_{K}} \Lambda_{K}[1/p]$ is pseudo-null for $i \geq 1$. 
Hence the inflation-restriction sequence 
\[
0 \to H^1(G_{k_{\mathfrak{q}}}/I_{\mathfrak{q}}, {\mathbb{T}}_K^*(1)^{I_{{\mathfrak{q}}}}) \to H^1(G_{k_{\mathfrak{q}}}, {\mathbb{T}}_K^*(1)) \to M \to 0, 
\]
together with Lemma \ref{lem:local_H^2_exact_sequence} and Proposition \ref{prop:local_H^2_mu=0}, 
gives a pseudo-isomorphism 
\[
\mathrm{Ext}_{\Lambda_K}^{1}(H^{1}(G_{k_{\mathfrak{q}}}, {\mathbb{T}}_K^*(1)), \Lambda_K) \to \mathrm{Ext}_{\Lambda_K}^{1}(H^1(G_{k_{\mathfrak{q}}}/I_{\mathfrak{q}}, {\mathbb{T}}_K^*(1)^{I_{{\mathfrak{q}}}}), \Lambda_K). 
\]
It follows from  Proposition \ref{prop:char}(2) that 
\[
{\operatorname{Char}}_{\Lambda_K}(\mathrm{Ext}_{\Lambda_K}^{1}(H^{1}(G_{k_{\mathfrak{q}}}, {\mathbb{T}}_K^*(1)), \Lambda_K)) = 
{\operatorname{Char}}_{\Lambda_K}(\mathrm{Ext}_{\Lambda_K}^{1}(H^1(G_{k_{\mathfrak{q}}}/I_{\mathfrak{q}}, {\mathbb{T}}_K^*(1)^{I_{{\mathfrak{q}}}}), \Lambda_K)).  
\]
Since  ${\mathfrak{q}}$ is unramified in $k_{\infty}K$, one has 
${\mathbb{T}}_K^*(1)^{I_{{\mathfrak{q}}}} = T^*(1)^{I_{\mathfrak{q}}}\otimes_{\mathcal{O}} \Lambda_K$. 
This  gives the following exact
sequence of $\Lambda_K$-modules:
\[
0\to T^*(1)^{I_{\mathfrak{q}}}\otimes_{\mathcal{O}}\Lambda_K
\stackrel{1-\mathrm{Fr}_{\mathfrak{q}}^{-1}}{\to}
T^*(1)^{I_{\mathfrak{q}}}\otimes_{\mathcal{O}}\Lambda_K
\to H^1(G_{k_{\mathfrak{q}}}/I_{\mathfrak{q}}, {\mathbb{T}}_K^*(1)^{I_{{\mathfrak{q}}}}) \to0.
\]
Dualizing this exact sequence, we obtain the following exact
sequence of $\Lambda_K$-modules:
\[
0\to (T^*(1)^{I_{\mathfrak{q}}}\otimes_{\mathcal{O}}\Lambda_K)^*
\stackrel{f}{\to}
(T^*(1)^{I_{\mathfrak{q}}}\otimes_{\mathcal{O}}\Lambda_K)^*
\to \mathrm{Ext}_{\Lambda_K}^1
(H^1_{\mathrm{ur}}(G_{k_{\mathfrak{q}}},{\mathbb{T}}_K^*(1)),\Lambda_K)\to0.
\]
Fix a $\Lambda_K$-basis $\mathcal{B}$ of
$T^*(1)^{I_{\mathfrak{q}}}\otimes_{\mathcal{O}}\Lambda_K$.
Then the matrix representing $f$ with respect to the dual basis of 
$\mathcal{B}$ is the transpose of the matrix representing
$1-\mathrm{Fr}_{\mathfrak{q}}^{-1}$ with respect to $\mathcal{B}$.
Consequently, 
\[
{\operatorname{Char}}_{\Lambda_K}( 
\mathrm{Ext}_{\Lambda_K}^{1}(H^{1}(G_{k_{\mathfrak{q}}}, {\mathbb{T}}_K^*(1)), \Lambda_K)) 
= P_{{\mathfrak{q}}}(\mathrm{Fr}_{\mathfrak{q}}^{-1}) \Lambda_K. 
\]
This completes the proof. 
\end{proof}

\begin{lemma}\label{lem:local_dual}
For any prime  $\mathfrak{q}\in S_{\mathrm{ram}}(k_\infty/k)$,  one has 
\[
\operatorname{Fitt}_{\Lambda_{\mathcal{K}}}^{0}(H^2(G_{k_{\mathfrak{q}}}, \mathbb{T}_{\mathcal{K}}))^{**} = \Lambda_{\mathcal{K}}. 
\]
\end{lemma}

\begin{proof}
Let $D_{\mathfrak{q}}$ denote the decomposition group
of $\mathfrak{q}$ in $\operatorname{Gal}(k_\infty\mathcal{K}/k)$. 
Note that $D_{\mathfrak{q}}$ is a finitely generated $\mathbb Z_p$-module. 
Since $\mathfrak{q}$ ramifies in $k_\infty/k$,
the inertia subgroup of $D_{\mathfrak{q}}$ has
positive $\mathbb Z_p$-rank and is contained in $\ker(
D_{\mathfrak{q}}\to\operatorname{Gal}(\mathcal{K}/k))$. 
By the definition of $\mathcal{K}$, the image of
$D_{\mathfrak{q}}$ in $\operatorname{Gal}(\mathcal{K}/k)$
also has positive $\mathbb Z_p$-rank. Hence  one has 
$\operatorname{rank}_{\mathbb Z_p}D_{\mathfrak{q}}\geq 2$. 
Put
\[
M:=(T(-1)\otimes_{\mathcal{O}} \mathcal{O}[[D_{\mathfrak{q}}]]^\iota)_{G_{k_{\mathfrak{q}}}}.
\]
By local Tate duality, we have
\[
H^2(G_{k_{\mathfrak{q}}},\mathbb{T}_{\mathcal{K}}) 
\cong
M\otimes_{\mathcal{O}[[D_{\mathfrak{q}}]]}\Lambda_{\mathcal{K}}.
\]
In particular, $\operatorname{Fitt}_{\Lambda_{\mathcal{K}}}^{0}(H^2(G_{k_{\mathfrak{q}}}, \mathbb{T}_{\mathcal{K}}))$ is well-defined and 
\[
\operatorname{Fitt}_{\Lambda_{\mathcal{K}}}^{0}(H^2(G_{k_{\mathfrak{q}}}, \mathbb{T}_{\mathcal{K}})) = \operatorname{Fitt}_{\mathcal{O}[[D_{\mathfrak{q}}]]}^{0}(M)\Lambda_{\mathcal{K}}. 
\]
Since  the homomorphism  $T(-1)\to M; t\mapsto t\otimes 1$ is surjective, 
$M$ is a finitely generated $\mathcal{O}$-module. 
It follows from $\operatorname{rank}_{\mathbb Z_p}D_{\mathfrak{q}}\geq 2$ that  $M$ is a pseudo-null $\mathcal{O}[[D_{\mathfrak{q}}]]$-module. 
Put $\mathfrak{a}:=\operatorname{Fitt}_{\mathcal{O}[[D_{\mathfrak{q}}]]}^0(M)$. 
Then $\mathcal{O}[[D_{\mathfrak{q}}]]/\mathfrak{a}$ is also  a pseudo-null $\mathcal{O}[[D_{\mathfrak{q}}]]$-module. 
We therefore have $\operatorname{Ext}_{\mathcal{O}[[D_{\mathfrak{q}}]]}^i(\mathcal{O}[[D_{\mathfrak{q}}]]/\mathfrak{a},\mathcal{O}[[D_{\mathfrak{q}}]])=0$ for $i\in\{0,1\}$ (see \cite[Lemma B.5]{sakamoto23}). 
Applying $\operatorname{Hom}_{\mathcal{O}[[D_{\mathfrak{q}}]]}(-,\mathcal{O}[[D_{\mathfrak{q}}]])$ to the exact sequence 
$0\to\mathfrak{a}\to \mathcal{O}[[D_{\mathfrak{q}}]]\to \mathcal{O}[[D_{\mathfrak{q}}]]/\mathfrak{a}\to 0$, 
we obtain
\[
\mathcal{O}[[D_{\mathfrak{q}}]] \stackrel{\sim}{\to} \operatorname{Hom}_{\mathcal{O}[[D_{\mathfrak{q}}]]}(\mathfrak{a},\mathcal{O}[[D_{\mathfrak{q}}]]). 
\]
Since $\Lambda_{\mathcal{K}}$ is isomorphic to a direct
product of copies of $\mathcal{O}[[D_{\mathfrak{q}}]]$ as an $\mathcal{O}[[D_{\mathfrak{q}}]]$-module, $\Lambda_{\mathcal{K}}$ is flat over $\mathcal{O}[[D_{\mathfrak{q}}]]$. 
Thus
\begin{align*}
\operatorname{Hom}_{\Lambda_{\mathcal{K}}}
(\mathfrak{a}\Lambda_{\mathcal{K}},\Lambda_{\mathcal{K}})
\cong
\operatorname{Hom}_{\mathcal{O}[[D_{\mathfrak{q}}]]}(\mathfrak{a},\mathcal{O}[[D_{\mathfrak{q}}]])
\otimes_{\mathcal{O}[[D_{\mathfrak{q}}]]}\Lambda_{\mathcal{K}}
\cong\Lambda_{\mathcal{K}}.
\end{align*}
Taking the $\Lambda_{\mathcal{K}}$-linear dual, we obtain the desired equality. 
\end{proof}

\subsection{Global Galois cohomology}

\begin{proposition}\label{prop:perf-global}
Let $K \in \Omega$ be a field. 
The complex ${\mathbf{R}\Gamma}(G_{k,S_K},{\mathbb{T}}_K)$ is perfect over $\Lambda_K$ with perfect amplitude in $[0,2]$.
For any ideal $I$ of $\Lambda_K$, we have a canonical isomorphism 
\[
{\mathbf{R}\Gamma}(G_{k, S_K}, {\mathbb{T}}_K) \otimes^{\mathbb{L}}_{\Lambda_K}\Lambda_K/I \stackrel{\sim}{\to} {\mathbf{R}\Gamma}(G_{k, S_K}, {\mathbb{T}}_K/I{\mathbb{T}}_K). 
\]
Moreover, if $H^{0}(G_{k}, T/\pi T) = 0$, then ${\mathbf{R}\Gamma}(G_{k, S_K}, {\mathbb{T}}_{K})$ is perfect over $\Lambda_K$ with perfect amplitude in $[1,2]$. 
\end{proposition}
\begin{proof} 
This proposition follows either from \cite[Theorem~1.4(1)]{Pottharst13}
or from \cite[Proposition~1.6.5]{FukayaKato06} together with
\cite[Corollary~A.5]{BS22}.
\end{proof}

Recall that $\mathfrak{p}_{K}$ denotes the unique height-one prime of $\Lambda_{K}$ containing $p$. 
In particular, $\mathfrak{p}_{k} = \pi \Lambda$, where $\pi$ denotes a uniformizer of $\mathcal{O}$. 

\begin{corollary}\label{cor:global_mu=0}
If  $H^2(G_{k,S},{\mathbb{T}})_{\mathfrak{p}_k}=0$, then 
$H^2(G_{k,S_K},{\mathbb{T}}_K)_{\mathfrak{p}_K}=0$ for any $K\in\Omega$. 
Here $S_K:=S\cup S_{\mathrm{ram}}(K/k)$.
\end{corollary}
\begin{proof}
Note that the canonical surjection $\Lambda_K\twoheadrightarrow\Lambda$
induces a surjective local homomorphism
$(\Lambda_K)_{\mathfrak{p}_K}\twoheadrightarrow\Lambda_{\mathfrak{p}_k}$.
By Proposition~\ref{prop:perf-global}, we have an isomorphism
\[
H^2(G_{k,S_K},{\mathbb{T}}_K)\otimes_{\Lambda_K}\Lambda_{\mathfrak{p}_k}
\cong H^2(G_{k,S_K},{\mathbb{T}})_{\mathfrak{p}_k}.
\]
We have an exact sequence of $\Lambda$-modules: 
\[
H^2(G_{k,S},{\mathbb{T}})\to H^2(G_{k,S_K},{\mathbb{T}})
\to\bigoplus_{{\mathfrak{q}}\in S_K\setminus S}H^2(G_{k_{\mathfrak{q}}},{\mathbb{T}}).
\]
Hence the assumption and
Proposition~\ref{prop:local_H^2_mu=0} imply that
\[
H^2(G_{k,S_K},{\mathbb{T}}_K)\otimes_{\Lambda_K}\Lambda_{\mathfrak{p}_k}=0.
\] 
Thus Nakayama's lemma gives $H^2(G_{k,S_K}, {\mathbb{T}}_K)_{\mathfrak{p}_K}=0$. 
\end{proof}

\subsubsection{\texorpdfstring{${\mathfrak{q}}$}{q}-modified complex}

Take a field $K \in \Omega$. 
For any finitely generated compact $p$-adic $G_{k,S_K}$-representation $A$ and any prime ${\mathfrak{q}} \not\in S_K$, 
there exists a canonical morphism 
\[
{\mathbf{R}\Gamma}(G_{k, S_K}, A) \to {\mathbf{R}\Gamma}_{\mathrm{ur}}(G_{k_{\mathfrak{q}}}, A). 
\]
We then define 
\[
{\mathbf{R}\Gamma}_{{\mathfrak{q}}}(G_{k, S_K}, A) := \mathrm{Cone}({\mathbf{R}\Gamma}(G_{k, S_K}, A) \to {\mathbf{R}\Gamma}_{\mathrm{ur}}(G_{k_{\mathfrak{q}}}, A))[-1]. 
\]
Note that 
\begin{align}\label{eq:q-modified_vanishing}
H^i({\mathbf{R}\Gamma}_{\mathfrak{q}}(G_{k, S_K}, A)) = 0 \qquad \textrm{if $i \neq 1,2$}.    
\end{align}
Since ${\mathbb{T}}_K$ is unramified at $\mathfrak{q}$, the complex 
${\mathbf{R}\Gamma}_{\mathrm{ur}}(G_{k_\mathfrak{q}}, {\mathbb{T}}_K)$ is perfect with perfect amplitude in $[0,1]$ by definition.  Moreover, for any ideal $I$ of $\Lambda_K$, we have
\[
{\mathbf{R}\Gamma}_{\mathrm{ur}}(G_{k_\mathfrak{q}}, {\mathbb{T}}_K) \otimes_{\Lambda_K}^{\mathbb{L}} \Lambda_K/I 
\stackrel{\sim}{\to} 
{\mathbf{R}\Gamma}_{\mathrm{ur}}(G_{k_\mathfrak{q}}, {\mathbb{T}}_K/I {\mathbb{T}}_K). 
\]
Hence Proposition \ref{prop:perf-global}, together with \eqref{eq:q-modified_vanishing} and the proof of \cite[Corollary~A.5]{BS22}, shows the following proposition. 
\begin{proposition}\label{prop:q-modified_complex_properties}
For any ideal $I$ of $\Lambda_K$, there exists a canonical isomorphism 
\[
{\mathbf{R}\Gamma}_{{\mathfrak{q}}}(G_{k, S_K}, {\mathbb{T}}_K) \otimes^{\mathbb{L}}_{\Lambda_K}\Lambda_K/I \stackrel{\sim}{\to} {\mathbf{R}\Gamma}_{{\mathfrak{q}}}(G_{k, S_K}, {\mathbb{T}}_K/I{\mathbb{T}}_K). 
\]
Moreover, ${\mathbf{R}\Gamma}_{\mathfrak{q}}(G_{k, S_K}, {\mathbb{T}}_{K})$ is perfect over $\Lambda_K$ with perfect amplitude in $[1,2]$.     
\end{proposition}

\section{Euler systems}\label{sec:euler-systems}

To simplify notation, throughout this section, we put
\[
H_K := H^1(G_{k,S_K},{\mathbb{T}}_K)
\]
for each $K \in \Omega$.

\subsection{Definition of Euler systems}\label{sec:euler}

Fix a non-canonical isomorphism
\begin{align}\label{eq:fix_isom_cK_ring}
\Lambda_{\mathcal{K}}\cong\Lambda[[\operatorname{Gal}(k_\infty{\mathcal{K}}/k_\infty)]].
\end{align}
For any ring $R$, write $Q(R)$ for the total quotient ring of $R$.
The ring $\Lambda_K$ is reduced and finite free over $\Lambda$, and
$Q(\Lambda_K)$ is a finite product of fields.
For every $s\geq0$ and $K \in \Omega$, the exterior bidual has a canonical embedding
\[
\bigcap_{\Lambda_K}^s H_K
\hookrightarrow Q(\Lambda_K)\otimes_{\Lambda_K}\bigcap_{\Lambda_K}^s H_K
\cong\bigwedge_{Q(\Lambda_K)}^s
\bigl(Q(\Lambda_K)\otimes_{\Lambda_K}H_K\bigr).
\]
Moreover, for any $L \in \Omega$ with $K \subset L$, Proposition \ref{prop:perf-global} and \cite[Corollary B.3.6]{rubinbook} give a canonical isomorphism 
\[
Q(\Lambda_K)\otimes_{\Lambda_L} H_L
\cong Q(\Lambda_K)\otimes_{\Lambda_K}H_K.
\]
Hence a corestriction map induces a homomorphism 
\[
\operatorname{Cor}_{L/K}^{(s)} \colon 
\bigwedge_{Q(\Lambda_L)}^s\bigl(Q(\Lambda_L)\otimes_{\Lambda_L}H_L \bigr)
\to\bigwedge_{Q(\Lambda_K)}^s\bigl(Q(\Lambda_K)\otimes_{\Lambda_K}H_K\bigr).
\]

\begin{definition}\label{def:euler_system}
An Euler system of rank $s\geq0$ is a family
\[
(c_K)_{K\in\Omega}\in\prod_{K\in\Omega}\bigcap_{\Lambda_K}^s H_K
\]
such that, for every $K\subset L$,
\[
\operatorname{Cor}_{L/K}^{(s)}(c_L)
=\left(\prod_{{\mathfrak{q}}\in S_L\setminus S_K}
P_{\mathfrak{q}}(\mathrm{Fr}_{\mathfrak{q}}^{-1})\right)c_K
\]
in $\bigwedge_{Q(\Lambda_K)}^s(Q(\Lambda_K)\otimes_{\Lambda_K}H_K)$.
Write $\mathrm{ES}_s(T)$ for the module of Euler systems of rank $s$.
\end{definition}

\subsection{Rank reduction homomorphisms}\label{sec:reduction}

Recall that $H_K^* := \operatorname{Hom}_{\Lambda_K}(H_K, \Lambda_K)$. 
We have a canonical isomorphism  
\[
 j_{L/K}\colon \Lambda_K \stackrel{\sim}{\to} \Lambda_L^{\operatorname{Gal}(k_\infty L/k_\infty K)}; \quad 1 \mapsto \sum_{\sigma \in \operatorname{Gal}(k_\infty L/k_\infty K)}\sigma.  
 \]
The restriction map $\mathrm{res}_{L/K}\colon H_K \to H_L$ induces a homomorphism 
\[
H_L^*\to H_K^*; \quad f_L \mapsto f_K
\]
characterized by $f_L(\mathrm{res}_{L/K}(x)) = j_{L/K}(f_K(x))$.

\begin{lemma}\label{lem:cocycle_evaluation_duals}
Let $K\in\Omega$ be a field. 
Let $N_K\subset Z^1(G_{k,S_K},{\mathbb{T}}_K)^*$ be the submodule generated by homomorphisms $z\mapsto f(z(g))$ for $g\in G_{k,S_K}$ and $f \in \mathbb{T}_K^*$. 
Then 
\[
N_K^{**}=Z^1(G_{k,S_K},{\mathbb{T}}_K)^*.
\]
In particular, $Z^1(G_{k,S_K},{\mathbb{T}}_K)^*/N_K$ is a pseudo-null $\Lambda_{K}$-module. 
\end{lemma}
\begin{proof}
The exact sequence ${\mathbb{T}}_K\to Z^1(G_{k,S_K},{\mathbb{T}}_K)\to H_K
\to0$ shows that $Z^1(G_{k,S_K},{\mathbb{T}}_K)$ is a finitely generated $\Lambda_K$-module. 
Since the natural pairing $Z^1(G_{k,S_K},{\mathbb{T}}_K) \times N_K \to \Lambda_K$ is non-degenerate by definition, one has 
\[
N_K \otimes_{\Lambda_{K}} Q(\Lambda_K) = Z^1(G_{k,S_K},{\mathbb{T}}_K)^* \otimes_{\Lambda_{K}}  Q(\Lambda_K). 
\]
An element of $N_K^*$ can therefore be viewed as a cocycle
$z\in Q(\Lambda_K)\otimes_{\Lambda_K} Z^1(G_{k,S_K},{\mathbb{T}}_K)$ for which  $z(G_{k,S_K}) \subset {\mathbb{T}}_K$. 
Since $Z^1(G_{k,S_K},{\mathbb{T}}_K)$ is torsion-free, it follows that $z\in Z^1(G_{k,S_K},{\mathbb{T}}_K)$. 
Hence $N_K^*=Z^1(G_{k,S_K},{\mathbb{T}}_K)$, and this gives $N_K^{**}=Z^1(G_{k,S_K},{\mathbb{T}}_K)^*$. 
\end{proof}

\begin{proposition}\label{prop:res_split}
Suppose that $H^0(G_k,T/\pi T)=0$.  Then, for every $K\in\Omega$, the cokernel of the natural map $\varprojlim_{L\in\Omega}H_L^*\to H_K^*$ is a pseudo-null  $\Lambda_K$-module. 
\end{proposition}
\begin{proof} 
Since  $H^0(G_k,T/\pi T)=0$, one can choose finitely many elements $g_1,\ldots,g_m\in G_{k}$ such that the map
\[
 T/\pi T \hookrightarrow  (T/\pi T)^m;
 \quad t\mapsto ((g_i-1)t)_i
\]
is injective. 
It induces a split $\Lambda_{{\mathcal{K}}}$-homomorphism $D_{{\mathcal{K}}}\colon \mathbb{T}_{{\mathcal{K}}} \hookrightarrow  \mathbb{T}_{{\mathcal{K}}}^m$.  
Let $S_{{\mathcal{K}}} \colon \mathbb{T}_{{\mathcal{K}}}^m \twoheadrightarrow \mathbb{T}_{{\mathcal{K}}}$ denote a left inverse of $D_{{\mathcal{K}}}$.

Take $f\in H_K^*$ and a prime ideal ${\mathfrak{r}} \subset \Lambda_K$  of height at most 1. 
Let $N_K$ be the module defined in Lemma~\ref{lem:cocycle_evaluation_duals}. 
Since $H_K^* \subset Z^1(G_{k,S_K},{\mathbb{T}}_K)^*$, one can view $f$ as a functional on $Z^1(G_{k,S_K},{\mathbb{T}}_K)$ annihilating $B^1(G_{k,S_K},{\mathbb{T}}_K)$. 
Lemma~\ref{lem:cocycle_evaluation_duals} gives an element
$b\in\Lambda_K\setminus{\mathfrak{r}}$ and $h_K \in N_K$  such that $h_K = bf$. 
For any $L  \in \Omega$, define 
\[
\operatorname{ev}_{L} \colon Z^1(G_{k,S_L},{\mathbb{T}}_L) \to \mathbb{T}_L^m; \quad c \mapsto (c(g_i))_{i}. 
\]
Enlarging the set $\{g_1,\ldots, g_m\}$ if necessary, it follows from the definition of $N_K$ that there is a $\Lambda_K$-linear map $\tilde{h}_K \colon \mathbb{T}_K^m\to\Lambda_K$ such that $\tilde{h}_K \circ  \operatorname{ev}_K = h_K$.  
Since $f(B^1(G_{k,S_K},{\mathbb{T}}_K)) = \{0\}$, one has $\tilde{h}_K  \circ D_K=0$.
Take a lift $\tilde{h}_{{\mathcal{K}}}' \colon \mathbb{T}_{{\mathcal{K}}}^m\to\Lambda_{{\mathcal{K}}}$ of $\tilde{h}_K$, and define
\[
 \widetilde{h}_{{\mathcal{K}}} := \tilde{h}_{{\mathcal{K}}}' - \tilde{h}_{{\mathcal{K}}}'  \circ D_{{\mathcal{K}}}  \circ S_{{\mathcal{K}}}.
\]
Then $\widetilde{h}_{{\mathcal{K}}} \circ D_{{\mathcal{K}}}=0$, and $\widetilde{h}_{{\mathcal{K}}} \otimes \Lambda_K = \tilde{h}_K$. 
Put $\tilde{h}_L := \tilde{h}_{{\mathcal{K}}}\otimes \Lambda_L$ and 
$h_L := \tilde{h}_{L} \circ  \operatorname{ev}_L \in Z^1(G_{k,S_L},{\mathbb{T}}_L)^*$. 
If we set $D_L := D_{{\mathcal{K}}} \otimes \Lambda_L$, then $\tilde{h}_{L} \circ D_L = 0$. 
Since $D_L(\mathbb{T}_L) = \operatorname{ev}_L(B^1(G_{k,S_L}, \mathbb{T}_L))$, one has 
\[
h_L(B^1(G_{k, S_L}, \mathbb{T}_L)) = (\tilde{h}_{L} \circ D_L)(\mathbb{T}_L) = 0. 
\]
Therefore, $h_L \in H_L^*$ and $(h_L)_{L \in \Omega} \in \varprojlim_{L \in \Omega}H_L^*$. 
This shows that $bf \in \operatorname{im}\bigl(\varprojlim_{L\in\Omega}H_L^*\to H_K^*\bigr)$. 
Since $b\notin\mathfrak{r}$ and $\mathfrak{r}$ is an arbitrary prime ideal of $\Lambda_K$ of height at most 1, the proof is complete. 
\end{proof}

\begin{proposition}\label{prop:multivariable_dual_lifting}
    Suppose that $\operatorname{rank}_{{\mathbb{Z}}_p}\operatorname{Gal}(k_\infty/k)\ge2$. 
Then, for every $K\in\Omega$, the cokernel of the natural map $\varprojlim_{L\in\Omega}H_L^*\to H_K^*$ is a pseudo-null  $\Lambda_K$-module. 
\end{proposition}

\begin{proof}
We retain the notation from the proof of Proposition~\ref{prop:res_split}. Note that the homomorphism $S_{{\mathcal{K}}}$ used in that proof is not available here. 
As in the proof of that proposition, it suffices to construct an element $\tilde{h}_{{\mathcal{K}}}$ with $\tilde{h}_{{\mathcal{K}}} \circ D_{{\mathcal{K}}} = 0$ and $\tilde{h}_{{\mathcal{K}}} \otimes \Lambda_K \in (\Lambda_K \setminus \mathfrak{r}) \tilde{h}_K$ from $\tilde{h}_{{\mathcal{K}}}'$. 

Put $t := \operatorname{rank}_{{\mathbb{Z}}_p}\operatorname{Gal}(k_\infty/k)$ and 
choose a ${\mathbb{Z}}_p$-basis $\gamma_1,\ldots, \gamma_{t}$ of $\operatorname{Gal}(k_\infty/k)$. 
Fix a non-canonical isomorphism 
\[
\Lambda_{{\mathcal{K}}} \cong  \varprojlim_{L \in \Omega}\mathcal{O}[[X_1, \ldots, X_t]][\Delta_L]; \quad [\gamma_i] \mapsto 1+X_i. 
\]
For each $\gamma_j$, choose $\sigma_j\in G_k$ satisfying $[\sigma_j] = 1+X_j$ in $\Lambda_{{\mathcal{K}}}$.  
Enlarging the set $\{g_1,\ldots, g_m\}$ if necessary, we may assume that the set $\{g_1, \ldots, g_m\}$ contains the set $\{\sigma_1, \ldots, \sigma_t\}$, namely, $g_i = \sigma_i$ for $1 \leq i \leq t$.

For each $i$, the determinant $\det(\sigma_i-1 \colon \mathbb{T}_K \to \mathbb{T}_K)$ is a unit multiple of a monic polynomial in $X_i$. Since $\mathfrak{r} \subset \Lambda_K$ is a prime ideal of height at most 1, there exists an integer $1 \leq i \leq t$ such that $\det(\sigma_i-1 \colon \mathbb{T}_K \to \mathbb{T}_K) \not\in \mathfrak{r}$.
Put $\delta_{{\mathcal{K}}} := \det(\sigma_i-1 \colon \mathbb{T}_{{\mathcal{K}}} \to \mathbb{T}_{{\mathcal{K}}}) \in \Lambda_{{\mathcal{K}}}$. 
Let $A_{{\mathcal{K}}} \colon \mathbb{T}_{{\mathcal{K}}}  \to \mathbb{T}_{{\mathcal{K}}}$ denote the adjugate endomorphism of $\sigma_i-1$, that is, $A_{{\mathcal{K}}} \circ (\sigma_i-1) = (\sigma_i-1) \circ A_{{\mathcal{K}}} = \delta_{{\mathcal{K}}} \operatorname{id}_{\mathbb{T}_{{\mathcal{K}}}}$. Define $\tilde{h}_{{\mathcal{K}}} \colon \mathbb{T}_{{\mathcal{K}}}^m \to \Lambda_{{\mathcal{K}}}$ by
\[
\tilde{h}_{{\mathcal{K}}} := \delta_{{\mathcal{K}}} \tilde{h}_{{\mathcal{K}}}' - \tilde{h}_{{\mathcal{K}}}' \circ D_{{\mathcal{K}}} \circ A_{{\mathcal{K}}} \circ  \operatorname{pr}_{i}. 
\]
Since $g_i = \sigma_i$, we have  
\[
\tilde{h}_{{\mathcal{K}}} \circ D_{{\mathcal{K}}} = \delta_{{\mathcal{K}}} \tilde{h}_{{\mathcal{K}}}' \circ D_{{\mathcal{K}}} - \tilde{h}_{{\mathcal{K}}}' \circ D_{{\mathcal{K}}} \circ   \delta_{{\mathcal{K}}} \operatorname{id}_{\mathbb{T}_{{\mathcal{K}}}} = 0. 
\]
Moreover, since $\tilde{h}_{{\mathcal{K}}}' \otimes \Lambda_K = \tilde{h}_K$ and $\tilde{h}_K \circ D_{K} = 0$, we have 
\[
\tilde{h}_{{\mathcal{K}}} \otimes \Lambda_K = \delta_{{\mathcal{K}}}\tilde{h}_K \in (\Lambda_K \setminus \mathfrak{r}) \tilde{h}_K, 
\]
which completes the proof. 
\end{proof}

\begin{lemma}\label{lem:auxiliary_prime_for_localization}
Suppose that $\operatorname{rank}_{{\mathbb{Z}}_p}\operatorname{Gal}(k_\infty/k)\geq2$.
For every $K\in\Omega$ and every prime ${\mathfrak{r}}$ of $\Lambda_K$ of height at
most 1, there are infinitely many primes ${\mathfrak{q}}\notin S_K$ such that  ${\mathbf{R}\Gamma}_{\mathrm{ur}}(G_{k_{\mathfrak{q}}},{\mathbb{T}}_K) \otimes_{\Lambda_{K}} (\Lambda_K)_{{\mathfrak{r}}}$ is acyclic. 
In particular, ${\mathbf{R}\Gamma}(G_{k,S_K},{\mathbb{T}}_K) \otimes_{\Lambda_{K}} (\Lambda_K)_{{\mathfrak{r}}} \stackrel{\sim}{\to} {\mathbf{R}\Gamma}_{\mathfrak{q}}(G_{k,S_K},{\mathbb{T}}_K) \otimes_{\Lambda_{K}} (\Lambda_K)_{{\mathfrak{r}}}$. 
\end{lemma}
\begin{proof}
The determinant map $g \mapsto\det(1-g\mid{\mathbb{T}}_K)$ is a continuous
conjugacy-invariant function on $G_k$. 
Every ideal of the compact Noetherian ring $\Lambda_K$ is closed.
The condition $\det(1-g\mid{\mathbb{T}}_K)\notin{\mathfrak{r}}$ therefore
defines a conjugacy-invariant open subset of $G_k$.  
Since $\operatorname{rank}_{{\mathbb{Z}}_p}\operatorname{Gal}(k_\infty/k) \geq 2$, this open subset is nonempty (see the proof of Proposition \ref{prop:multivariable_dual_lifting}). 
Hence it follows from Chebotarev's density theorem that there  are infinitely many primes ${\mathfrak{q}}\notin S_K$ such that $\det(1-\mathrm{Fr}_{\mathfrak{q}}\mid{\mathbb{T}}_K) \not\in {\mathfrak{r}}$. 
This implies the acyclicity of ${\mathbf{R}\Gamma}_{\mathrm{ur}}(G_{k_{\mathfrak{q}}},{\mathbb{T}}_K) \otimes_{\Lambda_{K}} (\Lambda_K)_{{\mathfrak{r}}}$. 
\end{proof}

\begin{lemma}\label{lem:bidual_to_rank_one}
Let $K \in \Omega$ and ${\mathfrak{q}}\notin S_K$.
Multiplication by $P_{\mathfrak{q}}(N{\mathfrak{q}}\,\mathrm{Fr}_{\mathfrak{q}}^{-1})$ on $H_K^{**}$ factors through the composite  
\[
H_K^{**} \to
H^1({\mathbf{R}\Gamma}_{\mathfrak{q}}(G_{k,S_K},{\mathbb{T}}_K))\to H_K.
\]
Moreover, multiplication by $P_{\mathfrak{q}}(N{\mathfrak{q}}\,\mathrm{Fr}_{\mathfrak{q}}^{-1})$ induces a homomorphism $\operatorname{ES}_1(T) \to \operatorname{ES}^{\operatorname{R}}(T, k_\infty\mathcal{K}^{I_{\mathfrak{q}}})$, where $\operatorname{ES}^{\operatorname{R}}(T,  k_\infty\mathcal{K}^{I_{\mathfrak{q}}})$ denotes the module of Euler systems for $T$ in the sense of Rubin \cite[Definition 2.1.1]{rubinbook}.  
\end{lemma}
\begin{proof}
By definition, we have an exact sequence
\[
0\to H^1({\mathbf{R}\Gamma}_{\mathfrak{q}}(G_{k,S_K},{\mathbb{T}}_K))
\to H^1(G_{k,S_K},{\mathbb{T}}_K)\to H^1(G_{k_{\mathfrak{q}}},{\mathbb{T}}_K).
\]
Since $P_{\mathfrak{q}}(N{\mathfrak{q}}\,\mathrm{Fr}_{\mathfrak{q}}^{-1})H^1(G_{k_{\mathfrak{q}}},{\mathbb{T}}_K)=0$, we have 
\[
P_{\mathfrak{q}}(N{\mathfrak{q}}\,\mathrm{Fr}_{\mathfrak{q}}^{-1})H^1(G_{k,S_K},{\mathbb{T}}_K)
\subset H^1({\mathbf{R}\Gamma}_{\mathfrak{q}}(G_{k,S_K},{\mathbb{T}}_K)).
\]
The module $H^1({\mathbf{R}\Gamma}_{\mathfrak{q}}(G_{k,S_K},{\mathbb{T}}_K))$ is reflexive,
since ${\mathbf{R}\Gamma}_{\mathfrak{q}}(G_{k,S_K},{\mathbb{T}}_K)$ is perfect
of amplitude $[1,2]$ by
Proposition~\ref{prop:q-modified_complex_properties}.
Taking double duals gives the asserted factorization.
The latter assertion follows since multiplication by
$P_{\mathfrak{q}}(N{\mathfrak{q}}\,\mathrm{Fr}_{\mathfrak{q}}^{-1})$ commutes with corestriction. 
\end{proof}

Any homomorphism $f_K\in H_K^*$ induces the canonical map
\[
 f_K^{(s)}\colon\bigcap^s_{\Lambda_K}H_K
 \to\bigcap^{s-1}_{\Lambda_K}H_K; 
 \quad c\mapsto\bigl(y\mapsto c(f_K\wedge y)\bigr).
\]

\begin{lemma}\label{lem:rank_reduction_Euler_system}
For every $s>0$, a family of homomorphisms $f=(f_K)_{K\in\Omega} \in\varprojlim_{K\in\Omega}H_K^*$ induces a homomorphism
\[
 f^{(s)}\colon\mathrm{ES}_s(T)\to\mathrm{ES}_{s-1}(T).
\]
\end{lemma}

\begin{proof}
The assertion follows from the fact that $\operatorname{Cor}_{L/K}^{(s-1)}(f_L^{(s)}(c_L)) = f_K^{(s)}(\operatorname{Cor}_{L/K}^{(s)}(c_L))$; see the proof of \cite[\S 1.2.3, Lemma]{Perrin-Riou1998}. 
\end{proof}

\subsection{Euler system bound}

Let $k(1)/k$ be the maximal $p$-extension inside the Hilbert class field.
For a finite-order character
$\rho\colon\operatorname{Gal}({\mathcal{K}}/k)\to\overline{{\mathbb{Q}}}_p^\times$,
choose a finite extension $E_\rho/Q({\mathcal{O}})$ containing
the values of $\rho$.
We introduce the two hypotheses that appear in Rubin’s theory of Euler systems 
\cite{rubinbook}.

{
\renewcommand{\thetheorem}{($k_\infty/k$)}
\begin{hypothesis}\label{hyp_k_infty}
For every finite-order character $\rho\colon\operatorname{Gal}({\mathcal{K}}/k)\to\overline{{\mathbb{Q}}}_p^\times$, if $\operatorname{Gal}(k_\infty/k)\cong{\mathbb{Z}}_p$ and
$G_{k_\infty}$ acts on $(T\otimes_{{\mathcal{O}}}E_\rho)\otimes\rho$ either trivially or by the cyclotomic
character, then either $k$ is totally real and Leopoldt's conjecture
holds for $k$, or $k$ is an imaginary quadratic field.
\end{hypothesis}
}

{
\renewcommand{\thetheorem}{($k_\infty{\mathcal{K}}, V$)}
\begin{hypothesis}\label{hyp_V_infty}
For every finite-order character $\rho\colon\operatorname{Gal}({\mathcal{K}}/k)\to\overline{{\mathbb{Q}}}_p^\times$:
\begin{itemize}
\item[(i)] $(T\otimes_{{\mathcal{O}}}E_\rho)\otimes\rho$ is irreducible as an $E_\rho[G_{k_\infty}]$-module;
\item[(ii)] there exists $\tau_\rho\in G_{k_\infty}$ acting trivially
on $\mu_{p^\infty}$, on $(\mathcal{O}_k^\times)^{1/p^\infty}$, and on $k(1)$, such that
\[
\dim_{E_\rho}\left(
\frac{(T\otimes_{{\mathcal{O}}}E_\rho)\otimes\rho}
{(\tau_\rho-1)\bigl((T\otimes_{{\mathcal{O}}}E_\rho)\otimes\rho\bigr)}
\right)=1.
\]
\end{itemize}
\end{hypothesis}
}

\begin{definition}
For any $s\geq0$ and any $c_K \in \bigcap^{s}_{\Lambda_{K}}H_K$,
define $\mathrm{ind}(c_K) \subset \Lambda_K$ by 
\[
\mathrm{ind}(c_K) := c_K\left(\bigwedge^{s}_{\Lambda_{K}}H_K^*\right). 
\]
    \end{definition}

\begin{lemma}\label{lem:acyclic_V_rho_ramified}
    Let $\rho \colon \operatorname{Gal}(K/k) \to \overline{{\mathbb{Q}}}_p^\times$ be a character. 
For every prime ${\mathfrak{q}} \not\in S$ of $k$ at which $\rho$ is ramified,
${\mathbf{R}\Gamma}(G_{k_{\mathfrak{q}}}, {\mathbb{T}}\otimes_{{\mathcal{O}}}\overline{{\mathbb{Q}}}_p \otimes \rho)$ is acyclic. 
\end{lemma}
\begin{proof}
Since ${\mathbb{T}}\otimes_{{\mathcal{O}}}\overline{{\mathbb{Q}}}_p$ is unramified and $\rho$ is ramified at ${\mathfrak{q}}$, we have $H^0(G_{k_{\mathfrak{q}}},{\mathbb{T}}\otimes_{{\mathcal{O}}}\overline{{\mathbb{Q}}}_p\otimes\rho)=0$ and $H^2(G_{k_{\mathfrak{q}}},{\mathbb{T}}\otimes_{{\mathcal{O}}}\overline{{\mathbb{Q}}}_p\otimes\rho)=0$. 
Since $({\mathbb{T}}\otimes_{{\mathcal{O}}}\overline{{\mathbb{Q}}}_p\otimes\rho)^{I_{\mathfrak{q}}}=0$, \cite[Proposition B.3.4]{rubinbook} gives
\[
H^1(G_{k_{\mathfrak{q}}},{\mathbb{T}}\otimes_{{\mathcal{O}}}\overline{{\mathbb{Q}}}_p\otimes\rho)=H^1_{\rm ur}(G_{k_{\mathfrak{q}}},{\mathbb{T}}\otimes_{{\mathcal{O}}}\overline{{\mathbb{Q}}}_p\otimes\rho)=0.
\] 
\end{proof}

We impose the following hypothesis for the rank reduction argument. 

{
\renewcommand{\thetheorem}{(Red)}
\begin{hypothesis}\label{hyp_red}
$\operatorname{rank}_{{\mathbb{Z}}_p}\operatorname{Gal}(k_\infty/k)\geq2$ or $H^0(G_k,T/\pi T)=0$. 
\end{hypothesis}
}

\begin{definition}
Let $K \in \Omega$ be a field. 
For any $G_{k,S_K}$-representation $A$, we define 
\begin{align*}
    H^2_0(G_{k, S_K}, A) := \ker\Bigl(H^2(G_{k, S_K}, A) \to  \bigoplus_{{\mathfrak{q}} \in S} H^2(G_{k_{\mathfrak{q}}}, A)  \Bigr). 
\end{align*}     
Note that $H^2_0(G_{k,S},\mathbb{T})$ is often referred to as the  fine Selmer group and is independent of the choice of $S$.
\end{definition}

\begin{proposition}\label{prop:euler_system_bound}
Suppose that  Hypotheses  \ref{hyp_k_infty}, \ref{hyp_V_infty}, and \ref{hyp_red} hold.  
Let $s$ be a positive integer.  
For any $K \in\Omega$ and any $\{c_L\}_{L \in \Omega} \in {\rm ES}_s(T)$, one has 
    \[
   \mathrm{ind}(c_K)   \subset  {\operatorname{Char}}_{\Lambda_K}(H^2_0(G_{k, S_K}, {\mathbb{T}}_K))\Lambda_K[1/p]. 
    \]    
\end{proposition}

\begin{proof}
The case $s>1$ follows from Propositions~\ref{prop:res_split}
and~\ref{prop:multivariable_dual_lifting},
Lemma~\ref{lem:rank_reduction_Euler_system}, and the case $s=1$.
Hence we may assume that $s=1$.

By Proposition~\ref{prop:char} and Lemma~\ref{lem:bidualeq},
it suffices to prove the desired inclusion after localization
at every prime ideal $\mathfrak{r} \subset \Lambda_K$ of height
at most $1$ with $p\notin\mathfrak{r}$.
Fix such a prime ideal $\mathfrak{r} \subset \Lambda_{K}$. 
If $H^0(G_k,T/\pi T)=0$, then
Proposition~\ref{prop:perf-global} shows that
\[
H^1(G_{k,S_L},{\mathbb{T}}_L)
=
H^1(G_{k,S_L},{\mathbb{T}}_L)^{**}
\]
for any $L\in\Omega$.
Hence
${\rm ES}_1(T)={\rm ES}^{\operatorname{R}}(T,k_\infty\mathcal{K})$,
and we put $(d_L)_{L\in\Omega}:=(c_L)_{L\in\Omega}$. 
If $H^0(G_k,T/\pi T)\ne0$, then, by
Hypothesis~\ref{hyp_red} and
Lemma~\ref{lem:auxiliary_prime_for_localization},
we may choose a prime $\mathfrak{l}\notin S_K$ such that $P_{\mathfrak{l}}(N\mathfrak{l}\,\mathrm{Fr}_{\mathfrak{l}}^{-1})
\in(\Lambda_K)_{\mathfrak{r}}^\times$. 
Lemma~\ref{lem:bidual_to_rank_one} gives an Euler system
\[
(d_L)_{L\in\Omega,\,L\subset\mathcal{K}^{I_{\mathfrak{l}}}}
:=
(P_{\mathfrak{l}}(N\mathfrak{l}\,\mathrm{Fr}_{\mathfrak{l}}^{-1})c_L)_{L\in\Omega,\,L\subset\mathcal{K}^{I_{\mathfrak{l}}}}
\]
in ${\rm ES}^{\operatorname{R}}(T,k_\infty\mathcal{K}^{I_{\mathfrak{l}}})$. 
Note that $K\subset\mathcal{K}^{I_{\mathfrak{l}}}$. 
In either case, $(d_L)_L$ is an Euler system in the sense
of Rubin and satisfies
\[
\mathrm{ind}(d_K)(\Lambda_K)_{\mathfrak{r}}
=
\mathrm{ind}(c_K)(\Lambda_K)_{\mathfrak{r}}.
\]
It therefore suffices to prove that
\[
\mathrm{ind}(d_K)
\subset
{\operatorname{Char}}_{\Lambda_K}
(H^2_0(G_{k,S_K},{\mathbb{T}}_K))\Lambda_K[1/p]
\] 
for any $(d_L) \in \operatorname{ES}^{\mathrm{R}}(T)$. 
As in \cite[Definition~2.3.1]{rubinbook}, we define
\[
X(A):=
\ker\biggl(
H^2(G_{k,S_K},A)
\to
\bigoplus_{\mathfrak{q}\in S_K}H^2(G_{k_{\mathfrak{q}}},A)
\biggr)
\]
for any $G_{k,S_K}$-representation $A$. 
Fix a character
$\rho\colon\operatorname{Gal}(K/k)
\to\overline{\mathbb{Q}}_p^\times$.
Let $\pi_\rho\colon
\Lambda_K\otimes_{\mathcal{O}}\overline{\mathbb{Q}}_p
\to
\Lambda\otimes_{\mathcal{O}}\overline{\mathbb{Q}}_p$ denote the projection given by
$\pi_\rho([g])=\rho(g|_K)^{-1}[g|_{k_\infty}]$
for $g\in\operatorname{Gal}(k_\infty K/k)$.
Twisting $(d_L)_L$ by $\rho$ gives an Euler system
$(d_L^\rho)_L\in{\rm ES}^{\operatorname{R}}(T\otimes\rho)$
(see \cite[Section~2.4]{rubinbook}). 
By construction, we have
\[
\pi_\rho(\mathrm{ind}(d_K))
(\Lambda\otimes_{\mathcal{O}}\overline{\mathbb{Q}}_p)
=
\left(
\prod_{\mathfrak{q}\in S_K\setminus S_{K^{\ker(\rho)}}}
\pi_\rho(P_{\mathfrak{q}}(\mathrm{Fr}_{\mathfrak{q}}^{-1}))
\right)
\mathrm{ind}(d_k^\rho)
(\Lambda\otimes_{\mathcal{O}}\overline{\mathbb{Q}}_p).
\]
Therefore, \cite[Theorem~2.3.4]{rubinbook} shows that
\[
\pi_\rho(\mathrm{ind}(d_K))
(\Lambda\otimes_{\mathcal{O}}\overline{\mathbb{Q}}_p)
\subset
\left(
\prod_{\mathfrak{q}\in S_K\setminus S_{K^{\ker(\rho)}}}
\pi_\rho(P_{\mathfrak{q}}(\mathrm{Fr}_{\mathfrak{q}}^{-1}))
\right)
\cdot
{\operatorname{Char}}_{\Lambda\otimes_{\mathcal{O}}
\overline{\mathbb{Q}}_p}
(X({\mathbb{T}}\otimes_{\mathcal{O}}
\overline{\mathbb{Q}}_p\otimes\rho)).
\]
Proposition~\ref{prop:local_characteristic_ideal_H^2}
and Lemma~\ref{lem:acyclic_V_rho_ramified} imply
\begin{align*}
&\left(
\prod_{\mathfrak{q}\in S_K\setminus S_{K^{\ker(\rho)}}}
\pi_\rho(P_{\mathfrak{q}}(\mathrm{Fr}_{\mathfrak{q}}^{-1}))
\right)
\cdot
{\operatorname{Char}}_{\Lambda\otimes_{\mathcal{O}}
\overline{\mathbb{Q}}_p}
(X({\mathbb{T}}\otimes_{\mathcal{O}}
\overline{\mathbb{Q}}_p\otimes\rho))
\\
&\quad \subset
\pi_\rho\bigl(
{\operatorname{Char}}_{\Lambda_K\otimes_{\mathcal{O}}
\overline{\mathbb{Q}}_p}
(H^2_0(G_{k,S_K},{\mathbb{T}}_K
\otimes_{\mathcal{O}}\overline{\mathbb{Q}}_p))\bigr).
\end{align*}
Since $\rho$ is  an arbitrary character, it follows that $\mathrm{ind}(d_K)
\subset
{\operatorname{Char}}_{\Lambda_K}
(H^2_0(G_{k,S_K},{\mathbb{T}}_K))\Lambda_K[1/p]$. 
\end{proof}

\subsection{Determinant module}\label{sec:det}

\begin{lemma}\label{lem:codimension_one_global_amplitude}
Suppose that Hypothesis \ref{hyp_red} holds. 
For every $K\in\Omega$ and every prime ideal ${\mathfrak{r}}$ of $\Lambda_K$ of height at
most 1, the complex 
${\mathbf{R}\Gamma}(G_{k,S_K},{\mathbb{T}}_K) \otimes_{\Lambda_{K}} (\Lambda_K)_{{\mathfrak{r}}}$ has perfect amplitude in $[1,2]$.
\end{lemma}
\begin{proof}
When $H^0(G_k,T/\pi T)=0$, this lemma follows from Proposition~\ref{prop:perf-global}.
We assume that $\operatorname{rank}_{{\mathbb{Z}}_p}\operatorname{Gal}(k_\infty/k)\geq2$. 
Then this lemma follows from  Proposition~\ref{prop:q-modified_complex_properties} and  Lemma~\ref{lem:auxiliary_prime_for_localization}. 
\end{proof}

For $K\subset L$ in $\Omega$, we have  ${\mathbf{R}\Gamma}(G_{k,S_L},{\mathbb{T}}_L)\otimes^{\mathbb{L}}_{\Lambda_L}\Lambda_K
\stackrel{\sim}{\to} {\mathbf{R}\Gamma}(G_{k,S_L},{\mathbb{T}}_K)$ and 
\[
{\mathbf{R}\Gamma}(G_{k,S_K},{\mathbb{T}}_K)\to{\mathbf{R}\Gamma}(G_{k,S_L},{\mathbb{T}}_K)
\to\bigoplus_{{\mathfrak{q}}\in S_L\setminus S_K}
{\mathbf{R}\Gamma}_{/\mathrm{ur}}(G_{k_{\mathfrak{q}}},{\mathbb{T}}_K). 
\]
Since ${\mathbf{R}\Gamma}_{/\mathrm{ur}}(G_{k_{\mathfrak{q}}},{\mathbb{T}}_K)\cong H^2(G_{k_{\mathfrak{q}}},{\mathbb{T}}_K)[-2]$,  Proposition \ref{prop:local_characteristic_ideal_H^2} gives an identification 
\begin{align}\label{eq:identification_unramified_quotient_and_frobenius_polynomial}
{\det}^{-1}({\mathbf{R}\Gamma}_{/\mathrm{ur}}(G_{k_{\mathfrak{q}}},{\mathbb{T}}_K)) = P_{\mathfrak{q}}(\mathrm{Fr}_{\mathfrak{q}}^{-1})\Lambda_K \stackrel{\sim}{\to}\Lambda_K; \quad  P_{\mathfrak{q}}(\mathrm{Fr}_{\mathfrak{q}}^{-1})\mapsto 1.     
\end{align}
We then define transition maps  by
\begin{align*}
{\det}^{-1}({\mathbf{R}\Gamma}(G_{k,S_L},{\mathbb{T}}_L))
&\twoheadrightarrow {\det}^{-1}({\mathbf{R}\Gamma}(G_{k,S_L},{\mathbb{T}}_K))\\
&\cong {\det}^{-1}({\mathbf{R}\Gamma}(G_{k,S_K},{\mathbb{T}}_K))\otimes_{\Lambda_K}
\bigotimes_{{\mathfrak{q}}\in S_L\setminus S_K}
{\det}^{-1}({\mathbf{R}\Gamma}_{/\mathrm{ur}}(G_{k_{\mathfrak{q}}},{\mathbb{T}}_K))\\
&\cong {\det}^{-1}({\mathbf{R}\Gamma}(G_{k,S_K},{\mathbb{T}}_K)),
\end{align*}
where the last arrow uses \eqref{eq:identification_unramified_quotient_and_frobenius_polynomial}.
 Set
\[
\Delta_{{\mathcal{K}}}(T) := \varprojlim_{K\in\Omega}{\det}^{-1}({\mathbf{R}\Gamma}(G_{k,S_K},{\mathbb{T}}_K)).
\]
Since the transition maps are surjective, $\Delta_{{\mathcal{K}}}(T)$ is a free $\Lambda_{{\mathcal{K}}}$-module of rank 1. 

\begin{definition}
Throughout this paper, we put
\[
r := -\chi({\mathbf{R}\Gamma}(G_{k,S},T)) =  \sum_{v\mid\infty}\operatorname{rank}_{{\mathcal{O}}}H^0(G_{k_v},T^*(1)) \geq 0.
\]    
\end{definition}

We then have a canonical homomorphism 
\begin{align}\label{eq:hom_determinant_to_exteiror_bidual_K}
{\mathcal{E}}_K\colon 
{\det}^{-1}({\mathbf{R}\Gamma}(G_{k,S_K},{\mathbb{T}}_K))
\to\bigwedge_{Q(\Lambda_K)}^r
(Q(\Lambda_K)\otimes_{\Lambda_K}H_K).
\end{align}
Suppose that Hypothesis \ref{hyp_red} holds. 
Then Proposition~\ref{prop:determinant_to_exterior_bidual} and 
Lemma~\ref{lem:codimension_one_global_amplitude} show that
${\mathcal{E}}_K$ takes values in 
$\bigcap_{\Lambda_K}^r H_K \otimes_{\Lambda_{K}} (\Lambda_{K})_{{\mathfrak{r}}}$ at every prime ideal $\mathfrak{r} \subset \Lambda_{K}$ of height at most 1.
Since $\bigcap_{\Lambda_K}^r H_K$ is reflexive, it follows that ${\mathcal{E}}_K$ takes values in the  module $\bigcap_{\Lambda_K}^rH^1(G_{k,S_K},{\mathbb{T}}_K)$.

\begin{proposition}\label{prop:determinant_euler_system_controls_H^2}
Suppose that Hypothesis \ref{hyp_red} holds. 
The homomorphisms \eqref{eq:hom_determinant_to_exteiror_bidual_K} induce a canonical
$\Lambda_{{\mathcal{K}}}$-homomorphism
\[
{\mathcal{E}} \colon \Delta_{{\mathcal{K}}}(T)\to\mathrm{ES}_r(T).
\]
If $d=(d_K)_{K \in \Omega}$ is a basis of $\Delta_{{\mathcal{K}}}(T)$, then for any $K \in \Omega$, one has 
\[
\mathrm{Fitt}_{\Lambda_K}^0(H^2(G_{k,S_K},{\mathbb{T}}_K))^{**} =\mathrm{ind}({\mathcal{E}}(d)_K)^{**}.
\]
\end{proposition}
\begin{proof}
Define ${\mathcal{E}}(d)_K := {\mathcal{E}}_K(d_K)$.
The first assertion follows from the construction of the homomorphism ${\mathcal{E}}$; see \cite[Theorem 2.17]{BurnsSano2021}. 
For any prime ideal ${\mathfrak{r}} \subset \Lambda_{K}$ of height at most 1, Lemma~\ref{lem:codimension_one_global_amplitude} and Proposition~\ref{prop:determinant_to_exterior_bidual}(2) give 
\[
\mathrm{Fitt}_{\Lambda_K}^0(H^2(G_{k,S_K},{\mathbb{T}}_K)) (\Lambda_{K})_{\mathfrak{r}}
=\mathrm{ind}({\mathcal{E}}_K(d_K)) (\Lambda_{K})_{\mathfrak{r}}. 
\]
Hence the latter assertion follows from Lemma~\ref{lem:bidualeq}. 
\end{proof}

\begin{proposition}\label{prop:existence_of_primitive_euler_system}
Suppose that Hypothesis \ref{hyp_red} holds. 
Put $F_T := \prod_{{\mathfrak{q}}\in S\setminus S_{\operatorname{ram}}(k_{\infty}/k)}P_{\mathfrak{q}}(\mathrm{Fr}_{\mathfrak{q}}^{-1}) \in \Lambda_{{\mathcal{K}}}$. 
We then have 
\[
{\mathcal{E}}(\Delta_{{\mathcal{K}}}(T)) \subset F_T \cdot \mathrm{ES}_r(T). 
\]    
\end{proposition}
\begin{proof}
Choose a basis $d = (d_{K})_{K \in \Omega}$ of $\Delta_{{\mathcal{K}}}(T)$. 
Since $S_{\operatorname{ram}}(k_{\infty}/k) \neq \emptyset$, global duality  gives a surjection 
\[
H^2(G_{k,S_K},{\mathbb{T}}_K) \twoheadrightarrow \bigoplus_{{\mathfrak{q}}\in S\setminus S_{\operatorname{ram}}(k_{\infty}/k)}H^2(G_{k_{\mathfrak{q}}},{\mathbb{T}}_K). 
\]
Hence Propositions \ref{prop:char}, \ref{prop:local_characteristic_ideal_H^2}  and \ref{prop:determinant_euler_system_controls_H^2} give 
\begin{align*}
    \mathrm{ind}({\mathcal{E}}(d)_K)\subset \prod_{{\mathfrak{q}}\in S\setminus S_{\operatorname{ram}}(k_{\infty}/k)} \operatorname{Fitt}_{\Lambda_{K}}(H^2(G_{k_{\mathfrak{q}}},{\mathbb{T}}_K))^{**} \subset F_T\Lambda_K. 
\end{align*}
Since $F_T$ is a regular element of $\Lambda_K$ by  Proposition \ref{prop:local_characteristic_ideal_H^2}  
and ${\mathcal{E}}(d)_K$ is a homomorphism from $\bigwedge^r_{\Lambda_K}H_K^*$ to $\Lambda_K$, it follows that there exists a unique element $e_K \in \bigcap^r_{\Lambda_K}H_K$ such that 
\[
{\mathcal{E}}(d)_K = F_T e_K. 
\]
Since $F_T $ is invertible in $Q(\Lambda_{{\mathcal{K}}})$ and ${\mathcal{E}}(d) \in \operatorname{ES}_r(T)$, one has $(e_K)_{K \in \Omega} \in \operatorname{ES}_r(T)$. 
Thus ${\mathcal{E}}(\Delta_{{\mathcal{K}}}(T)) \subset F_T \cdot \mathrm{ES}_r(T)$. 
\end{proof}

\subsection{Structure of the module of Euler systems}

Here we use the vanishing of the $\mu$-invariant to show that $\operatorname{ES}_{r}(T)$ is free of rank 1.
To this end, we introduce the following hypotheses.

{
\renewcommand{\thetheorem}{(Tors)}
\begin{hypothesis}\label{hyp_tors}
For every $K\in\Omega$, the $\Lambda_K$-module
$H^2(G_{k,S_K},{\mathbb{T}}_K)$ is torsion. 
\end{hypothesis}
}

{
\renewcommand{\thetheorem}{($\mu=0$)}
\begin{hypothesis}\label{hyp_mu=0}
The $\Lambda_{\mathfrak{p}_{k}}$-module $H^2(G_{k,S},{\mathbb{T}})_{\mathfrak{p}_{k}}$ is torsion-free. 
\end{hypothesis}
}

\begin{remark}\label{remark:tors-mu}
Suppose that $k_\infty$ contains the cyclotomic
${\mathbb{Z}}_p$-extension $k_{\mathrm{cyc}}$ of $k$.
Then Hypotheses \ref{hyp_tors} and \ref{hyp_mu=0} follow from Iwasawa's classical
$\mu=0$ conjecture, which asserts that, for any number field $F$,
the Galois group of the maximal unramified abelian pro-$p$
extension of the cyclotomic ${\mathbb{Z}}_p$-extension of $F$
is finitely generated as a ${\mathbb{Z}}_p$-module.

The connection with Iwasawa's classical $\mu=0$ conjecture
was first established by Coates and Sujatha for elliptic curves
\cite[Theorem~3.4]{CoatesSujatha2005} and was subsequently
extended to general Galois representations by Sujatha and Witte
\cite{SujathaWitte2018}.
More precisely, if Iwasawa's classical $\mu=0$ conjecture holds
for $k(T/\pi T,\mu_p)$, then
\cite[Lemma~4.6 and Propositions~4.8 and~4.10]{SujathaWitte2018}
imply that $H^2(G_{k,S},{\mathbb{T}})$ is finitely generated over
${\mathcal{O}}[[\operatorname{Gal}(k_\infty/k_{\mathrm{cyc}})]]$.
Consequently, we have $H^2(G_{k,S},{\mathbb{T}})_{\mathfrak{p}_k}=0$.
By Corollary~\ref{cor:global_mu=0}, this implies that
both Hypotheses~\ref{hyp_mu=0} and~\ref{hyp_tors} hold.
In particular, by the theorem of Ferrero and Washington
\cite{FerreroWashington1979}, both hypotheses hold whenever
$k(T/\pi T)$ is an abelian extension of $\mathbb{Q}$. 
\end{remark}

\begin{theorem}\label{thm:structure_of_the_module_of_euler_systems}
Suppose that $r:=-\chi({\mathbf{R}\Gamma}(G_{k,S},T))>0$ and Hypotheses  \ref{hyp_k_infty}, \ref{hyp_V_infty}, 
 \ref{hyp_red}, \ref{hyp_tors}, and \ref{hyp_mu=0} hold. 
Then $\mathrm{ES}_r(T)$ is free of rank 1 over $\Lambda_{\mathcal{K}}$.
Moreover, one has 
\[
{\mathcal{E}}(\Delta_{\mathcal{K}}(T)) = F_{T} \cdot \mathrm{ES}_r(T), 
\]
where $F_{T} := \prod_{{\mathfrak{q}}\in S\setminus S_{\operatorname{ram}}(k_{\infty}/k)}P_{\mathfrak{q}}(\mathrm{Fr}_{\mathfrak{q}}^{-1})$. 
\end{theorem}
\begin{proof}
Since  $H^2(G_{k,S_K},{\mathbb{T}}_K)$ is torsion by Hypothesis \ref{hyp_tors}, 
it follows that $Q(\Lambda_K)\otimes_{\Lambda_K}\bigcap^r_{\Lambda_K} H_K$ is free of rank 1. 
By Proposition \ref{prop:existence_of_primitive_euler_system}, there is an 
Euler system $e = (e_K)_{K\in\Omega} \in \operatorname{ES}_r(T)$ such that 
\[
F_Te \cdot \Lambda_{{\mathcal{K}}} = \mathcal{E}(\Delta_{{\mathcal{K}}}(T)). 
\]
Each $e_K$ is a basis of $Q(\Lambda_K)\otimes_{\Lambda_K}\bigcap^r_{\Lambda_K} H_K$.
For any $c\in\mathrm{ES}_r(T)$, there is a unique $\alpha_K\in Q(\Lambda_K)$
with $c_K=\alpha_Ke_K$. 
Proposition \ref{prop:determinant_euler_system_controls_H^2} gives  
\[
F_{T} \cdot \mathrm{ind}(e_K)^{**}\Lambda_K[1/p]
= {\operatorname{Char}}_{\Lambda_K}(H^2(G_{k,S_K},{\mathbb{T}}_K))\Lambda_K[1/p].
\]
It follows from Proposition \ref{prop:euler_system_bound} that  
\[
\alpha_K\mathrm{ind}(e_K)^{**}\Lambda_K[1/p] \subset  {\operatorname{Char}}_{\Lambda_K}(H^2_{0}(G_{k,S_K},{\mathbb{T}}_K))\Lambda_K[1/p]. 
\]
Put $\mathfrak{a} := \prod_{\mathfrak{q} \in S_{\operatorname{ram}}(k_{\infty}/k)}\operatorname{Fitt}_{\Lambda_{\mathcal{K}}}^{0}(H^2(G_{k_{\mathfrak{q}}}, \mathbb{T}_{\mathcal{K}}))$. 
Since $\Lambda_K[1/p]$ is a regular ring, the definition of $H^2_{0}(G_{k,S_K},{\mathbb{T}}_K)$ gives 
\[
F_T  \mathfrak{a} \cdot {\operatorname{Char}}_{\Lambda_K}(H^2_{0}(G_{k,S_K},{\mathbb{T}}_K))\Lambda_K[1/p] \subset {\operatorname{Char}}_{\Lambda_K}(H^2(G_{k,S_K},{\mathbb{T}}_K))\Lambda_K[1/p]. 
\]
Thus we obtain 
\[
F_T  \mathfrak{a} \cdot \alpha_K\mathrm{ind}(e_K)^{**}\Lambda_K[1/p] \subset F_{T} \cdot \mathrm{ind}(e_K)^{**}\Lambda_K[1/p]. 
\]
Since $F_T$ is a regular element and $\Lambda_K[1/p]$ is normal, it follows that $ \mathfrak{a}\alpha_K \subset  \Lambda_K[1/p]$. 

By Hypothesis \ref{hyp_mu=0}, it follows from 
Corollary~\ref{cor:global_mu=0} that 
$H^2(G_{k,S_K},{\mathbb{T}}_K)_{\mathfrak{p}_K}=0$.
Hence Lemma~\ref{lem:codimension_one_global_amplitude} implies
that $H^1(G_{k,S_K},{\mathbb{T}}_K)_{\mathfrak{p}_K}$ is free of rank $r$
over $(\Lambda_K)_{\mathfrak{p}_K}$.
Consequently, by
Proposition~\ref{prop:determinant_euler_system_controls_H^2},
$F_Te_K$ generates $\left(\bigwedge_{\Lambda_K}^r H_K\right)_{\mathfrak{p}_K}$. 
Since $F_T$ is a unit in $(\Lambda_K)_{\mathfrak{p}_K}$
by Proposition~\ref{prop:local_H^2_mu=0},
$e_K$ also generates this module.
Thus the equality $c_K=\alpha_Ke_K$ implies that
$\alpha_K\in(\Lambda_K)_{\mathfrak{p}_K}$.

Let us show that $\Lambda_K[1/p] \cap (\Lambda_K)_{\mathfrak{p}_K} = \Lambda_K$. 
Take an element $x \in \Lambda_K[1/p] \cap (\Lambda_K)_{\mathfrak{p}_K}$. 
We apply \cite[\href{https://stacks.math.columbia.edu/tag/0AV8}{Tag 0AV8}]{stacks-project} to the inclusion
$M\hookrightarrow N$ with $R=M=\Lambda_K$ and $N=\Lambda_K+\Lambda_Kx\subset Q(\Lambda_K)$. 
Since $x\in(\Lambda_K)_{\mathfrak{p}_K}\cap\Lambda_K[1/p]$
and $\mathfrak{p}_K$ is the unique height-one prime ideal of
$\Lambda_K$ containing $p$, we have $M_{\mathfrak{r}}=N_{\mathfrak{r}}$ for every
prime ideal ${\mathfrak{r}} \subset \Lambda_{K}$ of height at most 1.
Moreover, since $\Lambda_K$ satisfies Serre's condition $(S_2)$,
we have $\operatorname{depth}_{R_{\mathfrak{r}}}M_{\mathfrak{r}}\geq2$ for every
prime ideal ${\mathfrak{r}}$ of height at least 2.
Since $N$ embeds into $R$, we also have
$\operatorname{Ass}_R(N)\subset \operatorname{Ass}_R(R)$.
Thus all the hypotheses of \cite[\href{https://stacks.math.columbia.edu/tag/0AV8}{Tag 0AV8}]{stacks-project} 
are satisfied, and hence $M=N$.
In particular, $x\in\Lambda_K$.

Therefore, we obtain $\mathfrak{a}\alpha_K \subset \Lambda_{K}$ for any $K \in \Omega$. 
For any $K\subset L$ in $\Omega$, the Euler system relations imply
\[
\bigl(\operatorname{pr}_{L/K}(\alpha_L)-\alpha_K\bigr)
\prod_{{\mathfrak{q}}\in S_L\setminus S_K}P_{\mathfrak{q}}(\mathrm{Fr}_{\mathfrak{q}}^{-1})e_K=0.
\]
The element $\prod_{{\mathfrak{q}}\in S_L\setminus S_K}P_{\mathfrak{q}}(\mathrm{Fr}_{\mathfrak{q}}^{-1})$ is regular and  $e_K$ is a basis  of $Q(\Lambda_K)\otimes_{\Lambda_K}\bigcap^r_{\Lambda_K} H_K$, so
$\operatorname{pr}_{L/K}(\alpha_L)=\alpha_K$.
Consequently, $\alpha :=(\alpha_K)_{K \in \Omega} \in Q(\Lambda_{\mathcal{K}})$ with  $\mathfrak{a}\alpha \subset \Lambda_{\mathcal{K}}$. 
It follows from Lemma \ref{lem:local_dual} that $(\mathfrak{a}\alpha)^{**} = \alpha \Lambda_{\mathcal{K}}$, and so $\alpha \in \Lambda_{\mathcal{K}}$. 
Since $c=\alpha e$, we conclude that $e$ is a basis of $\mathrm{ES}_r(T)$. 
\end{proof}

\section{Structure theorem without assuming \texorpdfstring{$\mu=0$}{mu=0}}\label{sec:without_mu}

In this section, we establish a result analogous to
Theorem~\ref{thm:structure_of_the_module_of_euler_systems}
under the standard hypotheses of the theory of Kolyvagin systems,
rather than assuming Hypothesis~\ref{hyp_mu=0}.

\subsection{Hypotheses}

For any $G_k$-representation $A$, we denote by $k(A)$  the
fixed field of the kernel $\ker(G_{k} \to \operatorname{Aut}(A))$. For any $K\in\Omega$,
define
\[
 E_K := Kk_\infty k(1)
        k\bigl(\mu_{p^\infty},({\mathcal{O}}_k^\times)^{1/p^\infty}\bigr), \qquad 
 \tilde{E}_K := E_Kk(T). 
\]
Here $k(1)$ is the maximal unramified abelian $p$-extension of $k$. 
For notational simplicity, we put 
\[
\mathbb{F} := \mathcal{O}/(\pi), \qquad 
\overline{T} := T/\pi T, \qquad 
\overline{T}^*(1) := \operatorname{Hom}_{\mathbb{F}}(\overline{T},\mathbb{F})(1).
\]

{
\renewcommand{\thetheorem}{(MR)}
\begin{hypothesis}\label{mu:hyp:arithmetic}\label{hyp}
\begin{itemize}
\item[(i)] $\overline{T}$ is an irreducible   $\mathbb{F}[G_k]$-module.
\item[(ii)] For each $K\in\Omega$, there exists $\tau_K \in G_{E_K}$ such that $T/(\tau_K - 1)T \cong {\mathcal{O}}$. 
\item[(iii)]  $H^1(\tilde{E}_k/k,\overline{T}^*(1))= H^1(\tilde{E}_k/k,\overline{T}) = 0$. 
\end{itemize}
\end{hypothesis}
}

\begin{lemma}\label{mu:lem:invariants}
Suppose that Hypothesis \ref{mu:hyp:arithmetic} holds. 
Then one has $H^0(G_k,\overline{T}) = H^0(G_k,\overline{T}^*(1)) = 0$. 
Moreover,  $H^1(\tilde{E}_K/k,\overline{T}^*(1)) = H^1(\tilde{E}_K/k,\overline{T}) = 0$ for all $K\in\Omega$. 
\end{lemma}

\begin{proof}
Let $X \in \{\overline{T}, \overline{T}^*(1)\}$. 
If $H^0(G_k, X ) \neq 0$, then Hypothesis \ref{mu:hyp:arithmetic}(i) shows that $X = \mathbb{F}$ is the trivial $G_k$-representation. 
Then a ${\mathbb{Z}}_p$-quotient of $\operatorname{Gal}(\tilde{E}_k/k)$ gives $\dim_{\mathbb{F}}H^1(\tilde{E}_k/k,\mathbb{F})\geq1$, contrary to Hypothesis \ref{mu:hyp:arithmetic}(iii). 
Since $K/k$ is abelian, the inflation--restriction exact sequence gives 
$0 =H^1(\tilde{E}_k/k,X) \stackrel{\sim}{\to} H^1(\tilde{E}_K/k,X)$. 
\end{proof}

\begin{lemma}\label{mu:lem:hyp_implication}
Suppose that Hypothesis~\ref{mu:hyp:arithmetic} holds.
Then Hypotheses~\ref{hyp_k_infty} and~\ref{hyp_red} hold.
Moreover, if $T\otimes_{\mathcal{O}} Q({\mathcal{O}})$ is irreducible as a
$Q({\mathcal{O}})[G_{k_\infty}]$-module, then
Hypothesis~\ref{hyp_V_infty} also holds.
\end{lemma}

\begin{proof}
Since $\operatorname{Gal}(k_\infty/k)$ is a pro-$p$ group,
Lemma~\ref{mu:lem:invariants} implies that
$H^0(G_{k_\infty},X)=0$ for each
$X\in\{\overline{T},\overline{T}^*(1)\}$.
Since
$\operatorname{Hom}(\operatorname{Gal}({\mathcal{K}}/k),\overline{\mathbb{F}}_p^\times)=\{1\}$,
Hypotheses~\ref{hyp_k_infty} and~\ref{hyp_red} hold.

Suppose now that $T\otimes_{\mathcal{O}} Q({\mathcal{O}})$ is irreducible as a
$Q({\mathcal{O}})[G_{k_\infty}]$-module.
By Hypothesis~\ref{mu:hyp:arithmetic}(ii), there exists
$\tau_k\in G_{E_k}$ such that
$T/(\tau_k-1)T\cong{\mathcal{O}}$.
Since $\tau_k\in G_{k_\infty}$, Schur's lemma gives
an injective $Q({\mathcal{O}})$-algebra homomorphism
\[
\operatorname{End}_{Q({\mathcal{O}})[G_{k_\infty}]}
(T\otimes_{\mathcal{O}} Q({\mathcal{O}}))\hookrightarrow
\operatorname{End}_{{\mathcal{O}}}
(T/(\tau_k-1)T) \otimes_{\mathcal{O}} Q({\mathcal{O}})
\cong Q({\mathcal{O}}).
\]
Thus $T\otimes_{\mathcal{O}} Q({\mathcal{O}})$ is absolutely irreducible
as a $Q({\mathcal{O}})[G_{k_\infty}]$-module, which implies that 
Hypothesis~\ref{hyp_V_infty}(i) holds. 
Let $\rho$ be a finite-order character of $\operatorname{Gal}({\mathcal{K}}/k)$
and let $K_\rho := {\mathcal{K}}^{\ker(\rho)} \in\Omega$. 
By Hypothesis~\ref{mu:hyp:arithmetic}(ii), there exists
$\tau_{K_\rho}\in G_{E_{K_\rho}}$ such that
$T/(\tau_{K_\rho}-1)T\cong{\mathcal{O}}$. 
Since $\rho(\tau_{K_\rho})=1$, we may take $\tau_\rho := \tau_{K_\rho}$ in
Hypothesis~\ref{hyp_V_infty}(ii). 
This completes the proof. 
\end{proof}

\subsection{Main result}

Recall that $\mathfrak{p}_K := \ker\left(\Lambda_K \to \mathbb{F}[[\Gamma]]\right)$ for any $K \in \Omega$, where $\Gamma = \operatorname{Gal}(k_\infty/k)$.

\begin{theorem}\label{mu:thm:main}
Suppose that $r := -\chi({\mathbf{R}\Gamma}(G_{k,S},T))  >0$ and that Hypotheses \ref{hyp_tors} and \ref{mu:hyp:arithmetic} hold. 
For every $K \in \Omega$ and every $(c_K)_{K \in \Omega} \in\mathrm{ES}_r(T)$, one has $c_K\in\operatorname{im}({\mathcal{E}}_K)_{\mathfrak{p}_K}$. 
\end{theorem}

The proof of Theorem \ref{mu:thm:main} is given in Section \ref{mu:sec:main-proof}. 
As mentioned in the introduction, the proof of Theorem \ref{mu:thm:main} is
based on the arguments developed by Bullach and Burns
in \cite{BullachBurns2026}.

\begin{theorem}\label{mu:thm:structure}
Suppose that 
\begin{itemize}
    \item $r := -\chi({\mathbf{R}\Gamma}(G_{k,S},T))  >0$, 
    \item $T\otimes_{\mathcal{O}} Q({\mathcal{O}})$ is irreducible as a
$Q({\mathcal{O}})[G_{k_\infty}]$-module, 
\item Hypotheses    \ref{hyp_tors} and \ref{mu:hyp:arithmetic} hold. 
\end{itemize}
Then $\mathrm{ES}_r(T)$ is free of rank 1 over $\Lambda_{\mathcal{K}}$.
Moreover, one has 
\[
{\mathcal{E}}(\Delta_{\mathcal{K}}(T)) = F_{T} \cdot \mathrm{ES}_r(T), 
\]
where $F_{T} := \prod_{{\mathfrak{q}}\in S\setminus S_{\mathrm{ram}}(k_{\infty}/k)}P_{\mathfrak{q}}(\mathrm{Fr}_{\mathfrak{q}}^{-1})$. 
\end{theorem}

\begin{proof}
We use the same notation as in the proof of
Theorem~\ref{thm:structure_of_the_module_of_euler_systems}.
By Lemma~\ref{mu:lem:hyp_implication}, the argument in the proof
of Theorem~\ref{thm:structure_of_the_module_of_euler_systems} shows that $\mathfrak{a} \alpha_K\subset \Lambda_K[1/p]$. 
Here $\mathfrak{a} \subset \Lambda_{\mathcal{K}}$ is the ideal defined in the proof of Theorem~\ref{thm:structure_of_the_module_of_euler_systems}. 
Moreover, Theorem~\ref{mu:thm:main}, together with the equality
$c_K=\alpha_Ke_K$, implies that
$\alpha_K\in(\Lambda_K)_{\mathfrak{p}_K}$.
Consequently, we have $\mathfrak{a}\alpha_K \subset \Lambda_K[1/p]\cap(\Lambda_K)_{\mathfrak{p}_K}
=\Lambda_K$. 
The remainder of the proof is identical to that of
Theorem~\ref{thm:structure_of_the_module_of_euler_systems}.
\end{proof}

\subsection{Preliminaries}\label{mu:sec:preliminaries}

Throughout the following discussion, fix $K \in \Omega$ and 
assume that $r>0$ and that Hypotheses \ref{hyp_tors} and \ref{mu:hyp:arithmetic} hold. 
Recall that $\Gamma =\operatorname{Gal}(k_\infty/k)$, and fix an isomorphism 
\[
\operatorname{Gal}(k_\infty K/k) \cong \Gamma \times \Delta_K, \qquad \Delta_K := \operatorname{Gal}(k_\infty K/k_{\infty}). 
\]

\begin{lemma}\label{mu:lem:direction}
There exists a quotient $\Gamma\twoheadrightarrow\Gamma^\circ\cong{\mathbb{Z}}_p$ such that the image of the decomposition subgroup of $\Gamma$ at every prime of $k$ is nontrivial. 
\end{lemma}
\begin{proof}
For each prime $v$ of $k$, choose a nonzero element $g_v$ of the 
decomposition subgroup at $v$. The homomorphisms in $\operatorname{Hom}_{{\mathbb{Z}}_p}(\Gamma,{\mathbb{Z}}_p)$ that annihilate $g_v$ form a ${\mathbb{Z}}_p$-submodule of rank $\operatorname{rank}_{{\mathbb{Z}}_p}\Gamma-1$, and hence have Haar measure zero. 
Since there are only countably many primes of $k$,  there exists a surjective homomorphism $\Gamma\twoheadrightarrow{\mathbb{Z}}_p$ that is nonzero on every $g_v$. 
\end{proof}

In this section, we fix a quotient $\Gamma^\circ$ of $\Gamma$ in Lemma \ref{mu:lem:direction}. 
Define 
\[
 \overline{\Lambda}^{\circ} := \mathbb{F}[[\Gamma^\circ]],\qquad
 \mathfrak{P}_K := \ker\bigl(\Lambda_K\to\overline{\Lambda}^{\circ}\bigr). 
\]
Note that $\overline{\Lambda}^{\circ} \cong \mathbb{F}[[u]]$ is a discrete valuation ring and $\mathfrak{p}_K\subset\mathfrak{P}_K$. 
We also put 
\[
 \Lambda_{K,i} := ({\mathcal{O}}/p^i{\mathcal{O}})[\Delta_K\times\Gamma/\Gamma^{p^i}], \qquad 
 \overline{\Lambda}^{\circ}_{i} := \mathbb{F}[\Gamma^\circ/(\Gamma^\circ)^{p^i}]
      \cong\mathbb{F}[u]/(u^{p^i}). 
\]
We have a surjection $\Lambda_{K,i}\twoheadrightarrow\overline{\Lambda}^{\circ}_i$. 
Put 
\[
A_i :={\mathbb{T}}_K\otimes_{\Lambda_K}\Lambda_{K,i}, \qquad 
\overline{A}^{\circ}_i := {\mathbb{T}}_K\otimes_{\Lambda_K}\overline{\Lambda}^\circ_i.
\]
Note that  $\overline{A}^{\circ}_i$ is not the residual representation. 
Let $F_i := (Kk_\infty)^{\Gamma^{p^i}}$ be the field whose Galois group over $k$ is 
$\Delta_K \times \Gamma/\Gamma^{p^i}$.
For all sufficiently large $i$, one has $K \subset F_i$. 
For each $i\geq1$, put
\[
L_i :=
F_i k(1) k(T/p^iT)
k\bigl(\mu_{p^i},
({\mathcal{O}}_k^\times)^{1/p^i}\bigr).
\]
Then $L_i/k$ is a finite Galois extension such that $G_{L_i}$
acts trivially on $A_i$, and
\[
L_i\subset L_{i+1},
\qquad
\bigcup_{i\geq1}L_i= \tilde{E}_K.
\]
Define
\[
{\mathcal{Q}}_i := 
\left\{
{\mathfrak{q}}\notin S_K \, \middle| \,
\begin{array}{l}
{\mathfrak{q}} \text{ is unramified in }L_i,\\
\operatorname{Fr}_{\mathfrak{q}}
\text{ is conjugate to }\tau_{K}
\text{ in }\operatorname{Gal}(L_i/k)
\end{array}
\right\}.
\]
Let ${\mathcal{N}}_i$ be the set of squarefree products of primes in ${\mathcal{Q}}_i$. 
By the Chebotarev density theorem, ${\mathcal{Q}}_i$ is an infinite set. 
Furthermore, for any $\mathfrak{q} \in {\mathcal{Q}}_i$, one has 
\[
H_{\operatorname{ur}}^1(G_{k_{\mathfrak{q}}}, A_i)\cong \Lambda_{K, i},
\qquad
H_{\mathrm{tr}}^1(G_{k_{\mathfrak{q}}}, A_i)\cong \Lambda_{K, i}. 
\]
See \cite[Definition 1.1.6 and Lemmas 1.2.1, 1.2.3, and 1.2.4]{MRkoly}. 
Put 
\begin{align*}
{\mathcal{X}}_K := \bigoplus_{v\in S_K}H^2(G_{k_v},{\mathbb{T}}_K), \qquad 
{\mathcal{X}}_{K,i} := {\mathcal{X}}_K\otimes_{\Lambda_K}\Lambda_{K,i}
\cong \bigoplus_{v\in S_K}H^2(G_{k_v},A_i).     
\end{align*}

\begin{lemma}\label{mu:lem:finite-support}
For every prime $v$, one has $H^2(G_{k_v},{\mathbb{T}}_K)_{\mathfrak{P}_K}=0$.
\end{lemma}
\begin{proof}
Since no prime splits completely in $\Gamma^\circ$, this lemma follows from the same argument as in the proof of Proposition \ref{prop:local_H^2_mu=0}. 
\end{proof}

\begin{lemma}\label{mu:lem:X}
One has $\operatorname{Fitt}_{\Lambda_K}^0({\mathcal{X}}_K) \not\subset \mathfrak{P}_K$.     
\end{lemma}
\begin{proof}
Lemma~\ref{mu:lem:finite-support} gives
$H^2(G_{k_v},{\mathbb{T}}_K)_{\mathfrak{P}_K}=0$ for every $v\in S_K$. 
Hence $({\mathcal{X}}_K)_{\mathfrak{P}_K}=0$. 
It follows that $\operatorname{Fitt}_{\Lambda_K}^0({\mathcal{X}}_K) \not\subset \mathfrak{P}_K$. 
\end{proof}

\begin{lemma}\label{mu:lem:Y}
The ideal $\operatorname{Fitt}^0_{\overline{\Lambda}^\circ}(\operatorname{Tor}_1^{\Lambda_K}({\mathcal{X}}_K,\overline{\Lambda}^\circ))$ is  nonzero. \end{lemma}
\begin{proof}
By Lemma~\ref{mu:lem:finite-support}, one has  
$\operatorname{Tor}_1^{\Lambda_K}({\mathcal{X}}_K,\overline{\Lambda}^\circ) \otimes_{\overline{\Lambda}^\circ}Q(\overline{\Lambda}^\circ)
 \cong\operatorname{Tor}_1^{(\Lambda_K)_{\mathfrak{P}_K}}
 \bigl(0, Q(\overline{\Lambda}^\circ)\bigr)=0$. 
Hence $\operatorname{Fitt}^0_{\overline{\Lambda}^\circ}(\operatorname{Tor}_1^{\Lambda_K}({\mathcal{X}}_K,\overline{\Lambda}^\circ))$  is nonzero. 
\end{proof}

\begin{lemma}\label{mu:lem:tor_limit_proof}
For any  $i\ge1$, one has
\[
 \operatorname{Fitt}_{\Lambda_K}^0({\mathcal{X}}_K)  \operatorname{Fitt}_{\overline{\Lambda}^{\circ}}^0
 \bigl(\operatorname{Tor}_1^{\Lambda_K}({\mathcal{X}}_K,\overline{\Lambda}^{\circ})\bigr)\overline{\Lambda}_i^\circ
 \subset
 \operatorname{Fitt}_{\overline{\Lambda}_i^\circ}^0
 \bigl(\operatorname{Tor}_1^{\Lambda_{K,i}}({\mathcal{X}}_{K,i},\overline{\Lambda}_i^\circ)\bigr).
\]
\end{lemma}
\begin{proof}
Let $u \in \overline{\Lambda}^{\circ}$ be a uniformizer. 
The exact sequence $0\to\overline{\Lambda}^\circ
\stackrel{u^{p^i}}{\to}\overline{\Lambda}^\circ
\to\overline{\Lambda}_i^\circ\to0$ gives an exact sequence
\[
0\to 
\operatorname{Tor}_1^{\Lambda_K}
({\mathcal{X}}_K,\overline{\Lambda}^\circ)
\otimes_{\overline{\Lambda}^\circ}\overline{\Lambda}_i^\circ
\to
\operatorname{Tor}_1^{\Lambda_K}
({\mathcal{X}}_K,\overline{\Lambda}_i^\circ)
\to 
({\mathcal{X}}_K\otimes_{\Lambda_K}\overline{\Lambda}^\circ)[u^{p^i}]
\to0.
\]
Since $\operatorname{rank}_{\overline{\Lambda}^{\circ}}({\mathcal{X}}_K\otimes_{\Lambda_K}\overline{\Lambda}^{\circ})=0$ by Lemma~\ref{mu:lem:finite-support}, the elementary divisor theorem over $\overline{\Lambda}^{\circ}=\mathbb{F}[[u]]$ gives
\[
 \operatorname{Fitt}_{\overline{\Lambda}_i^\circ}^0
 \bigl(({\mathcal{X}}_K\otimes_{\Lambda_K}\overline{\Lambda}^{\circ})[u^{p^i}]\bigr)
 =\operatorname{Fitt}_{\Lambda_K}^0({\mathcal{X}}_K)\overline{\Lambda}_i^\circ.
\]
It follows that 
\[
 \operatorname{Fitt}_{\Lambda_K}^0({\mathcal{X}}_K) \cdot \operatorname{Fitt}_{\overline{\Lambda}^{\circ}}^0
 \bigl(\operatorname{Tor}_1^{\Lambda_K}({\mathcal{X}}_K,\overline{\Lambda}^{\circ})\bigr)\overline{\Lambda}_i^\circ
 \subset \operatorname{Fitt}_{\overline{\Lambda}_i^\circ}^{0}(\operatorname{Tor}_1^{\Lambda_K}
({\mathcal{X}}_K,\overline{\Lambda}_i^\circ)). 
\]
Moreover, the change-of-rings spectral sequence
\[
\operatorname{Tor}_a^{\Lambda_{K,i}}
(
\operatorname{Tor}_b^{\Lambda_K}({\mathcal{X}}_K,\Lambda_{K,i}),
\overline{\Lambda}_i^\circ) \ 
\Rightarrow \ 
\operatorname{Tor}_{a+b}^{\Lambda_K}
({\mathcal{X}}_K,\overline{\Lambda}_i^\circ)
\]
gives a surjection $\operatorname{Tor}_1^{\Lambda_K}
({\mathcal{X}}_K,\overline{\Lambda}_i^\circ)
\twoheadrightarrow 
\operatorname{Tor}_1^{\Lambda_{K,i}}
({\mathcal{X}}_{K,i},\overline{\Lambda}_i^\circ)$. 
Hence we obtain the desired inclusion. 
\end{proof}

\subsubsection{Selmer structures}

Here we define the Selmer structures used in this section.
Throughout this paper, we assume that the basic notions of
the theory of Kolyvagin systems are known to the reader.
For the relevant background, we refer to \cite{MRkoly}
and \cite{BSSgeneral}.

\begin{definition}
For every integer $i \geq 1$, let ${\mathcal{F}}_i$ denote the $S_K$-relaxed Selmer structure on
$A_i$, namely, 
\[
H^1_{{\mathcal{F}}_i}(G_{k_v},A_i) :=
\begin{cases}
H^1(G_{k_v},A_i) & \text{if} \quad v \in S_K,\\
H^1_{\mathrm{ur}}(G_{k_v},A_i) & \text{if} \quad v \not\in S_{K}. 
\end{cases}
\]
Let ${\mathcal{G}}_i$ be the $S_K$-relaxed Selmer structure on $\overline{A}^{\circ}_i$. 
\end{definition}

\begin{definition}
 For any Selmer structure ${\mathcal{G}}$ on $\overline{A}^{\circ}_i$,  we also denote by ${\mathcal{G}}$ the induced Selmer structure from ${{\mathcal{G}}}$ on $\overline{T}$, that is, $H^1_{{\mathcal{G}}}(G_{k_v}, \overline{T}) := \operatorname{im}(H^1_{{\mathcal{G}}}(G_{k_v}, \overline{A}^{\circ}_i) \to H^1(G_{k_v}, \overline{T}))$. 
\end{definition}

\begin{definition}
    We say that a Selmer structure $\mathcal{F}'$ on $A_i$ or $\overline{A}^{\circ}_i$ is a modification of a Selmer structure ${\mathcal{F}}$ if there are pairwise relatively prime ideals $\mathfrak{a}$, $\mathfrak{b}$, and $\mathfrak{c}$ in ${\mathcal{N}}_i$ such that ${\mathcal{F}}' = {\mathcal{F}}^{\mathfrak{a}}_{\mathfrak{b}}(\mathfrak{c})$. 
    We say that $\mathfrak{a}\mathfrak{b}\mathfrak{c}$ is the support of the modification ${\mathcal{F}}'$. 
    See \cite[Example 2.1.8]{MRkoly} or \cite[\S3.1.3]{BSSgeneral} for the definition of ${\mathcal{F}}^{\mathfrak{a}}_{\mathfrak{b}}(\mathfrak{c})$. 
\end{definition}

\begin{lemma}\label{mu:lem:socle_proof}
For any Selmer structure ${\mathcal{G}}$ on $\overline{A}^{\circ}_i$, one has $H^1_{{\mathcal{G}}^*}(G_{k}, \overline{T}^*(1))
 \cong H^1_{{\mathcal{G}}^*}(G_{k}, (\overline{A}^{\circ}_i)^*(1))[u]$. 
 Here $u$ denotes a generator of the maximal ideal of $\overline{\Lambda}_i^{\circ}$. 
 In particular, $H^1_{{\mathcal{G}}^*}(G_{k}, \overline{T}^*(1)) = 0$ if and only if $H^1_{{\mathcal{G}}^*}(G_{k}, (\overline{A}^{\circ}_i)^*(1)) = 0$. 
\end{lemma}
\begin{proof}
This is  \cite[Corollary~3.8]{BSSgeneral}. 
\end{proof}

\begin{lemma}\label{mu:lem:positive}
One has 
$\dim_{\mathbb{F}}H^1_{{\mathcal{G}}_i}(G_{k},\overline{T})
 -\dim_{\mathbb{F}}H^1_{{\mathcal{G}}_i^*}(G_{k},\overline{T}^*(1)) \geq r>0$. 
\end{lemma}
\begin{proof}
   For a prime $v\in S_K$, set $\delta_{i,v}:=\dim_{\mathbb{F}}\operatorname{coker}
 \bigl(H^1(G_{k_v},\overline{A}^{\circ}_i)
                  \to H^1(G_{k_v},\overline{T})\bigr)$. 
It follows from the Greenberg--Wiles formula
(see \cite[Theorem~2.19]{DDT} or \cite[Proposition 2.3.5]{MRkoly}) that 
\begin{align*}
 &\dim_{\mathbb{F}}H^1_{{\mathcal{G}}_i}(G_{k},\overline{T})
   -\dim_{\mathbb{F}}H^1_{{\mathcal{G}}_i^*}(G_{k},\overline{T}^*(1))
   \\
 &= - \sum_{v \mid \infty}  \dim_{\mathbb{F}} H^0(G_{k_{v}}, \overline{T}) + \sum_{v\in S_K}
   \bigl( \dim_{\mathbb{F}} H^1_{\mathcal{G}_{i}}(G_{k_{v}}, \overline{T})
                                             - \dim_{\mathbb{F}} H^0(G_{k_{v}}, \overline{T})\bigr).    
\end{align*}
Local Tate duality and the local Euler--Poincar\'e characteristic
formula give 
\begin{align*}
   \sum_{v\in S_K}
   \bigl( \dim_{\mathbb{F}} H^1_{\mathcal{G}_{i}}(G_{k_{v}}, \overline{T})
                                             - \dim_{\mathbb{F}} H^0(G_{k_{v}}, \overline{T})\bigr)    
&=    \sum_{v\in S_K}
   \bigl( \dim_{\mathbb{F}} H^1(G_{k_{v}}, \overline{T}) - \delta_{i,v}
                                             - \dim_{\mathbb{F}} H^0(G_{k_{v}}, \overline{T})\bigr)             
\\
&= [k:\mathbb{Q}]\dim_{\mathbb{F}}\overline{T} + \sum_{v\in S_K}
   \bigl( \dim_{\mathbb{F}} H^0(G_{k_{v}}, \overline{T}^*(1)) - \delta_{i,v}\bigr). 
\end{align*}
Since $[k:\mathbb{Q}]\dim_{\mathbb{F}}\overline{T} - \sum_{v \mid \infty}  \dim_{\mathbb{F}} H^0(G_{k_{v}}, \overline{T}) = r$ by definition, we obtain 
\[
\dim_{\mathbb{F}}H^1_{{\mathcal{G}}_i}(G_{k},\overline{T})
   -\dim_{\mathbb{F}}H^1_{{\mathcal{G}}_i^*}(G_{k},\overline{T}^*(1)) = r + \sum_{v\in S_K}
   \bigl( \dim_{\mathbb{F}} H^0(G_{k_{v}}, \overline{T}^*(1)) - \delta_{i,v}\bigr). 
\]
Local duality gives $\delta_{i,v}   \leq \dim_{\mathbb{F}}H^2(G_{k_v},\overline{A}^{\circ}_i)[u] = \dim_{\mathbb{F}}H^0(G_{k_v},\overline{T}^*(1))$. 
This completes the proof. 
\end{proof}

\subsubsection{Twists and Kolyvagin derivatives}\label{mu:sec:derivative}

\begin{lemma}\label{mu:lem:generic-character}
For every integer $i\geq1$, there exists a continuous character
$\psi_i\colon\Gamma^\circ\to1+p^i{\mathcal{O}}$ such that, for every prime
$v\notin S_K$, no eigenvalue of
$\psi_i(\operatorname{Fr}_v)^{-1}\operatorname{Fr}_v$
on $T$ is a root of unity of $p$-power order.
\end{lemma} 
\begin{proof}
Choose an integer $c$ so that $\exp \colon \pi^c{\mathcal{O}} \to 1+\pi^c{\mathcal{O}}$ is injective. 
Let $\gamma^\circ$ be a topological generator of $\Gamma^{\circ}$.  
For  $a \in p^i{\mathcal{O}}\cap\pi^c{\mathcal{O}}$, define $\psi_a \colon \Gamma^{\circ} \to 1+p^{i}\mathcal{O}$ by  $\psi_a(\gamma^\circ) := \exp(a)$.  

It follows from Lemma~\ref{mu:lem:direction} that $\operatorname{Fr}_v \neq 1$ in $\Gamma^{\circ}$.  
For each prime $v\notin S_K$, let $\lambda$ be an
eigenvalue of $\operatorname{Fr}_v$ on
$T$, and let $\zeta$ denote a root of
unity of $p$-power order. 
Since one can write $\psi_a(\operatorname{Fr}_v)=\exp(ab_v)$ with $b_v \neq 0$, 
the eigenvalue $\psi_a(\operatorname{Fr}_v)^{-1}\lambda$ equals $\zeta$ if and only if $\exp(ab_v)=\lambda\zeta^{-1}$. 
Since $b_v\neq0$ and the exponential map is injective
on $p^i{\mathcal{O}}\cap\pi^c{\mathcal{O}}$, this equation has at most
one solution $a(v,\lambda,\zeta) \in p^i{\mathcal{O}}\cap\pi^c{\mathcal{O}}$.
There are only countably many triples $(v,\lambda,\zeta)$,
whereas $p^i{\mathcal{O}}\cap\pi^c{\mathcal{O}}$ is uncountable.
Hence we can choose $a$ such that no eigenvalue of
$\psi_a(\operatorname{Fr}_v)^{-1}\operatorname{Fr}_v$
is a root of unity of $p$-power order for any
prime $v\notin S_K$.
\end{proof}

\begin{lemma}\label{mu:lem:twisting}
Let $\psi\colon\Gamma^\circ\to{\mathcal{O}}^\times$
be a continuous character, and put
$T(\psi):=T\otimes \psi^{-1}$.
Then $\psi$ induces an isomorphism
\[
\operatorname{Tw}_\psi\colon \operatorname{ES}_r(T) \stackrel{\sim}{\to} \operatorname{ES}_r(T(\psi)).
\]
More precisely, for every $F \in \Omega$, let
\[
\vartheta_{\psi,F}\colon \Lambda_F \stackrel{\sim}{\to} \Lambda_F; 
\quad
[g]\mapsto \psi(g)[g],
\]
where $\psi$ is viewed as a character of $\operatorname{Gal}(Fk_\infty/k)$ via the natural projection to $\Gamma^\circ$.
Identify $\Lambda_F^\iota$ with $\Lambda_F$ by $a\mapsto\iota(a)$.
Then
\[
\operatorname{Tw}_\psi((c_F)_{F\in\Omega}) := (c_F^\psi)_{F\in\Omega}; \quad  
c_F^\psi := \operatorname{Tw}_{\psi,F}^{(r)}(c_F), 
\]
where $\operatorname{Tw}_{\psi,F}^{(r)}$ is the $\vartheta_{\psi, F}$-semilinear
isomorphism induced by $\mathbb{T}_F \to \mathbb{T}_F(\psi) := T(\psi) \otimes \Lambda_{F}^{\iota};  t\otimes a \mapsto t\otimes\vartheta_{\psi,F}(a)$. 
\end{lemma}

\begin{proof}
Define $u_{\psi, F} \colon \mathbb{T}_F \to \mathbb{T}_F(\psi)$ by 
$t\otimes a \mapsto  t\otimes \vartheta_{\psi, F}(a)$. 
Then for every $g\in G_k$, one has 
\[
u_{\psi,F}(g(t\otimes a))
= gt\otimes\vartheta_{\psi, F}([g]^{-1}a)
=\psi(g)^{-1}gt\otimes
[g]^{-1}\vartheta_{\psi, F}(a)
=g \cdot u_{\psi,F}(t\otimes a).
\]
Thus $u_{\psi,F}$ is $G_k$-equivariant and induces a $\vartheta_{\psi, F}$-semilinear isomorphism
\[
u_{\psi,F} \colon H^1(G_{k,S_F},\mathbb{T}_F) \stackrel{\sim}{\to}  H^1(G_{k,S_F},\mathbb{T}_F(\psi)).
\]
Put $H_F := H^1(G_{k,S_F},\mathbb{T}_F)$ and $H_F^\psi := H^1(G_{k,S_F},\mathbb{T}_F(\psi))$. 
For any $\varphi\in H_F^*$, define $\varphi^\psi := \vartheta_{\psi, F} \circ\varphi\circ u_{\psi,F}^{-1}
\in (H_F^\psi)^*$. This gives a $\vartheta_{\psi, F}$-semilinear
isomorphism
\[
\operatorname{Tw}_{\psi, F}^{(r)}\colon
\bigcap_{\Lambda_F}^r H_F
\stackrel{\sim}{\to} \bigcap_{\Lambda_F}^r H_F^\psi; \quad \operatorname{Tw}_{\psi,F}^{(r)}(x)
(\varphi_1^\psi\wedge\cdots\wedge\varphi_r^\psi) =
\vartheta_{\psi, F}\bigl(
x(\varphi_1\wedge\cdots
\wedge\varphi_r)
\bigr).
\]
It remains to verify that these isomorphisms preserve the Euler system relations.
For every prime $v \not\in S$ of $k$, let $P_v^T(x) :=
\det\left(1-x\operatorname{Fr}_v^{-1}\mid T^*(1)\right)$. 
Since $T(\psi)^*(1)=T^*(1)\otimes\psi$, we have $P_v^{T(\psi)}(x) = P_v^T(\psi(\operatorname{Fr}_v)^{-1}x)$. 
Consequently,
\[
\vartheta_{\psi,F}\left(P_v^T([\operatorname{Fr}_v]^{-1})\right) =
P_v^T\left(\psi(\operatorname{Fr}_v)^{-1}[\operatorname{Fr}_v]^{-1}\right) =
P_v^{T(\psi)}([\operatorname{Fr}_v]^{-1}). 
\]
Hence we obtain the desired isomorphism $\operatorname{Tw}_\psi\colon
\operatorname{ES}_r(T) \stackrel{\sim}{\to} \operatorname{ES}_r(T(\psi))$. 
\end{proof}

\begin{proposition}\label{mu:prop:derivatives}
Let $i\geq1$ be an integer. 
Then there exists a homomorphism 
\[
\mathcal{D} \colon \operatorname{ES}_r(T) \to \operatorname{KS}_r(A_i, \mathcal{F}_{i}, {\mathcal{Q}}_i)
\]
such that $\mathcal{D}((c_K)_{K \in \Omega})_{1} = \operatorname{pr}_i(c_K)$. 
Here we write $\operatorname{pr}_i\colon
\bigcap_{\Lambda_K}^r H^1(G_{k,S_K},{\mathbb{T}}_K)
\to
\bigcap_{\Lambda_{K,i}}^r H^1(G_{k,S_K},A_i)$ for the canonical homomorphism. 
\end{proposition}
\begin{proof}
Take a continuous character $\psi_i\colon\Gamma^\circ\to1+p^i{\mathcal{O}}$ in Lemma \ref{mu:lem:generic-character}. 
Then $T(\psi_i) := T\otimes\psi_i^{-1}$  satisfies  \cite[Hypothesis~6.14]{BSSgeneral} by Lemma \ref{mu:lem:generic-character}. 
Moreover, $T(\psi_i)$ satisfies \cite[Hypothesis~6.6]{BSSgeneral}; see also \cite[Remark~6.8]{BSSgeneral}.  
Since $\psi_i \equiv 1 \pmod{p^i}$, the representation $A_i$ is a quotient of $T(\psi_i) \otimes \Lambda_K^{\iota}$. 
Hence this proposition follows from \cite[Theorem~6.15 and Corollary~6.16]{BSSgeneral} and Lemma \ref{mu:lem:twisting}. 
\end{proof}

\subsubsection{Determinant modules}

We next describe the modified complexes used in the determinant construction. 
For ${\mathfrak{n}}\in{\mathcal{N}}_i$, put
\[
S_K({\mathfrak{n}}) := S_K\cup\{ {\mathfrak{q}}\mid{\mathfrak{n}}\}.
\]

\begin{definition}
For ${\mathfrak{n}}\in{\mathcal{N}}_i$, define
\[
C_{i}^{{\mathfrak{n}}}
:=
\operatorname{Cone}\bigl(
{\mathbf{R}\Gamma}(G_{k,S_K({\mathfrak{n}})},A_i)[1]
\to
\bigoplus_{{\mathfrak{q}}\mid{\mathfrak{n}}}H^2(G_{k_{\mathfrak{q}}},A_i)[-1]
\bigr)[-1].
\]
For a modification ${\mathcal{G}} = ({\mathcal{F}}_{i})_{\mathfrak{b}}^{\mathfrak{a}}(\mathfrak{c})$
with support ${\mathfrak{n}}=\mathfrak{a}\mathfrak{b}\mathfrak{c}$, put
\[
C_i({\mathcal{G}}):=\operatorname{Cone}\Biggl(
C_i^{\mathfrak{n}}\to\bigoplus_{{\mathfrak{q}}\mid{\mathfrak{n}}}
\frac{H^1(G_{k_{\mathfrak{q}}},A_i)}{H^1_{{\mathcal{G}}}(G_{k_{\mathfrak{q}}},A_i)}[0]
\Biggr)[-1]. 
\]
Here the map is induced by $(\tau_{\leq1}{\mathbf{R}\Gamma}(G_{k_{\mathfrak{q}}},A_i))[1]\to H^1(G_{k_{\mathfrak{q}}},A_i)[0]$.
\end{definition}

\begin{lemma}\label{mu:lem:boundary_removed}
For every modification ${\mathcal{G}} = ({\mathcal{F}}_{i})_{\mathfrak{b}}^{\mathfrak{a}}(\mathfrak{c})$,
the complex $C_i({\mathcal{G}})$ is perfect of amplitude $[0,1]$, with
\[
H^0(C_i({\mathcal{G}}))=H^1_{{\mathcal{G}}}(G_k,A_i),\qquad
\chi(C_i({\mathcal{G}}))=r+\nu(\mathfrak{a})-\nu(\mathfrak{b}).
\]
Here $\nu(\mathfrak{a})$ denotes the number of distinct
prime ideals dividing $\mathfrak{a}$. 
Moreover, there is an exact sequence
\[
0\to
H^1_{{\mathcal{G}}^*}(G_{k},A_i^*(1))^* \to H^1(C_i({\mathcal{G}})) \to {\mathcal{X}}_{K,i} \to0.
\]
\end{lemma}

\begin{proof}
Put ${\mathfrak{n}} := \mathfrak{a}\mathfrak{b}\mathfrak{c}$.
By definition, $H^0(C_i({\mathcal{G}}))=H^1_{{\mathcal{G}}}(G_k,A_i)$.
Global duality  gives an exact sequence
\begin{align*}
\bigoplus_{v\in S_K({\mathfrak{n}})} H^1_{{\mathcal{G}}}(G_{k_v},A_i)
&\to H^1(G_{k,S_K({\mathfrak{n}})},A_i^*(1))^*
\to H^1(C_i({\mathcal{G}})) \\
&\to {\mathcal{X}}_{K,i}
\to H^0(G_k,A_i^*(1))^* \to H^2(C_i({\mathcal{G}}))\to0.     
\end{align*}
By local Tate duality, the cokernel of the first map is 
$H^1_{{\mathcal{G}}^*}(G_k,A_i^*(1))^*$. 
By Lemma~\ref{mu:lem:invariants}, one has $H^0(G_k,A_i^*(1))=0$. 
Hence we obtain the desired exact sequence.

For ${\mathfrak{q}}\mid{\mathfrak{n}}$, one has $H^2(G_{k_{\mathfrak{q}}},A_i)\cong\Lambda_{K,i}$.
The quotient $H^1(G_{k_{\mathfrak{q}}},A_i)/H^1_{{\mathcal{G}}}(G_{k_{\mathfrak{q}}},A_i)$ is free
of rank $0$, $2$, or $1$ according as ${\mathfrak{q}}\mid\mathfrak{a}$,
${\mathfrak{q}}\mid\mathfrak{b}$, or ${\mathfrak{q}}\mid\mathfrak{c}$.
Thus Proposition~\ref{prop:perf-global} shows that $C_i({\mathcal{G}})$ is perfect of amplitude $[0,1]$ and $\chi(C_i({\mathcal{G}}))
=\chi({\mathbf{R}\Gamma}(G_{k,S_K({\mathfrak{n}})},A_i)[1])+\nu({\mathfrak{n}})-2\nu(\mathfrak{b})-\nu(\mathfrak{c})
=r+\nu(\mathfrak{a})-\nu(\mathfrak{b})$. 
\end{proof}

For notational simplicity, we put $C_{i}({\mathfrak{n}}) := C_{i}({\mathcal{F}}_{i}({\mathfrak{n}}))$. 
For any ideals ${\mathfrak{n}}\mid{\mathfrak{m}}$ in ${\mathcal{N}}_i$,
there are exact triangles
\begin{align*}
C_{i}^{{\mathfrak{n}}}
\to C_{i}^{{\mathfrak{m}}}
\to
\bigoplus_{{\mathfrak{q}}\mid\frac{{\mathfrak{m}}}{{\mathfrak{n}}}}
H_{/\operatorname{ur}}^1(G_{k_{\mathfrak{q}}},A_i)[0]
\to, \qquad 
C_{i}({\mathfrak{m}})
\to C_{i}^{{\mathfrak{m}}}
\to
\bigoplus_{{\mathfrak{q}}\mid{\mathfrak{m}}}
H_{/\mathrm{tr}}^1(G_{k_{\mathfrak{q}}},A_i)[0]
\to.
\end{align*}
We fix a total ordering of ${\mathcal{Q}}_i$ and an isomorphism 
\[
H_{/\operatorname{ur}}^1(G_{k_{\mathfrak{q}}},A_i) \cong \Lambda_{K,i} 
\]
for each prime ${\mathfrak{q}} \in {\mathcal{Q}}_{i}$, together with a generator of the cyclic group $G_{\mathfrak{q}}$ defined in \cite[\S3.1.2]{BSSgeneral}. 
Then using the finite--singular isomorphism (see \cite[\S1.2]{MRkoly}), we obtain isomorphisms  
$H_{\mathrm{ur}}^1(G_{k_{\mathfrak{q}}},A_i) \cong H_{\mathrm{tr}}^1(G_{k_{\mathfrak{q}}},A_i) \cong H_{/\mathrm{tr}}^1(G_{k_{\mathfrak{q}}},A_i) \cong \Lambda_{K,i}$. 
Hence these exact triangles induce isomorphisms
\[
\phi_{1,{\mathfrak{m}},{\mathfrak{n}}}\colon \det(C_{i}^{{\mathfrak{m}}})\stackrel{\sim}{\to} \det
(C_{i}^{{\mathfrak{n}}}), 
\qquad 
\phi_{2,{\mathfrak{m}}}\colon \det(C_{i}^{{\mathfrak{m}}})\stackrel{\sim}{\to}
\det(C_{i}({\mathfrak{m}})).
\]
By Proposition \ref{prop:determinant_to_exterior_bidual}, we also have homomorphisms 
\[
\Theta_{i,{\mathfrak{n}}}^{\mathrm{rel}} \colon 
\det
(C_{i}^{{\mathfrak{n}}})
\to
\bigcap_{\Lambda_{K,i}}^{r+\nu({\mathfrak{n}})}
H^1_{{\mathcal{F}}_i^{\mathfrak{n}}}(G_{k},A_i), \qquad 
\Theta_{i,{\mathfrak{n}}}^{\mathrm{tr}} \colon 
\det
(C_{i}({\mathfrak{n}}))
\to
\bigcap_{\Lambda_{K,i}}^r
H^1_{{\mathcal{F}}_i({\mathfrak{n}})}(G_{k},A_i). 
\]

\begin{definition}
    We define the module $\operatorname{SS}_r(A_i,{\mathcal{F}}_i,{\mathcal{Q}}_i)$ of Stark systems of rank $r$ by 
    \[
    \operatorname{SS}_r(A_i,{\mathcal{F}}_i,{\mathcal{Q}}_i) := \varprojlim_{{\mathfrak{n}} \in {\mathcal{N}}_{i}}\bigcap_{\Lambda_{K,i}}^{r+\nu({\mathfrak{n}})}
H^1_{{\mathcal{F}}_i^{\mathfrak{n}}}(G_{k},A_i). 
    \]
Here, for any ${\mathfrak{n}} \in {\mathcal{N}}_{i}$ and ${\mathfrak{q}} \in {\mathcal{Q}}_{i}$ with ${\mathfrak{q}} \nmid {\mathfrak{n}}$,  the transition map $\bigcap_{\Lambda_{K,i}}^{r+\nu({\mathfrak{n}}{\mathfrak{q}})}
H^1_{{\mathcal{F}}_i^{{\mathfrak{n}}{\mathfrak{q}}}}(G_{k},A_i) \to \bigcap_{\Lambda_{K,i}}^{r+\nu({\mathfrak{n}})}
H^1_{{\mathcal{F}}_i^{\mathfrak{n}}}(G_{k},A_i)$ 
is induced by the exact sequence 
\[
0 \to H^1_{{\mathcal{F}}_i^{{\mathfrak{n}}}}(G_{k},A_i) \to H^1_{{\mathcal{F}}_i^{{\mathfrak{n}}{\mathfrak{q}}}}(G_{k},A_i) \to H^1_{/\mathrm{ur}}(G_{k_{{\mathfrak{q}}}},A_i) \cong \Lambda_{K,i}. 
\]
See \cite[Proposition 2.3 and \S4.1]{BSSgeneral}. 
\end{definition}

\begin{definition}
For any ${\mathfrak{n}}\in{\mathcal{N}}_i$ and ${\mathfrak{q}}\in{\mathcal{Q}}_i$ with ${\mathfrak{q}}\nmid{\mathfrak{n}}$,
we have the following two exact sequences:
\begin{align*}
&0\to H^1_{({\mathcal{F}}_i)_{{\mathfrak{q}}}({\mathfrak{n}})}(G_k,A_i)
\to H^1_{{\mathcal{F}}_i({\mathfrak{n}}{\mathfrak{q}})}(G_k,A_i)
\to H^1_{/\mathrm{ur}}(G_{k_{\mathfrak{q}}},A_i)
\cong\Lambda_{K,i},\\
&0\to H^1_{({\mathcal{F}}_i)_{{\mathfrak{q}}}({\mathfrak{n}})}(G_k,A_i)
\to H^1_{{\mathcal{F}}_i({\mathfrak{n}})}(G_k,A_i)
\to H^1_{/\mathrm{tr}}(G_{k_{\mathfrak{q}}},A_i)
\cong\Lambda_{K,i}.
\end{align*}
These exact sequences induce, respectively, the homomorphisms
\begin{align*}
&v_{\mathfrak{q}}\colon
\bigcap_{\Lambda_{K,i}}^r H^1_{{\mathcal{F}}_i({\mathfrak{n}}{\mathfrak{q}})}(G_k,A_i)
\to
\bigcap_{\Lambda_{K,i}}^{r-1}
H^1_{({\mathcal{F}}_i)_{\mathfrak{q}}({\mathfrak{n}})}(G_k,A_i),\\
&\varphi_{\mathfrak{q}}\colon
\bigcap_{\Lambda_{K,i}}^r H^1_{{\mathcal{F}}_i({\mathfrak{n}})}(G_k,A_i)
\to
\bigcap_{\Lambda_{K,i}}^{r-1}
H^1_{({\mathcal{F}}_i)_{\mathfrak{q}}({\mathfrak{n}})}(G_k,A_i)
\end{align*}
(see \cite[Proposition~2.3]{BSSgeneral}). 
The module of Kolyvagin systems
\[
\operatorname{KS}_r(A_i,{\mathcal{F}}_i,{\mathcal{Q}}_i)
\subset
\prod_{{\mathfrak{n}}\in{\mathcal{N}}_i}
\bigcap_{\Lambda_{K,i}}^r H^1_{{\mathcal{F}}_i({\mathfrak{n}})}(G_k,A_i)
\]
consists of families $(\kappa_{\mathfrak{n}})_{{\mathfrak{n}}\in{\mathcal{N}}_i}$ satisfying
$v_{\mathfrak{q}}(\kappa_{{\mathfrak{n}}{\mathfrak{q}}})=\varphi_{\mathfrak{q}}(\kappa_{\mathfrak{n}})$
for every ${\mathfrak{n}}\in{\mathcal{N}}_i$ and ${\mathfrak{q}}\in{\mathcal{Q}}_i$ with ${\mathfrak{q}}\nmid{\mathfrak{n}}$. 
\end{definition}

\begin{proposition}\label{mu:prop:determinant_transport}
The maps $\Theta_{i,{\mathfrak{n}}}^{\mathrm{rel}}$ and $\Theta_{i,{\mathfrak{n}}}^{\mathrm{tr}}$
 induce the following commutative diagram: 
\[
\xymatrix{
\Delta_{{\mathcal{K}}}(T) \ar@{->>}[r] \ar[dd]^-{{\mathcal{E}}} &
\varprojlim_{{\mathfrak{n}}\in{\mathcal{N}}_i}
\det
(C_{i}^{{\mathfrak{n}}}) \ar[d]_{(\phi_{2, \mathfrak{n}})_{\mathfrak{n}}}^{\cong} \ar[r]^-{(\Theta_{i,{\mathfrak{n}}}^{\mathrm{rel}})_{\mathfrak{n}}}
&
\operatorname{SS}_r(A_i,{\mathcal{F}}_i,{\mathcal{Q}}_i) \ar[dd]^-{\operatorname{Reg}_{r}}
\\
&\varprojlim_{{\mathfrak{n}}\in{\mathcal{N}}_i}
\det
(C_{i}({\mathfrak{n}})) \ar[rd]^-{(\Theta_{i,{\mathfrak{n}}}^{\mathrm{tr}})_{\mathfrak{n}}}
&
\\
\mathrm{ES}_r(T) \ar[rr]^{\mathcal{D}} && \operatorname{KS}_r(A_i,{\mathcal{F}}_i,{\mathcal{Q}}_i)
}
\]
\end{proposition}
\begin{proof}
The compatibility of the determinant maps with
$\operatorname{Reg}_r$ follows from
\cite[Theorem~3.3 and Proposition~4.3]{BurnsSano2021}.
The compatibility with $\mathcal{D}$ follows from the calculation
in the proof of \cite[Theorem~4.16]{BurnsSano2021}. 
\end{proof}

\begin{proposition}\label{mu:prop:stark_lifting}
Let $\kappa=(\kappa_{{\mathfrak{n}}})_{{\mathfrak{n}}\in{\mathcal{N}}_i} \in \operatorname{KS}_r(A_i,{\mathcal{F}}_i,{\mathcal{Q}}_i)$ be a Kolyvagin system. 
Fix an ideal ${\mathfrak{n}}\in{\mathcal{N}}_i$.  
Take elements  $z\in\operatorname{Fitt}_{\Lambda_{K,i}}^0(H^1_{{\mathcal{F}}_i({\mathfrak{n}})^*}(G_{k},A_i^*(1))^*)$ and $x\in \operatorname{Fitt}_{\Lambda_{K,i}}^0({\mathcal{X}}_{K,i})$. 
Then there exists $\kappa'
\in\operatorname{KS}_r(A_i,{\mathcal{F}}_i,{\mathcal{Q}}_i)$ such that $\kappa_{\mathfrak{n}}'
=
zx\kappa_{{\mathfrak{n}}}$ and $\kappa_{1}' \in \operatorname{pr}_{i}(\operatorname{im}({\mathcal{E}}_{K}))$. 
Here $\operatorname{pr}_i\colon
\bigcap_{\Lambda_K}^r H^1(G_{k,S_K},{\mathbb{T}}_K)
\to
\bigcap_{\Lambda_{K,i}}^r H^1(G_{k,S_K},A_i)$ is the canonical homomorphism. 
\end{proposition}

\begin{proof}
By Lemma \ref{mu:lem:boundary_removed}, one has an exact sequence 
\[
0\to
H^1_{{\mathcal{F}}_i({\mathfrak{n}})^*}(G_{k},A_i^*(1))^*\to
H^1(C_{i}({\mathfrak{n}}))
\to
{\mathcal{X}}_{K,i}
\to0.
\]
Hence it follows that 
\[
zx \in \operatorname{Fitt}_{\Lambda_{K,i}}^0
(H^1_{{\mathcal{F}}_i({\mathfrak{n}})^*}(G_{k},A_i^*(1))^*)
\operatorname{Fitt}_{\Lambda_{K,i}}^0
({\mathcal{X}}_{K,i})
\subset
\operatorname{Fitt}_{\Lambda_{K,i}}^0
\left(
H^1(C_{i}({\mathfrak{n}}))
\right).
\]
Hence this proposition follows from Proposition \ref{prop:determinant_to_exterior_bidual}(3) and Proposition \ref{mu:prop:determinant_transport}. 
\end{proof}

\begin{lemma}\label{mu:lem:tor-comparison}
Let  ${\mathcal{F}}_i'$ be a modification of  ${\mathcal{F}}_i$. Let ${\mathcal{G}}_i'$ be induced from the same modification
of ${\mathcal{G}}_i$ on $\overline{A}^{\circ}_i$. Suppose that 
$H^1_{({\mathcal{G}}_i')^*}(G_{k},(\overline{A}^{\circ}_{i})^*(1))=0$. Then there is a  surjection 
\[
\operatorname{Tor}_1^{\Lambda_{K,i}}({\mathcal{X}}_{K,i},\overline{\Lambda}^{\circ}_{i}) \twoheadrightarrow 
 H^1_{({\mathcal{F}}_i')^*}(G_{k}, A_i^*(1))^*\otimes_{\Lambda_{K,i}}\overline{\Lambda}^{\circ}_{i}. 
\]
\end{lemma}
\begin{proof}
Lemma~\ref{mu:lem:boundary_removed} gives an exact sequence 
\[
 0\to H^1_{({\mathcal{F}}_i')^*}(G_{k},A_i^*(1))^*
 \to H^1(C_i({\mathcal{F}}_i'))
 \to{\mathcal{X}}_{K,i}\to0. 
\]
The complex
$C_i({\mathcal{F}}_i')\otimes_{\Lambda_{K,i}}^{\mathbb{L}}
\overline{\Lambda}_i^\circ$
is isomorphic to the complex defined
in the same way as $C_i({\mathcal{F}}_i')$, with $\Lambda_{K,i}$,
$A_i$ and ${\mathcal{F}}_i'$ replaced by $\overline{\Lambda}_i^\circ$,
$\overline{A}_i^\circ$ and ${\mathcal{G}}_i'$, respectively. 
Since $H^1_{({\mathcal{G}}_i')^*}(G_k,(\overline{A}_i^\circ)^*(1))=0$,
the exact sequence of Lemma~\ref{mu:lem:boundary_removed} over $\overline{\Lambda}_i^\circ$ gives
\begin{align*}
 H^1(C_i({\mathcal{F}}_i'))\otimes_{\Lambda_{K,i}}\overline{\Lambda}_i^\circ
 \cong H^1(C_i({\mathcal{F}}_i')\otimes_{\Lambda_{K,i}}^{\mathbb{L}}\overline{\Lambda}_i^\circ)
\cong {\mathcal{X}}_{K,i}\otimes_{\Lambda_{K,i}}\overline{\Lambda}_i^\circ.    
\end{align*}
In particular, we obtain the surjection
\[
 \operatorname{Tor}_1^{\Lambda_{K,i}}
                ({\mathcal{X}}_{K,i},\overline{\Lambda}^{\circ}_{i})
 \twoheadrightarrow H^1_{({\mathcal{F}}_i')^*}(G_{k},A_i^*(1))^*
              \otimes_{\Lambda_{K,i}}\overline{\Lambda}^{\circ}_{i}. 
\]
\end{proof}

\subsection{Kolyvagin systems}

\subsubsection{An application of the Chebotarev density theorem}

\begin{lemma}\label{lem:selection}
\begin{itemize}
\item[(1)] 
Let $c_1, c_2, c_3 \in H^1(G_k,\overline{T}) \cup H^1(G_k,\overline{T}^*(1))$ be nonzero elements. 
Then there exists a set of primes $\mathfrak{q}\in\mathcal{Q}_i$
of positive density such that
$\operatorname{loc}_{\mathfrak{q}}(c_j)\ne 0$
for every $j\in\{1,2,3\}$. 
Here $\operatorname{loc}_{\mathfrak{q}} \colon H^1(G_k,X) \to H^1(G_{k_{\mathfrak{q}}},X)$ denotes the localization map at $\mathfrak{q}$ for $X \in \{\overline{T}, \overline{T}^*(1)\}$.

\item[(2)] 
For $j\in\{1,2\}$, let $U_j\subset H^1(G_k,\overline{T})$
be an $\mathbb{F}$-subspace with $\dim_{\mathbb{F}}U_j\geq 2$
and let $c_j\in H^1(G_k,\overline{T}^*(1))$ be a nonzero element.
Then there exists a set of primes $\mathfrak{q}\in\mathcal{Q}_i$
of positive density such that $\operatorname{loc}_{\mathfrak{q}}(U_j)\neq 0$ and  $\operatorname{loc}_{\mathfrak{q}}(c_j)\neq 0$ for every $j\in\{1,2\}$. 
\end{itemize}
\end{lemma}

\begin{proof}
Let $\tau_{K}$ be as in Hypothesis \ref{mu:hyp:arithmetic}(ii). 
For $X\in\{\overline{T},\overline{T}^*(1)\}$, let
\[
\pi_X\colon X\to X/(\tau_K-1)X
\]
denote the natural projection. Note that $\dim_{\mathbb{F}} X/(\tau_K-1)X = 1$. 
For each element $c\in H^1(G_k,X)$, define
\[
f_c\colon G_{L_i}\to X/(\tau_K-1)X; \qquad g\mapsto\pi_X(c(g)),
\]
where we identify $c$ with a cocycle representing it.
Since $G_{L_i}$ acts trivially on $X$, the map $f_c$
is a homomorphism and is independent of
the choice of the representative of $c$. 
It follows from Hypothesis \ref{mu:hyp:arithmetic}(iii) that the restriction map
$H^1(G_k,X)\to H^1(G_{L_i},X)^{G_k} = \operatorname{Hom}(G_{L_i}, X)^{G_k}$ is injective. 
Thus, by Hypothesis \ref{mu:hyp:arithmetic}(i), the $\mathbb{F}$-linear map
\[
H^1(G_k,X)\hookrightarrow 
\operatorname{Hom}(G_{L_i},X/(\tau_K-1)X);
\qquad c\mapsto f_c
\]
is injective. 
For any $g\in G_{L_i}$, the cocycle relation gives
\[
\pi_X(c(\tau_Kg))
=\pi_X(c(\tau_K))+\pi_X(\tau_Kc(g))
=\pi_X(c(\tau_K))+f_c(g).
\]
Let $\mu$ denote the  Haar measure on $G_{L_i}$ with $\mu(G_{L_i}) = 1$ and put
\[
Z(c):=
\{g\in G_{L_i}\mid\pi_X(c(\tau_Kg))=0\}.
\]
If $c\ne0$, then $Z(c)=f_c^{-1}(-\pi_X(c(\tau_K)))$. 
Thus $Z(c)$ is either empty or a coset of $\ker(f_c)$.
Since $f_c\ne0$, we have $\mu(Z(c))
\leq 1/\#\operatorname{im}(f_c) \leq 1/p$. 
We claim that, for any $\mathbb{F}$-linearly
independent elements $a,b\in H^1(G_k,X)$, one has
\[
\mu(Z(a)\cap Z(b))\leq\frac{1}{p^2}.
\]
To see this, consider the homomorphism
\[
f_{a,b}\colon G_{L_i}\to
(X/(\tau_K-1)X)^{\oplus 2};
\qquad g\mapsto(f_a(g),f_b(g)).
\]
By the injectivity of the $\mathbb{F}$-linear map $c\mapsto f_c$, 
the $\mathbb{F}$-linear span of $\operatorname{im}(f_{a,b})$ is equal to $(X/(\tau_K-1)X)^{\oplus 2}$. 
In particular, $\operatorname{im}(f_{a,b})$ contains two $\mathbb{F}$-linearly independent elements and hence $\#\operatorname{im}(f_{a,b})\geq p^2$. 
Since $Z(a)\cap Z(b) =f_{a,b}^{-1}(-\pi_X(a(\tau_K)),-\pi_X(b(\tau_K)))$, we obtain the claimed inequality.

We now prove assertion (1). 
Let us show that $\mu(Z(c_1) \cup Z(c_2) \cup Z(c_3))<1$. 
Since $c_j\ne0$ for every $j\in\{1,2,3\}$, we have $\mu(Z(c_1) \cup Z(c_2) \cup Z(c_3)) \leq 3/p$. 
Hence we may assume that $p=3$ and $\mu(Z(c_j))=1/3$ for every $j\in\{1,2,3\}$. 
We may also assume that $c_1, c_2 \in H^1(G_k,X)$ for the
same $X\in\{\overline{T},\overline{T}^*(1)\}$. 
If $c_1$ and $c_2$ are $\mathbb{F}$-linearly dependent,
then $Z(c_1)=Z(c_2)$ and hence $\mu(Z(c_1) \cup Z(c_2) \cup Z(c_3)) \leq 2/3$. 
If $c_1$ and $c_2$ are $\mathbb{F}$-linearly independent,
then, by the preceding argument, we have
\[
9\leq\#\operatorname{im}(f_{c_1,c_2})
\leq\#\operatorname{im}(f_{c_1})
\cdot\#\operatorname{im}(f_{c_2})=9.
\]
It follows that $\operatorname{im}(f_{c_1,c_2})
=\operatorname{im}(f_{c_1})
 \oplus\operatorname{im}(f_{c_2})$. 
We deduce that $\mu(Z(c_1)\cap Z(c_2)) = 1/\#\operatorname{im}(f_{c_1,c_2}) = 1/9$. 
Consequently, we have
\[
\mu(Z(c_1) \cup Z(c_2) \cup Z(c_3))
\leq\sum_{j=1}^3\mu(Z(c_j))
-\mu(Z(c_1)\cap Z(c_2))
=\frac{8}{9}.
\]
Since $\mu(Z(c_1) \cup Z(c_2) \cup Z(c_3)) < 1$, we can take an element
$g\in G_{L_i}\setminus\bigcup_{j=1}^3 Z(c_j)$. 
By applying the Chebotarev density theorem to $\tau_Kg$
as in the proof of \cite[Lemma~3.9]{BSSgeneral},
we obtain assertion (1).

To prove assertion (2), for each $j\in\{1,2\}$,
choose $\mathbb{F}$-linearly independent elements
$a_j,b_j\in U_j$.
By the preceding argument, we have  $\mu(Z(a_j)\cap Z(b_j))\leq 1/p^2$ and $\mu(Z(c_j))\leq 1/p$. 
Hence, we have 
\[
\sum_{j=1}^{2}
\mu((Z(a_j)\cap Z(b_j))\cup Z(c_j)) \leq\frac{2}{p^2}+\frac{2}{p}
\leq\frac{8}{9}.
\]
In particular, we can take an element
$g\in G_{L_i}$ with $g \not\in \bigcup_{j=1}^{2}\bigl((Z(a_j)\cap Z(b_j))\cup Z(c_j)\bigr)$.
By applying the Chebotarev density theorem to $\tau_Kg$ as in the proof of \cite[Lemma~3.9]{BSSgeneral},  we obtain assertion (2).
\end{proof}

\subsubsection{Connectivity of core vertices}

Put 
\begin{align*}
h_0 &:= \dim_{\mathbb{F}}H^1(G_{k,S_K},\overline{T}),  
\\
d_0 &:= \dim_{\mathbb{F}}H^1(G_{k,S_K},\overline{T}^*(1)),     
\\
 \lambda_i({\mathfrak{n}}) &:=\dim_{\mathbb{F}}
 H^1_{{\mathcal{G}}_i({\mathfrak{n}})}(G_{k},\overline{T}),
 \\
 \lambda_i^*({\mathfrak{n}}) &:=\dim_{\mathbb{F}}
 H^1_{{\mathcal{G}}_i^*({\mathfrak{n}})}(G_{k},\overline{T}^*(1)).
\end{align*}
Note that $\lambda_i^*(1)\leq d_0$ and 
$\lambda_i({\mathfrak{n}})-\lambda_i^*({\mathfrak{n}}) = \lambda_i(1)-\lambda_i^*(1) \geq r  > 0$ by Lemma \ref{mu:lem:positive}. 

\begin{definition}
We say that ${\mathfrak{n}} \in \mathcal{N}_{i}$ is a core vertex if $\lambda_i^*({\mathfrak{n}})=0$. 
We regard the set of core vertices as the vertex set of a graph.
Two core vertices $\mathfrak{n}$ and $\mathfrak{n}\mathfrak{q}$ are
joined by an edge if $\mathfrak{q} \in \mathcal{Q}_i$  and $\operatorname{loc}_{\mathfrak{q}}
(H^1_{\mathcal{G}_i(\mathfrak{n})}(G_k,\overline{T}))
\neq 0$. 
\end{definition}

\begin{lemma}\label{lem:exchange}
Suppose that $\mathfrak{m}\in\mathcal{N}_i$ is not a core vertex, and that
$\mathfrak{q}_1,\mathfrak{q}_2\in\mathcal{Q}_i$ are distinct primes
not dividing $\mathfrak{m}$. If both $\mathfrak{m}\mathfrak{q}_1$ and
$\mathfrak{m}\mathfrak{q}_2$ are core vertices, then they are connected
by a path of at most 4 edges.
\end{lemma}

\begin{proof}
Since $\mathfrak{m}$ is not a core vertex and $\mathfrak{m}\mathfrak{q}_1$ is a core vertex, one has $\lambda_i^*(\mathfrak{m})=1$ by \cite[Lemma~5.12]{BSSgeneral}.  
Let $\mathfrak{q} \in \mathcal{Q}_{i}$ be a prime such that $\mathfrak{m}\mathfrak{q}$ is a core vertex. 
As in the first paragraph of the proof of
\cite[Lemma~5.17]{BSSgeneral}, we have
\[
H^1_{\mathcal{G}_i(\mathfrak{m}\mathfrak{q})}(G_k,\overline{T})
\subset
H^1_{\mathcal{G}_i(\mathfrak{m})}(G_k,\overline{T}).
\]
Since $H^1_{\mathrm{ur}}(G_{k_{\mathfrak{q}}}, \overline{T}) \cap H^1_{\mathrm{tr}}(G_{k_{\mathfrak{q}}}, \overline{T}) = 0$,  it follows that 
\[
H^1_{\mathcal{G}_i(\mathfrak{m}\mathfrak{q})}(G_k,\overline{T})
=
\ker(\operatorname{loc}_{\mathfrak{q}} \colon H^1_{\mathcal{G}_i(\mathfrak{m})}(G_k,\overline{T})\to H^1_{\operatorname{ur}}(G_{k_{\mathfrak{q}}},\overline{T})).
\]
We also note that $H^1_{\mathcal{G}_i(\mathfrak{m}\mathfrak{q})}(G_k,\overline{T}) \neq H^1_{\mathcal{G}_i(\mathfrak{m})}(G_k,\overline{T})$ since
$\lambda_i(\mathfrak{m}\mathfrak{q})=\lambda_i(\mathfrak{m})-1$. 

Since $r>0$ and $\lambda_i^*(\mathfrak{m})=1$, we can take
nonzero elements
\[
c_1\in H^1_{\mathcal{G}_i(\mathfrak{m}\mathfrak{q}_1)}
(G_k,\overline{T}), \qquad 
c_2\in H^1_{\mathcal{G}_i(\mathfrak{m}\mathfrak{q}_2)}
(G_k,\overline{T}), \qquad 
c^*\in H^1_{\mathcal{G}_i^*(\mathfrak{m})}
(G_k,\overline{T}^*(1)). 
\]
By Lemma~\ref{lem:selection}(1), there exists a prime
$\mathfrak{l}\in\mathcal{Q}_i$ not dividing
$\mathfrak{m}\mathfrak{q}_1\mathfrak{q}_2$ such that
\[
\operatorname{loc}_{\mathfrak{l}}(c_1)\ne0,\qquad
\operatorname{loc}_{\mathfrak{l}}(c_2)\ne0,\qquad
\operatorname{loc}_{\mathfrak{l}}(c^*)\ne0.
\]
Since $H^1_{\mathcal{G}_i(\mathfrak{m}\mathfrak{q}_j)}
(G_k,\overline{T}) \subset H^1_{\mathcal{G}_i(\mathfrak{m})}(G_k,\overline{T})$, 
it follows from \cite[Proposition~5.9]{BSSgeneral} that $\lambda_i^*(\mathfrak{m}\mathfrak{l})
=\lambda_i^*(\mathfrak{m})-1=0$. 
In particular, $\mathfrak{m}\mathfrak{l}$ is a core vertex.

By the above argument, we have
\[
H^1_{\mathcal{G}_i(\mathfrak{m}\mathfrak{l})}
(G_k,\overline{T})
=
\ker(\operatorname{loc}_{\mathfrak{l}} \colon 
H^1_{\mathcal{G}_i(\mathfrak{m})}(G_k,\overline{T})
\to H^1_{\operatorname{ur}}(G_{k_{\mathfrak{l}}},\overline{T})).
\]
For each $j\in\{1,2\}$, since
$\operatorname{loc}_{\mathfrak{l}}(c_j)\ne0$, we have $H^1_{\mathcal{G}_i(\mathfrak{m}\mathfrak{q}_j)}
(G_k,\overline{T})
\neq
H^1_{\mathcal{G}_i(\mathfrak{m}\mathfrak{l})}
(G_k,\overline{T})$. 
Hence we deduce that
\[
\operatorname{loc}_{\mathfrak{q}_j}
(H^1_{\mathcal{G}_i(\mathfrak{m}\mathfrak{l})}
(G_k,\overline{T}))\neq0, \qquad 
\operatorname{loc}_{\mathfrak{l}}
(H^1_{\mathcal{G}_i(\mathfrak{m}\mathfrak{q}_j)}
(G_k,\overline{T}))\neq 0. 
\]
Hence it follows from \cite[Lemma~5.15(i)]{BSSgeneral} that 
$\mathfrak{m}\mathfrak{q}_j\mathfrak{l}$ is a core vertex
and is joined by an edge to each of
$\mathfrak{m}\mathfrak{q}_j$ and $\mathfrak{m}\mathfrak{l}$. 
Consequently, the sequence
\[
\mathfrak{m}\mathfrak{q}_1 -
\mathfrak{m}\mathfrak{q}_1\mathfrak{l} -
\mathfrak{m}\mathfrak{l} -
\mathfrak{m}\mathfrak{q}_2\mathfrak{l} -
\mathfrak{m}\mathfrak{q}_2
\]
gives a path of length 4 connecting
$\mathfrak{m}\mathfrak{q}_1$ and $\mathfrak{m}\mathfrak{q}_2$,
as required.
\end{proof}

\begin{lemma}\label{lem:common-prime}
For $j=1,2$, let $\mathfrak{n}_j \in \mathcal{N}_{i}$ be a core vertex and let
$\mathfrak{q}_j\mid\mathfrak{n}_j$ be a prime such that
$\mathfrak{n}_j/\mathfrak{q}_j$ is not a core vertex. 
Then there exists a prime $\mathfrak{r}\in\mathcal{Q}_i$ with  $\mathfrak{r}\nmid\mathfrak{n}_1\mathfrak{n}_2$,
such that each $\mathfrak{n}_j\mathfrak{r}/\mathfrak{q}_j$ is a core  vertex and
is connected to $\mathfrak{n}_j$ by a path of at most 4 edges.
\end{lemma}

\begin{proof}
For each $j\in\{1,2\}$, put
$\mathfrak{m}_j:=\mathfrak{n}_j/\mathfrak{q}_j$.
Since $\mathfrak{n}_j$ is a core vertex and
$\mathfrak{m}_j$ is not a core vertex,
it follows from \cite[Lemma~5.12]{BSSgeneral} that
$\lambda_i^*(\mathfrak{m}_j)=1$.
In particular, we have $\lambda_i(\mathfrak{m}_j)
\geq r+\lambda_i^*(\mathfrak{m}_j)
=r+1\geq2$. 
For each $j\in\{1,2\}$, take a $2$-dimensional subspace $U_j$ of $H^1_{\mathcal{G}_i(\mathfrak{m}_j)}
(G_k,\overline{T})$ and take a nonzero element $c_j\in H^1_{\mathcal{G}_i^*(\mathfrak{m}_j)}
(G_k,\overline{T}^*(1))$. 
Then by Lemma~\ref{lem:selection}(2), there exists a prime
$\mathfrak{r}\in\mathcal{Q}_i$ not dividing
$\mathfrak{n}_1\mathfrak{n}_2$ such that $\operatorname{loc}_{\mathfrak{r}}(U_j)\neq0$ and 
$\operatorname{loc}_{\mathfrak{r}}(c_j)\neq 0$ for every $j\in\{1,2\}$.
It follows from \cite[Proposition~5.9]{BSSgeneral} that
\[
\lambda_i^*(\mathfrak{m}_j\mathfrak{r})
=\lambda_i^*(\mathfrak{m}_j)-1=0.
\]
Hence $\mathfrak{m}_j\mathfrak{r}$ is a core vertex.
By Lemma~\ref{lem:exchange},
$\mathfrak{n}_j$ and $\mathfrak{m}_j\mathfrak{r}$ can be connected by a path of at most 4 edges for each $j\in\{1,2\}$.
\end{proof}

\begin{lemma}\label{mu:graph:existence}\label{mu:graph:eight_d}

\begin{itemize}
    \item[(1)]  There is an ideal ${\mathfrak{n}} \in {\mathcal{N}}_i$ with $\lambda_i^*({\mathfrak{n}}) = 0$ and 
$\nu({\mathfrak{n}})=\lambda_i^*(1)$. 
\item[(2)] 
Every core vertex in $\mathcal{N}_{i}$ has at
least $\lambda_i^*(1)$ prime divisors. 
\item[(3)] 
Any two core vertices
${\mathfrak{n}}_1,{\mathfrak{n}}_2 \in \mathcal{N}_{i}$ with
$\nu({\mathfrak{n}}_1)=\nu({\mathfrak{n}}_2)=\lambda_i^*(1)$
can be connected by a path of at most
$8(\lambda_i^*(1)-\nu(\gcd({\mathfrak{n}}_1,{\mathfrak{n}}_2))) \leq 8d_0$
edges.

\end{itemize}

\end{lemma}

\begin{proof}
Assertions (1) and (2) follow from the proof of \cite[Corollary~5.13]{BSSgeneral}, so we prove only  assertion (3) by induction on $\lambda_i^*(1)-\nu(\gcd({\mathfrak{n}}_1,{\mathfrak{n}}_2))$.  
If $\lambda_i^*(1)-\nu(\gcd({\mathfrak{n}}_1,{\mathfrak{n}}_2)) = 0$, then ${\mathfrak{n}}_1 = {\mathfrak{n}}_2$, and the assertion follows. 
Suppose that $\lambda_i^*(1)-\nu(\gcd({\mathfrak{n}}_1,{\mathfrak{n}}_2)) > 0$. 

For each $j\in\{1,2\}$, choose a prime
$\mathfrak{q}_j \mid \mathfrak{n}_j$ with $\mathfrak{q}_j \nmid \gcd(\mathfrak{n}_1,\mathfrak{n}_2)$. 
By assertion (2), $\mathfrak{n}_j/\mathfrak{q}_j$ is not
a core vertex.
Hence, it follows from Lemma~\ref{lem:common-prime} that there exists a prime
$\mathfrak{r}\in\mathcal{Q}_i$ not dividing
$\mathfrak{n}_1\mathfrak{n}_2$ such that, for each $j\in\{1,2\}$,
$\mathfrak{n}_j\mathfrak{r}/\mathfrak{q}_j$ is a core vertex
and can be connected to $\mathfrak{n}_j$ by a path of at most
4 edges.
Moreover, we have $\nu(\mathfrak{n}_j\mathfrak{r}/\mathfrak{q}_j)
=\nu(\mathfrak{n}_j)=\lambda_i^*(1)$ and $\gcd(\mathfrak{n}_1\mathfrak{r}/\mathfrak{q}_1,
     \mathfrak{n}_2\mathfrak{r}/\mathfrak{q}_2)
=\mathfrak{r}\gcd(\mathfrak{n}_1,\mathfrak{n}_2)$. 
Thus, by the induction hypothesis,
$\mathfrak{n}_1\mathfrak{r}/\mathfrak{q}_1$ and
$\mathfrak{n}_2\mathfrak{r}/\mathfrak{q}_2$ can be connected
by a path of at most $8(\lambda_i^*(1)
-\nu(\gcd(\mathfrak{n}_1,\mathfrak{n}_2))-1)$ edges.
Consequently, $\mathfrak{n}_1$ and $\mathfrak{n}_2$ can be
connected by a path of at most $8(\lambda_i^*(1)
-\nu(\gcd(\mathfrak{n}_1,\mathfrak{n}_2)))$ edges, as required.
\end{proof}

\begin{remark}
Using Lemma~\ref{mu:graph:existence}(3), one can prove the
connectedness of the graph $\mathcal{X}^0$ defined in
\cite{BSSgeneral} without assuming
\cite[Hypothesis~3.2(iv)]{BSSgeneral}.
Apart from the proof of this connectedness result, every
application of \cite[Lemma~3.9]{BSSgeneral} in the proofs of
the subsequent results of \cite{BSSgeneral} can be replaced
by an application of Lemma~\ref{lem:selection}(1).
Consequently, all the main results of \cite{BSSgeneral}
remain valid without assuming
\cite[Hypothesis~3.2(iv)]{BSSgeneral}.
\end{remark}

\subsubsection{Annihilation of Kolyvagin systems}

\begin{lemma}\label{mu:graph:edge_annihilator}

Let ${\mathfrak{n}}\in{\mathcal{N}}_i$ and ${\mathfrak{q}}\in{\mathcal{Q}}_i$ with ${\mathfrak{q}} \nmid {\mathfrak{n}}$. 
\begin{itemize}
    \item[(1)]  The module  $\bigcap^{r}_{\Lambda_{K,i}}H^1_{{\mathcal{F}}_{i,{\mathfrak{q}}}({\mathfrak{n}})}(G_{k},A_i)$ is annihilated by 
    \[
    \operatorname{Fitt}_{\Lambda_{K,i}}^0({\mathcal{X}}_{K,i}) 
\operatorname{Fitt}_{\Lambda_{K,i}}^0(H^1_{({\mathcal{F}}_{i,{\mathfrak{q}}}({\mathfrak{n}}))^*}(G_{k},A_i^*(1))^* ).
\]
\item[(2)] If ${\mathfrak{n}}$ and ${\mathfrak{n}}{\mathfrak{q}}$ are core vertices joined by an edge, then
\[
\operatorname{Fitt}_{\overline{\Lambda}^{\circ}_{i}}^0(\operatorname{Tor}_1^{\Lambda_{K,i}}({\mathcal{X}}_{K,i},\overline{\Lambda}^{\circ}_{i})) \subset \operatorname{Fitt}_{\Lambda_{K,i}}^0(H^1_{({\mathcal{F}}_{i,{\mathfrak{q}}}({\mathfrak{n}}))^*}(G_{k},A_i^*(1))^*)\overline{\Lambda}^{\circ}_i. 
\]
\end{itemize}
\end{lemma}
\begin{proof}
Let $M := H^1(C_i({\mathcal{F}}_{i,{\mathfrak{q}}}({\mathfrak{n}})))$. 
It follows from Lemma \ref{mu:lem:boundary_removed} that
\begin{align*}
0 \to H^1_{{\mathcal{F}}_{i,{\mathfrak{q}}}({\mathfrak{n}})}
                    (G_{k}, A_i) \to P_0 \to P_1 \to M \to 0, 
\qquad
0\to H^1_{({\mathcal{F}}_{i,{\mathfrak{q}}}({\mathfrak{n}}))^*}(G_{k},A_i^*(1))^*  \to M \to {\mathcal{X}}_{K,i} \to 0, 
\end{align*}
where $P_0$ and $P_1$ are free $\Lambda_{K,i}$-modules with $\operatorname{rank} P_0-\operatorname{rank} P_1=r-1$. 
In particular, 
\[
\operatorname{Fitt}_{\Lambda_{K,i}}^{0}
       (M) = \operatorname{Fitt}_{\Lambda_{K,i}}^{r-1}(H^1_{{\mathcal{F}}_{i,{\mathfrak{q}}}({\mathfrak{n}})}
                    (G_{k}, A_i)^*). 
\]
Hence we obtain 
\begin{align*}
\operatorname{Fitt}_{\Lambda_{K,i}}^0({\mathcal{X}}_{K,i}) 
\operatorname{Fitt}_{\Lambda_{K,i}}^0(H^1_{({\mathcal{F}}_{i,{\mathfrak{q}}}({\mathfrak{n}}))^*}(G_{k},A_i^*(1))^* ) \subset \operatorname{Fitt}_{\Lambda_{K,i}}^{r-1}(H^1_{{\mathcal{F}}_{i,{\mathfrak{q}}}({\mathfrak{n}})}
                    (G_{k}, A_i)^*).    
\end{align*}
Since $\operatorname{Fitt}^{r-1}_{\Lambda_{K,i}}(N)\bigwedge_{\Lambda_{K,i}}^r N=0$ for any finitely generated $\Lambda_{K,i}$-module $N$,  assertion (1) follows. 
To prove (2), note that, since $\lambda_i^*({\mathfrak{n}})=0$,
global duality gives an exact sequence
\[
H^1_{{\mathcal{G}}_i({\mathfrak{n}})}(G_k,\overline{T})
\to H^1_{\rm ur}(G_{k_{\mathfrak{q}}},\overline{T})
\to H^1_{({\mathcal{G}}_{i,{\mathfrak{q}}}({\mathfrak{n}}))^*}(G_k,\overline{T}^*(1))^*
\to0.
\]
Since $\operatorname{loc}_{\mathfrak{q}}
(H^1_{{\mathcal{G}}_i({\mathfrak{n}})}(G_k,\overline{T}))\neq0$ by assumption and
$\dim_{\mathbb{F}} H^1_{\mathrm{ur}}(G_{k_{\mathfrak{q}}},\overline{T}) = 1$, one has 
\[
H^1_{({\mathcal{G}}_{i,{\mathfrak{q}}}({\mathfrak{n}}))^*}(G_k,\overline{T}^*(1))=0.
\]
Hence  assertion (2)  follows from
Lemmas~\ref{mu:lem:socle_proof} and~\ref{mu:lem:tor-comparison}. 
\end{proof}

\begin{lemma}\label{mu:graph:detectors}
Let
${\mathfrak{n}}\in{\mathcal{N}}_i$ be an ideal satisfying $\lambda_i^*({\mathfrak{n}})>0$.
Then there exist pairwise distinct primes
${\mathfrak{q}}_1,\ldots,{\mathfrak{q}}_m\in{\mathcal{Q}}_i$, none dividing
${\mathfrak{n}}$, with $0\leq m\leq h_0+\nu({\mathfrak{n}})$, such that the localization map
\[
H^1_{{\mathcal{F}}_i({\mathfrak{n}})}(G_{k},A_i)
\to
\bigoplus_{\ell=1}^m
H_{\operatorname{ur}}^1(G_{k_{{\mathfrak{q}}_\ell}},A_i); 
\quad
x\mapsto
(\operatorname{loc}_{{\mathfrak{q}}_\ell}(x))_{\ell=1}^m
\]
is injective. Moreover, $\lambda_i^*({\mathfrak{n}}{\mathfrak{q}}_\ell) = \lambda_i^*({\mathfrak{n}})-1$ for any $1\leq\ell\leq m$. 
\end{lemma}

\begin{proof}
As in the proof of \cite[Theorem~5.22]{BSSgeneral},
we apply Lemma~\ref{lem:selection}(1) successively to a nonzero class lying in the kernel of each of the
localization maps and annihilated by the maximal ideal
of $\Lambda_{K,i}$ (viewed in $H^1(G_k,\overline{T})$ by \cite[Proposition~3.5]{BSSgeneral}) and nonzero classes in
$H^1_{{\mathcal{G}}_i({\mathfrak{n}})}(G_k,\overline{T})$ and
$H^1_{{\mathcal{G}}_i^*({\mathfrak{n}})}(G_k,\overline{T}^*(1))$.
By \cite[Propositions~3.5 and~5.9]{BSSgeneral}, we have
\[
\begin{aligned}
m
\leq \dim_{\mathbb{F}}
\operatorname{Hom}_{\Lambda_{K,i}}
(\mathbb{F},H^1_{{\mathcal{F}}_i({\mathfrak{n}})}(G_k,A_i))
\leq \dim_{\mathbb{F}}H^1(G_{k,S_K({\mathfrak{n}})},\overline{T})
\leq h_0+\nu({\mathfrak{n}}).
\end{aligned}
\]
Moreover, we have
$\lambda_i^*({\mathfrak{n}}{\mathfrak{q}}_\ell)=\lambda_i^*({\mathfrak{n}})-1$.
\end{proof}

\begin{proposition}\label{mu:graph:ideal_induction}
Put 
\[
N := \begin{cases}
8d_0(h_0+d_0)^{d_0} & \text{if} \quad d_{0} \neq 0, 
\\
1 & \text{if} \quad d_{0} = 0. 
\end{cases}
\]
Then for every core vertex ${\mathfrak{m}} \in \mathcal{N}_{i}$ with $\nu({\mathfrak{m}})= \lambda_{i}^*(1)$, there is
an ideal $I_{i} \subset\Lambda_{K,i}$ such that for every Kolyvagin system $\kappa \in \operatorname{KS}_r(A_i, {\mathcal{F}}_i, {\mathcal{Q}}_i)$ satisfying $\kappa_{{\mathfrak{m}}}=0$, one has 
\[
 I_{i} \operatorname{Fitt}_{\Lambda_{K,i}}^0({\mathcal{X}}_{K,i})^N
                  \kappa_{1}=0, \qquad 
\operatorname{Fitt}_{\overline{\Lambda}^{\circ}_{i}}^0(\operatorname{Tor}_1^{\Lambda_{K,i}}({\mathcal{X}}_{K,i},\overline{\Lambda}^{\circ}_{i}))^N
                  \subset I_{i} \overline{\Lambda}^{\circ}_{i}. 
\] 
\end{proposition}

\begin{proof}
If $\lambda_{i}^*(1)=0$, then ${\mathfrak{m}} = 1$ and
$\kappa_{1}=0$. Taking $I_i = \Lambda_{K,i}$ proves both assertions. We henceforth assume that $\lambda_{i}^*(1)>0$. 

For every ${\mathfrak{n}} \in \mathcal{N}_{i}$ with $\lambda_i^*({\mathfrak{n}})>0$, choose a finite set
$\Sigma({\mathfrak{n}})\subset{\mathcal{Q}}_i$ as in
Lemma~\ref{mu:graph:detectors}, so that ${\mathfrak{q}}\nmid{\mathfrak{n}}$ and $\lambda_i^*({\mathfrak{n}}{\mathfrak{q}}) = \lambda_i^*({\mathfrak{n}})-1$ for ${\mathfrak{q}}\in\Sigma({\mathfrak{n}})$, $\#\Sigma({\mathfrak{n}})\leq h_0+\nu({\mathfrak{n}})$, and 
\[
\ker\left(\bigoplus_{{{\mathfrak{q}}\in\Sigma({\mathfrak{n}})}}\operatorname{loc}_{\mathfrak{q}} \colon 
H^1_{{\mathcal{F}}_i({\mathfrak{n}})}(G_{k}, A_i)\to \bigoplus_{{\mathfrak{q}}\in\Sigma({\mathfrak{n}})} H_{\operatorname{ur}}^1(G_{k_{\mathfrak{q}}}, A_i)\right)=0. 
\]
Define inductively $\mathcal{V}_0 := \{1\}$ and 
\[
\mathcal{V}_{s+1} :=
\bigcup_{\substack{
{\mathfrak{n}}\in\mathcal{V}_s\\
\lambda_i^*({\mathfrak{n}})>0}}
\{{\mathfrak{n}}{\mathfrak{q}} \mid {\mathfrak{q}}\in\Sigma({\mathfrak{n}})\} \subset {\mathcal{N}}_{i}. 
\]
Every ${\mathfrak{n}}\in\mathcal{V}_s$ satisfies $\nu({\mathfrak{n}})=s$ and
$\lambda_i^*({\mathfrak{n}})=\lambda_i^*(1)-s$.
In particular, $\mathcal{V}_s=\emptyset$ for $s>\lambda_i^*(1)$,
and every ${\mathfrak{n}}\in\mathcal{V}_{\lambda_i^*(1)}$ is a core vertex.
Since $\#\Sigma({\mathfrak{n}})\leq h_0+\lambda_i^*(1)$, we have $\#\mathcal{V}_{\lambda_i^*(1)}
\leq (h_0+\lambda_i^*(1))^{\lambda_i^*(1)}$. 
For each ${\mathfrak{n}}\in\mathcal{V}_{\lambda_i^*(1)}$,
Lemma~\ref{mu:graph:eight_d} gives a path
\[
P_{\mathfrak{n}}:\quad
{\mathfrak{m}}={\mathfrak{n}}_0-{\mathfrak{n}}_1-\cdots-{\mathfrak{n}}_{\ell_{\mathfrak{n}}}={\mathfrak{n}},
\qquad
\ell_{\mathfrak{n}}\leq 8\lambda_i^*(1).
\]
For each edge $e$ occurring in these paths, write its two
vertices as $\mathfrak{m}_e$ and $\mathfrak{m}_e\mathfrak{q}_e$,
where $\mathfrak{q}_e\nmid\mathfrak{m}_e$, and define
\[
\mathfrak{b}_e:=
\operatorname{Fitt}_{\Lambda_{K,i}}^0
\left(
H^1_{({\mathcal{F}}_{i,\mathfrak{q}_e}(\mathfrak{m}_e))^*}
(G_k,A_i^*(1))^*
\right).
\]
Set
\[
I_i:=
\prod_{{\mathfrak{n}}\in\mathcal{V}_{\lambda_i^*(1)}}
\prod_{e\in P_{\mathfrak{n}}}\mathfrak{b}_e.
\]
By \cite[Corollary~2.6]{BSSgeneral}, the kernels of both
$v_{\mathfrak{q}}$ and $\varphi_{\mathfrak{q}}$ are $\bigcap_{\Lambda_{K,i}}^r
H^1_{({\mathcal{F}}_i)_{\mathfrak{q}}({\mathfrak{n}})}(G_k,A_i)$. 
Since $\kappa_{\mathfrak{m}}=0$, the Kolyvagin system relations
$v_{\mathfrak{q}}(\kappa_{{\mathfrak{n}}{\mathfrak{q}}})=\varphi_{\mathfrak{q}}(\kappa_{\mathfrak{n}})$,
together with Lemma~\ref{mu:graph:edge_annihilator}(1),
applied successively along $P_{\mathfrak{n}}$, give
\[
\left(\prod_{e\in P_{\mathfrak{n}}}\mathfrak{b}_e\right)
\operatorname{Fitt}_{\Lambda_{K,i}}^0
({\mathcal{X}}_{K,i})^{\ell_{\mathfrak{n}}}\kappa_{\mathfrak{n}}=0
\]
for every ${\mathfrak{n}}\in\mathcal{V}_{\lambda_i^*(1)}$.
Hence we have
\[
I_i\operatorname{Fitt}_{\Lambda_{K,i}}^0
({\mathcal{X}}_{K,i})^{8\lambda_i^*(1)}\kappa_{\mathfrak{n}}=0
\]
for every ${\mathfrak{n}}\in\mathcal{V}_{\lambda_i^*(1)}$. 
Moreover, we have
\[
\sum_{{\mathfrak{n}}\in\mathcal{V}_{\lambda_i^*(1)}}\ell_{\mathfrak{n}}
\leq
8\lambda_i^*(1)(h_0+\lambda_i^*(1))^{\lambda_i^*(1)}
\leq N.
\]
By Lemma~\ref{mu:graph:edge_annihilator}(2), we have $\operatorname{Fitt}_{\overline{\Lambda}_i^\circ}^0
(\operatorname{Tor}_1^{\Lambda_{K,i}}
({\mathcal{X}}_{K,i},\overline{\Lambda}_i^\circ))
\subset \mathfrak{b}_e\overline{\Lambda}_i^\circ$ 
for every edge $e$ occurring in these paths. Consequently,
\[
\begin{aligned}
\operatorname{Fitt}_{\overline{\Lambda}_i^\circ}^0
(
\operatorname{Tor}_1^{\Lambda_{K,i}}
({\mathcal{X}}_{K,i},\overline{\Lambda}_i^\circ)
)^N \subset
\prod_{{\mathfrak{n}}\in\mathcal{V}_{\lambda_i^*(1)}}
\prod_{e\in P_{\mathfrak{n}}}\mathfrak{b}_e\overline{\Lambda}_i^\circ
=I_i\overline{\Lambda}_i^\circ.
\end{aligned}
\]
We next prove, by descending induction on $s$, that
\[
I_i\operatorname{Fitt}_{\Lambda_{K,i}}^0
({\mathcal{X}}_{K,i})^{8\lambda_i^*(1)}\kappa_{\mathfrak{n}}=0
\]
for every ${\mathfrak{n}}\in\mathcal{V}_s$ with $0\leq s\leq\lambda_i^*(1)$.
The assertion holds for $s=\lambda_i^*(1)$ by the above argument. 
Let ${\mathfrak{n}}\in\mathcal{V}_s$ with $s<\lambda_i^*(1)$ and suppose
that the assertion holds for every ideal in $\mathcal{V}_{s+1}$.
If $\Sigma({\mathfrak{n}})=\emptyset$, then
$H^1_{{\mathcal{F}}_i({\mathfrak{n}})}(G_k,A_i)=0$ by
Lemma~\ref{mu:graph:detectors}, and hence $\kappa_{\mathfrak{n}}=0$. 
Suppose therefore that $\Sigma({\mathfrak{n}})\neq\emptyset$.
Since ${\mathfrak{n}}{\mathfrak{q}}\in\mathcal{V}_{s+1}$ for every
${\mathfrak{q}}\in\Sigma({\mathfrak{n}})$, the Kolyvagin system relations and the
induction hypothesis imply that
\[
I_i\operatorname{Fitt}_{\Lambda_{K,i}}^0
({\mathcal{X}}_{K,i})^{8\lambda_i^*(1)}\kappa_{\mathfrak{n}}
\subset
\bigcap_{{\mathfrak{q}}\in\Sigma({\mathfrak{n}})}\ker(\varphi_{\mathfrak{q}}).
\]
By \cite[Corollary~2.6]{BSSgeneral} and
Lemma~\ref{mu:graph:detectors}, we have
\[
\bigcap_{{\mathfrak{q}}\in\Sigma({\mathfrak{n}})}\ker(\varphi_{\mathfrak{q}})
=
\bigcap_{\Lambda_{K,i}}^r
\ker\biggl(
H^1_{{\mathcal{F}}_i({\mathfrak{n}})}(G_k,A_i)
\to
\bigoplus_{{\mathfrak{q}}\in\Sigma({\mathfrak{n}})}
H^1_{\mathrm{ur}}(G_{k_{\mathfrak{q}}},A_i)
\biggr)
=0.
\]
This completes the induction. Taking ${\mathfrak{n}}=1$ proves the assertion. 
\end{proof}

\subsection{Proof of Theorem~\ref{mu:thm:main}}\label{mu:sec:main-proof}

\begin{proposition}\label{mu:prop:finite-comparison}
Let $(c_{K})_{K \in \Omega} \in \operatorname{ES}_{r}(T)$ and $x\in\operatorname{Fitt}_{\Lambda_K}^0({\mathcal{X}}_K)$.  
Let $N$ be the exponent of Proposition~\ref{mu:graph:ideal_induction}. 
Define 
\[
\mathfrak{a} := \{a\in\Lambda_K \mid ax^{N+1}c_K
                          \in x^N\operatorname{im}({\mathcal{E}}_K)\}.
\]
Then one has
\[
 \bigl(x\operatorname{Fitt}_{\overline{\Lambda}^{\circ}}^0(\operatorname{Tor}_1^{\Lambda_K}({\mathcal{X}}_K,\overline{\Lambda}^{\circ}))\bigr)^{N+1}
 \subset \mathfrak{a}\overline{\Lambda}^{\circ} .
\] 
\end{proposition}
\begin{proof}
Fix $i\geq1$. 
By Lemma~\ref{mu:graph:existence}(1), 
choose ${\mathfrak{m}} \in \mathcal{N}_{i}$ with $\lambda_{i}^{*}({\mathfrak{m}}) = 0$ and $\nu({\mathfrak{m}}) = \lambda_{i}^{*}(1)$.  
Let $I_i$ be an ideal of $\Lambda_{K,i}$ as in 
Proposition~\ref{mu:graph:ideal_induction}. 
Let $\kappa  \in \operatorname{KS}_r(A_i, {\mathcal{F}}_i, {\mathcal{Q}}_i)$ be a Kolyvagin system with $\kappa_{1} = \operatorname{pr}_{i}(c_K)$. 
By Proposition \ref{mu:prop:stark_lifting}, 
for every $z\in\operatorname{Fitt}_{\Lambda_{K,i}}^0
(H^1_{{\mathcal{F}}_i({\mathfrak{m}})^*}(G_{k},A_i^*(1))^*)$,  there exists $\kappa'
\in\operatorname{KS}_r(A_i,{\mathcal{F}}_i,{\mathcal{Q}}_i)$ such that $\kappa_{\mathfrak{m}}'
=
zx\kappa_{{\mathfrak{m}}}$ and $\kappa_{1}' \in \operatorname{pr}_{i}(\operatorname{im}({\mathcal{E}}_{K}))$. 
Applying Proposition~\ref{mu:graph:ideal_induction} to $\kappa'-zx\kappa$, 
for any $a\in I_i$, one has 
\[
 azx^{N+1}\operatorname{pr}_{i}(c_{K}) = azx^{N+1}\kappa_1=ax^N\kappa_1'
                  \in x^N\operatorname{pr}_{i}(\operatorname{im}({\mathcal{E}}_{K})).
\]
It follows that  
\[
\operatorname{Fitt}_{\Lambda_{K,i}}^0
(H^1_{{\mathcal{F}}_i({\mathfrak{m}})^*}(G_{k},A_i^*(1))^*) \cdot I_i \subset \mathfrak{a}_i :=  \{a\in\Lambda_{K,i} \mid ax^{N+1}\operatorname{pr}_i(c_K)
                         \in x^N\operatorname{pr}_{i}(\operatorname{im}({\mathcal{E}}_{K}))\}. 
\]
Hence Lemma \ref{mu:lem:tor-comparison} and Proposition~\ref{mu:graph:ideal_induction}  give 
\[
\operatorname{Fitt}_{\overline{\Lambda}^{\circ}_{i}}^0(\operatorname{Tor}_1^{\Lambda_{K,i}}({\mathcal{X}}_{K,i},\overline{\Lambda}^{\circ}_{i}))^{N+1}
                  \subset \mathfrak{a}_{i} \overline{\Lambda}^{\circ}_{i}. 
\]
Since $ \bigcap_{\Lambda_K}^r H^1(G_{k,S_K},{\mathbb{T}}_K) = \varprojlim_i\bigcap_{\Lambda_{K,i}}^r H^1(G_{k,S_K},A_i)$ by Propositions \ref{prop:determinant_to_exterior_bidual}(1) and \ref{prop:perf-global}, one has
\[
\varprojlim_i x^N \operatorname{pr}_{i}(\operatorname{im}({\mathcal{E}}_{K}))=x^N\operatorname{im}({\mathcal{E}}_K) \qquad \text{and} \qquad 
\varprojlim_i\mathfrak{a}_i=\mathfrak{a}.
\]
Hence Lemma~\ref{mu:lem:tor_limit_proof} gives
\[
 \bigl(x\operatorname{Fitt}_{\overline{\Lambda}^{\circ}}^0
 (\operatorname{Tor}_1^{\Lambda_K}({\mathcal{X}}_K,\overline{\Lambda}^{\circ}))\bigr)^{N+1}
 \subset \varprojlim_i\mathfrak{a}_i\overline{\Lambda}^{\circ}_i=\mathfrak{a}\overline{\Lambda}^{\circ} .
\]
\end{proof}

\begin{proof}[{Proof of Theorem~\ref{mu:thm:main}}]
By Lemma~\ref{mu:lem:X}, one can take 
$x\in\operatorname{Fitt}_{\Lambda_K}^0({\mathcal{X}}_K)\setminus\mathfrak{P}_K$
and use the exponent $N$ of Proposition~\ref{mu:graph:ideal_induction}.
Define 
\[
 \mathfrak{a} := \{a\in\Lambda_K \mid ax^{N+1}c_K
                          \in x^N\operatorname{im}({\mathcal{E}}_K)\}
\]
as in Proposition \ref{mu:prop:finite-comparison}. 
Since $x\notin\mathfrak{P}_K$ and $\overline{\Lambda}^{\circ}=\Lambda_K/\mathfrak{P}_K$ is a domain,
Lemma~\ref{mu:lem:Y} and Proposition~\ref{mu:prop:finite-comparison} give
\[
 0\ne\bigl(x\operatorname{Fitt}_{\overline{\Lambda}^{\circ}}^0
 (\operatorname{Tor}_1^{\Lambda_K}({\mathcal{X}}_K,\overline{\Lambda}^{\circ}))\bigr)^{N+1}
 \subset \mathfrak{a}\overline{\Lambda}^{\circ}.
\]
Thus $\mathfrak{a}\not\subset\mathfrak{P}_K$. Take $a\in\mathfrak{a}\setminus\mathfrak{P}_K$.
Then $ax^{N+1}c_K\in x^N\operatorname{im}({\mathcal{E}}_K)$.
Since $a,x\notin\mathfrak{P}_K$ and $\mathfrak{p}_K\subset\mathfrak{P}_K$, one has
$c_K\in\operatorname{im}({\mathcal{E}}_K)_{\mathfrak{p}_K}$.
\end{proof}

\section{Applications} 

In this section, we give examples in which the hypotheses of
Theorems~\ref{thm:structure_of_the_module_of_euler_systems}
and~\ref{mu:thm:structure} are satisfied and discuss
applications of these theorems.

First, we give a criterion for a higher rank Euler system to be a basis of $\mathrm{ES}_r(T)$. 

\begin{proposition}\label{prop:criterion}
Suppose that the hypotheses of either
Theorem~\ref{thm:structure_of_the_module_of_euler_systems}
or Theorem~\ref{mu:thm:structure} hold.
Then an Euler system $(e_K)_{K\in\Omega}\in\operatorname{ES}_r(T)$
is a $\Lambda_{\mathcal{K}}$-basis if and only if 
\[
\operatorname{Char}_{\Lambda}\left(
\frac{\bigcap_{\Lambda}^{r}H^1(G_{k,S},\mathbb{T})}
{\Lambda e_k}
\right) = \operatorname{Char}_{\Lambda}
(H^2_0(G_{k,S},\mathbb{T}))
\times
\frac{\prod_{\mathfrak q\in S_{\mathrm{ram}}(k_\infty/k)}
\operatorname{Char}_{\Lambda}
(H^2(G_{k_{\mathfrak q}},\mathbb{T}))
}{
\operatorname{Char}_{\Lambda}
(H^0(G_{k_{\infty}}, T^{\vee}(1))^\vee)}. 
\]    
Here $(-)^{\vee} := \operatorname{Hom}(-, \mathbb{Q}_{p}/\mathbb{Z}_{p})$ denotes the Pontryagin dual. 
\end{proposition}

\begin{proof}
Let $(d_{K})_{K\in\Omega} \in \Delta_{\mathcal{K}}(T)$ be a basis. 
By Theorems~\ref{thm:structure_of_the_module_of_euler_systems}
and~\ref{mu:thm:structure}, $\mathrm{ES}_r(T)$ is free of rank 1 over
$\Lambda_{\mathcal{K}}$ and there is an element $\alpha = (\alpha_{K})_{K\in\Omega} \in \Lambda_{\mathcal{K}}$ such that 
\[
(e_{K})_{K\in \Omega} = F_{T}^{-1}\alpha \cdot \mathcal{E}((d_{K})_{K\in\Omega}). 
\]
Here $F_{T} := \prod_{{\mathfrak{q}}\in S\setminus S_{\mathrm{ram}}(k_{\infty}/k)}P_{\mathfrak{q}}(\mathrm{Fr}_{\mathfrak{q}}^{-1})$. 
Thus, it suffices to give a necessary and sufficient condition for $\alpha$ to be a unit.
Since $\Lambda_{\mathcal{K}}$ is a local ring, $\alpha$ is a unit if and only if $\alpha_k$ is a unit. 
It follows from Proposition \ref{prop:determinant_euler_system_controls_H^2} that 
\begin{align*}
    \operatorname{ind}(e_{k})^{**} = F_T^{-1}\alpha_{k} \cdot \operatorname{Char}_{\Lambda}
(H^2(G_{k,S},\mathbb{T})). 
\end{align*}
By Hypothesis \ref{hyp_tors}, the $\Lambda$-module $\bigcap_{\Lambda}^{r}H^1(G_{k,S},\mathbb{T})$ is torsion-free $\Lambda$-module of rank 1. 
Since $\Lambda$ is a regular ring, one has 
\[
    \operatorname{ind}(e_{k})^{**} = \operatorname{Char}_{\Lambda}\left(
\frac{\bigcap_{\Lambda}^{r}H^1(G_{k,S},\mathbb{T})}
{\Lambda c_k}
\right). 
\]
By the definition of the fine Selmer group $H^2_0(G_{k,S},\mathbb{T})$, global duality gives an exact sequence 
\begin{align*}
    0 \to H^2_0(G_{k,S},\mathbb{T}) \to H^2(G_{k,S},\mathbb{T}) \to \bigoplus_{\mathfrak{q} \in S} H^2(G_{k_{\mathfrak{q}}},\mathbb{T}) \to 
    H^0(G_{k_{\infty}}, T^{\vee}(1))^\vee \to 0. 
\end{align*}
Thus 
\[
\operatorname{Char}_{\Lambda}\left(
\frac{\bigcap_{\Lambda}^{r}H^1(G_{k,S},\mathbb{T})}
{\Lambda c_k}
\right) = \alpha_{k} \cdot \operatorname{Char}_{\Lambda}
(H^2_0(G_{k,S},\mathbb{T}))\times
\frac{\prod_{\mathfrak q\in S_{\mathrm{ram}}(k_\infty/k)}
\operatorname{Char}_{\Lambda}
(H^2(G_{k_{\mathfrak q}},\mathbb{T}))
}{
\operatorname{Char}_{\Lambda}
(H^0(G_{k_{\infty}}, T^{\vee}(1))^\vee)}. 
\]
Since all the characteristic ideals on the right-hand side are nonzero, we obtain the desired criterion. 
\end{proof}

\begin{remark}\label{rem:basis-elliptic}
    Let $E$ be an elliptic curve over $\mathbb{Q}$ and suppose that $k=\mathbb{Q}$, $k_{\infty}$ is the cyclotomic $\mathbb{Z}_{p}$-extension, $T := T_{p}(E)$, $S := \{p\} \cup S_{\mathrm{ram}}(T)$.  
In this case, we have natural identifications
\[
\mathbf{H}^1(T)=H^1(G_{k,S},\mathbb{T}),\qquad
\mathbf{H}^2(T)_0=H^2_0(G_{k,S},\mathbb{T}),
\]
where $\mathbf{H}^1(T)$ and $\mathbf{H}^2(T)_0$
are defined in \cite[\S12.2]{Kato2004} and
\cite[Theorem~13.4]{Kato2004}, respectively. 
Under the hypotheses of Proposition~\ref{prop:criterion},
we deduce from Proposition~\ref{prop:criterion}, using the
notation of \cite{Kato2004}, that
$(e_K)_{K\in\Omega}\in\operatorname{ES}_{1}(T)$
is a basis if and only if
\[
\operatorname{Char}_{\Lambda}(\mathbf{H}^1(T)/\Lambda e_k)
=
\operatorname{Char}_{\Lambda}(\mathbf{H}^2(T)).
\] 
In other words, $(e_K)_{K\in\Omega}$ is a basis of $\operatorname{ES}_{1}(T)$
if and only if $e_{k}$ satisfies an equality of the same form as
the Iwasawa main conjecture without $p$-adic $L$-functions
\cite[Conjecture~12.10]{Kato2004}. 
In particular, the Iwasawa main conjecture for $E$ implies that
Kato's Euler system $(c^{\mathrm{Kato}}_K)_{K\in\Omega}$,
where $c^{\mathrm{Kato}}_K$ interpolates
$(S_{\mathrm{ram}}(K/\mathbb{Q})\cup\{p\})$-imprimitive
$L$-values for each $K\in\Omega$, is a basis of
$\operatorname{ES}_1(T)$.
\end{remark}

\subsection{Characters}

\begin{corollary}\label{cor:char-mu}
Suppose that $k$ is a CM field which is abelian over $\mathbb{Q}$
and that $k_\infty$ is the compositum of all ${\mathbb{Z}}_p$-extensions
of $k$. 
If $T = \mathbb{Z}_{p}(1)$, then $r = [k:\mathbb{Q}]/2$, and 
$\mathrm{ES}_r({\mathbb{Z}}_p(1))$ is free of rank 1 over $\Lambda_{\mathcal{K}}$. 
Moreover, if $S = S_{p}(k)$, then $\mathcal{E} \colon \Delta_{{\mathcal{K}}}(\mathbb{Z}_{p}(1)) \stackrel{\sim}{\to} \mathrm{ES}_r({\mathbb{Z}}_p(1))$ is an isomorphism. 
\end{corollary}
\begin{proof}
Since $\operatorname{rank}_{\mathbb{Z}_p}\operatorname{Gal}(k_{\infty}/k) = 1+[k:\mathbb{Q}]/2 \geq 2$,  Hypotheses
 \ref{hyp_k_infty} and  \ref{hyp_red} hold. 
Hypothesis~\ref{hyp_V_infty} is satisfied by taking $\tau_\rho=1$. 
Hypotheses \ref{hyp_tors} and \ref{hyp_mu=0} follow from  the theorem of Ferrero and Washington
\cite{FerreroWashington1979} by Remark \ref{remark:tors-mu}. 
Thus all the hypotheses of Theorem~\ref{thm:structure_of_the_module_of_euler_systems} are satisfied.  
Since $F_{\mathbb{Z}_{p}(1)} = 1$ if $S = S_{p}(k)$, this corollary follows from Theorem~\ref{thm:structure_of_the_module_of_euler_systems}. 
\end{proof}

\begin{corollary}
    Let $\eta \colon G_k\to{\mathcal{O}}^\times$ be a character of finite order prime to $p$.  
Let $k_{\infty}$ be  the compositum of all ${\mathbb{Z}}_p$-extensions
of $k$. 
Suppose that 
\begin{itemize}
    \item $\eta \neq 1, \omega$, where $\omega$ is the Teichm\"uller character. 
    \item $r:=r_2(k) + \#\{v \mid \text{$v$ is a real place and $\eta(G_{k_{v}})=1$}\} > 0$. 
\end{itemize}
Then $\mathrm{ES}_r({\mathcal{O}}(1) \otimes \eta^{-1})$ is free of rank 1 over $\Lambda_{\mathcal{K}}$. 
Moreover, if $S = S_{p}(k) \cup S_{\mathrm{ram}}(\eta)$, then $\mathcal{E} \colon \Delta_{{\mathcal{K}}}({\mathcal{O}}(1) \otimes \eta^{-1}) \stackrel{\sim}{\to} \mathrm{ES}_r({\mathcal{O}}(1) \otimes \eta^{-1})$ is an isomorphism. 
\end{corollary}
\begin{proof}
    Taking $\tau_{\rho} = 1$ verifies Hypothesis \ref{hyp_V_infty}. 
    Hypothesis  \ref{hyp_tors} is well-known; see \cite[Corollary~4.8(i)]{Venjakob2003}. 
    Hypothesis~\ref{mu:hyp:arithmetic}(ii) holds with $\tau_K=1$, and Hypothesis~\ref{mu:hyp:arithmetic}(iii) follows from \cite[Lemma~5.4]{bss3}. 
    Then all  the hypotheses of Theorem \ref{mu:thm:structure} are satisfied. 
    Hence this corollary follows from Theorem  \ref{mu:thm:structure} since $F_{{\mathcal{O}}(1) \otimes \eta^{-1}} = 1$ if $S = S_{p}(k) \cup S_{\mathrm{ram}}(\eta)$. 
\end{proof}

\subsection{Elliptic curves}

\begin{corollary}
Let $E$ be an elliptic curve over $\mathbb{Q}$ without complex
multiplication. 
Let $k$ be an abelian extension of $\mathbb{Q}$ and let $k_\infty$ be the compositum of all ${\mathbb{Z}}_p$-extensions of $k$. 
Suppose that 
\begin{itemize}
    \item $E[p]$ is reducible as an
$\mathbb{F}_p[G_{\mathbb{Q}}]$-module. 
\item If $k$ is totally real, then $E(k)[p]=0$.
\end{itemize}
Then $r = [k:\mathbb{Q}]$, and $\mathrm{ES}_r(T_p(E))$ is free of rank 1 over $\Lambda_{\mathcal{K}}$.
\end{corollary}

\begin{proof}
If $k$ is totally real, then $E(k)[p]=0$ by assumption.
Otherwise, we have $ \operatorname{rank}_{\mathbb{Z}_p}
 \operatorname{Gal}(k_\infty/k) \geq r_2(k)+1 \geq 2$. 
Thus Hypothesis~\ref{hyp_red} holds in either case. 

By Serre's open image theorem, the image of $G_k$ in
$\operatorname{Aut}_{{\mathbb{Z}}_p}(T_{p}(E))$ is open.
Since $E_K/k$ is metabelian for every $K\in\Omega$, the image of $G_{E_K}$ contains the matrices $\begin{pmatrix}
1&p^m\\
0&1
\end{pmatrix}$ and $\begin{pmatrix}
1&0\\
p^m&1
\end{pmatrix}$ 
for some integer $m>0$, since the second derived subgroup of the image of $G_k$ is open in $\mathrm{SL}_2(\mathbb{Z}_p)$.
Hence Hypothesis~\ref{hyp_V_infty} holds.

Since $E[p]$ is reducible as a $G_{\mathbb{Q}}$-module,
the field $k(E[p]^{\mathrm{ss}})$ is abelian over $\mathbb{Q}$. 
Hence its cyclotomic $\mu$-invariant vanishes by the theorem
of Ferrero and Washington \cite{FerreroWashington1979}.
Since $k(E[p])/k(E[p]^{\mathrm{ss}})$ is a Galois extension
of $p$-power degree, it follows from
\cite[Lemma~4.6(4) and Proposition~4.10(1)]{SujathaWitte2018}
that the cyclotomic $\mu$-invariant of $k(E[p])$ also vanishes.
Hence Hypotheses~\ref{hyp_tors} and \ref{hyp_mu=0} hold
by Remark~\ref{remark:tors-mu}. 

Therefore, Theorem~\ref{thm:structure_of_the_module_of_euler_systems}
implies that $\mathrm{ES}_r(T_{p}(E))$ is free of rank 1 over
$\Lambda_{\mathcal{K}}$. 
\end{proof}

\begin{corollary}\label{cor:elliptic-wmu}
Let $E$ be an elliptic curve over $\mathbb{Q}$ such that  $G_{\mathbb{Q}} \to \operatorname{Aut}(T_{p}(E))$ is surjective. 
Let $k=\mathbb{Q}$ and let $k_\infty/k$ be the cyclotomic
$\mathbb{Z}_p$-extension. 
Then $\mathrm{ES}_1(T_p(E))$ is free of rank 1 over $\Lambda_{\mathcal{K}}$. 
\end{corollary}

\begin{proof}
Since $E_K/k$ is abelian and $[\mathrm{GL}_2(\mathbb{Z}_p), \mathrm{GL}_2(\mathbb{Z}_p)] = \mathrm{SL}_2(\mathbb{Z}_p)$, one has 
$\mathrm{SL}_2(\mathbb{Z}_p) \subset \operatorname{im}(G_{E_K} \to \operatorname{Aut}(T_{p}(E)))$ for every $K\in\Omega$. 
Parts (i) and (ii) of Hypothesis~\ref{mu:hyp:arithmetic} follow.
Hypothesis~\ref{mu:hyp:arithmetic}(iii) follows since $-I_{2}$ is central in $\operatorname{Gal}(\tilde{E}_k/k)=\mathrm{GL}_2(\mathbb{Z}_p)$ and acts by $-1$ on $E[p]\cong E[p]^*(1)$ (see the proof of \cite[Proposition 3.5.8]{rubinbook}). 
Since $K/\mathbb{Q}$ is abelian for every $K\in\Omega$,
Kato's theorem \cite[Theorem~12.4(1)]{Kato2004} implies that Hypothesis~\ref{hyp_tors} holds. 
Thus the assertions now follow from Theorem~\ref{mu:thm:structure}. 
\end{proof}

\begin{corollary}
Let $E$ be an elliptic curve over $\mathbb{Q}$ of conductor $N$.  
Let $p\geq 3$ be a prime of good ordinary reduction for $E$.
Suppose that $G_{\mathbb{Q}} \to \operatorname{Aut}(E[p])$ is surjective. 
Let $k$ be an imaginary quadratic field of odd discriminant
different from $-3$ in which every prime dividing $Np$ splits,
and let $k_\infty$ be the $\mathbb{Z}_p^2$-extension of $k$. 
Then $\mathrm{ES}_2(T_p(E))$ is free of rank 1 over $\Lambda_{\mathcal{K}}$. 
\end{corollary}

\begin{proof}
Since $\operatorname{Gal}(k_\infty/k)\cong\mathbb{Z}_p^2$,
Hypotheses~\ref{hyp_k_infty} and~\ref{hyp_red} hold. 
Since $\mathcal{O}_k^\times=\{\pm1\}$, $E_K/k$ is abelian for every $K\in\Omega$. 
Surjectivity of $G_{\mathbb{Q}} \to \operatorname{Aut}(E[p])$ implies that $E$ does not have complex multiplication.
By Serre's open image theorem, $\operatorname{im}(G_{E_{K}} \to \operatorname{Aut}(T_{p}(E)))$ contains an open subgroup of $\mathrm{SL}_2(\mathbb{Z}_p)$.  
Thus Hypothesis~\ref{hyp_V_infty} is satisfied.

Let $k_{\mathrm{ac}}$ denote the anticyclotomic
$\mathbb{Z}_p$-extension of $k$. 
By \cite[Theorem~4.2.1(b) and Proposition~4.2.2]
{BurungaleCastellaSkinner2025}, the Pontryagin dual of the Greenberg Selmer group
over $k_{\mathrm{ac}}$, defined by the full local
condition at one prime above $p$ and the zero local
condition at the other prime, is finitely
generated over $\mathbb{Z}_p$. 
It follows that  $H^2(G_{k,S},{\mathbb{T}})_{\mathfrak{p}_k}=0$. 
Therefore, by Corollary~\ref{cor:global_mu=0},  Hypotheses \ref{hyp_tors} and \ref{hyp_mu=0} are satisfied.

The assertions now follow from Theorem~\ref{thm:structure_of_the_module_of_euler_systems}. 
\end{proof}

\begin{remark}
Several of the applications to elliptic curves presented here
can be generalized to modular forms and abelian varieties.
For the sake of simplicity in the formulation of the hypotheses
and results, we do not discuss all such generalizations here. 
\end{remark}

\subsection{Image of the homomorphism
  \texorpdfstring{$\operatorname{ES}_{r}(T) \to \operatorname{KS}_{r}(T, \mathcal{{\mathcal{F}}}_{\operatorname{can}})$}
  {ESr(T) -> KSr(T, F)}}

In this subsection, let $\mathcal{{\mathcal{F}}}_{\operatorname{can}}$ denote the canonical Selmer structure on $T$; see \cite[Definition 3.2.1]{MRkoly} for the definition of the canonical Selmer structure. 
Suppose that $r>0$ and that Hypothesis~\ref{hyp} holds.  
By \cite[Corollary 6.16]{BSSgeneral}, we have a homomorphism 
\[
\mathcal{D} \colon \operatorname{ES}_{r}(T) \to \operatorname{KS}_{r}(T, \mathcal{{\mathcal{F}}}_{\operatorname{can}}) := \varprojlim_{n>0} \operatorname{KS}_{r}(T/p^nT, \mathcal{{\mathcal{F}}}_{\operatorname{can}}). 
\]
Note that the assumption in \cite[Hypothesis 6.14]{BSSgeneral}
can be removed by the character-twisting argument used in the
proof of Proposition~\ref{mu:prop:derivatives}.
Moreover, there is a commutative diagram entirely analogous
to the one in Proposition~\ref{mu:prop:determinant_transport}.

\begin{proposition}\label{prop:image_of_determinat_module_in_Stark_systems}
Suppose that $r>0$ and that Hypothesis~\ref{mu:hyp:arithmetic} holds. 
If $H^2(G_{k_{\mathfrak{q}}},T)$ is finite for every prime $\mathfrak{q}\in S$, then
\[
\mathcal{D}(\mathcal{E}(\Delta_{{\mathcal{K}}}(T)))
 = \Biggl(\prod_{{\mathfrak{q}}\in S}\mathrm{Fitt}_{{\mathcal{O}}}^0(H^2(G_{k_{\mathfrak{q}}},T))\Biggr)\cdot
\mathrm{KS}_r(T,{\mathcal{F}}_{\mathrm{can}}).
\]    
\end{proposition}

\begin{proof}
It follows from \cite[Theorem 5.28(i)]{BSSgeneral} that $\operatorname{Reg}_{r} \colon \operatorname{SS}_r(T, \mathcal{F}_{\mathrm{can}}) \stackrel{\sim}{\to} \operatorname{KS}_r(T, \mathcal{F}_{\mathrm{can}})$ is an isomorphism. 
As mentioned above, there is a commutative diagram entirely
analogous to the one in Proposition~\ref{mu:prop:determinant_transport}.
It follows that the homomorphism $\mathcal{D}\circ\mathcal{E}$
factors through the isomorphism $\operatorname{Reg}_{r}$. 
Therefore,  it suffices to prove that, for any integer $n>0$, the image of the homomorphism 
\[
\Theta_{n} \colon \Delta_{{\mathcal{K}}}(T) \to \operatorname{SS}_{r}(T/p^nT, {\mathcal{F}}_{\mathrm{can}})
\]
is $\bigl(\prod_{{\mathfrak{q}}\in S}\mathrm{Fitt}_{{\mathcal{O}}}^0(H^2(G_{k_{\mathfrak{q}}},T))\bigr)\cdot
\operatorname{SS}_{r}(T/p^nT, {\mathcal{F}}_{\mathrm{can}})$. 

We first recall the construction of the homomorphism $\Theta_{n}$. 
Note that $\operatorname{SS}_{r}(T/p^nT, {\mathcal{F}}_{\mathrm{can}}) \subset \prod_{{\mathfrak{n}} \in \mathcal{N}_{n}}\bigcap^{r+\nu({\mathfrak{n}})}_{{\mathcal{O}}/(p^n)}H^1(G_{k, S({\mathfrak{n}})}, T/p^nT)$. 
Here $S({\mathfrak{n}}) := S \cup \{{\mathfrak{q}} \mid {\mathfrak{n}}\}$ and $\mathcal{N}_{n}$ is a certain infinite set of squarefree ideals of $k$ as in Section \ref{mu:sec:preliminaries}. 
For any squarefree ideal ${\mathfrak{n}} \in \mathcal{N}_{n}$, put 
\[
C_{n}^{{\mathfrak{n}}} := \operatorname{Cone}\bigl(
{\mathbf{R}\Gamma}(G_{k,S({\mathfrak{n}})}, T/p^nT)[1]
\to
\bigoplus_{{\mathfrak{q}}\mid{\mathfrak{n}}}H^2(G_{k_{\mathfrak{q}}},T/p^nT)[-1]
\bigr)[-1]. 
\]
Since $C_{n}^{{\mathfrak{n}}}$ is a perfect complex of amplitude $[0,1]$ and $\chi(C_{n}^{{\mathfrak{n}}}) = r + \nu({\mathfrak{n}})$ (see Lemma \ref{mu:lem:boundary_removed}),  Proposition \ref{prop:determinant_to_exterior_bidual}(2) gives a homomorphism 
\[
\tilde{\Theta}_{n, {\mathfrak{n}}} \colon \det(C_{n}^{{\mathfrak{n}}}) \to \bigcap^{r+\nu({\mathfrak{n}})}_{{\mathcal{O}}/(p^n)} H^0(C_{n}^{{\mathfrak{n}}}) = \bigcap^{r+\nu({\mathfrak{n}})}_{{\mathcal{O}}/(p^n)}H^1(G_{k, S({\mathfrak{n}})}, T/p^nT). 
\]
The homomorphisms $\tilde{\Theta}_{n, {\mathfrak{n}}}$  define the homomorphism  
\[
\Theta_{n} \colon \Delta_{{\mathcal{K}}}(T) \twoheadrightarrow \varprojlim_{{\mathfrak{n}} \in {\mathcal{N}}_{n}}\det(C_{n}^{{\mathfrak{n}}}) \xrightarrow{\prod \tilde{\Theta}_{n, {\mathfrak{n}}}} \prod_{{\mathfrak{n}} \in {\mathcal{N}}_{n}} \bigcap^{r+\nu({\mathfrak{n}})}_{{\mathcal{O}}/(p^n)}H^1(G_{k, S({\mathfrak{n}})}, T/p^nT). 
\]
Let  $\mathfrak{n} \in \mathcal{N}_{n}$ be a squarefree ideal satisfying 
$H^1_{({\mathcal{F}}_{\mathrm{can}}^{{\mathfrak{n}}})^*}(G_{k}, (T/p^nT)^\vee(1))=0$. 
Then $H^1_{{\mathcal{F}}_{\mathrm{can}}^{{\mathfrak{n}}}}(G_{k}, T/p^nT)$ is a free ${\mathcal{O}}/(p^n)$-module of rank $r+\nu({\mathfrak{n}})$ and the projection map 
\[
\operatorname{SS}_{r}(T/p^nT, {\mathcal{F}}_{\mathrm{can}}) \stackrel{\sim}{\to} \bigcap^{r+\nu({\mathfrak{n}})}_{{\mathcal{O}}/(p^n)}H^1_{{\mathcal{F}}_{\mathrm{can}}^{{\mathfrak{n}}}}(G_{k}, T/p^nT)
\]
is an isomorphism (see \cite[Theorem 4.6(i)]{BSSgeneral}). 
Thus, by construction, it is enough to show that 
\[
\operatorname{im}(\tilde{\Theta}_{n, {\mathfrak{n}}}) = \Biggl(\prod_{{\mathfrak{q}}\in S}\mathrm{Fitt}_{{\mathcal{O}}}^0(H^2(G_{k_{\mathfrak{q}}},T))\Biggr)\cdot \bigcap^{r+\nu({\mathfrak{n}})}_{{\mathcal{O}}/(p^n)}H^1_{{\mathcal{F}}_{\mathrm{can}}^{{\mathfrak{n}}}}(G_{k}, T/p^nT). 
\]
Since $C_{n}^{{\mathfrak{n}}}$ has perfect amplitude in $[0,1]$,  we have the following commutative diagram with exact rows: 
\[
\xymatrix{
0 \ar[r] & H^1_{{\mathcal{F}}_{\rm can}^{\mathfrak{n}}}(G_{k}, T/p^n T) \ar[r] \ar@{^{(}->}[d] &  \ar@{=}[d] ({\mathcal{O}}/(p^n))^{s+r+\nu({\mathfrak{n}})} \ar[r] &  \ar[d]^-{g}  ({\mathcal{O}}/(p^n) )^{s} \ar[r] & 0
\\
0 \ar[r] & H^0(C_{n}^{{\mathfrak{n}}}) \ar[r] &  ({\mathcal{O}}/(p^n) )^{s+r+\nu({\mathfrak{n}})} \ar[r]^-{f} & ({\mathcal{O}}/(p^n))^{s} \ar[r] & H^1(C_{n}^{{\mathfrak{n}}}) \ar[r] & 0.
}
\]
Then the construction of the homomorphism $\tilde{\Theta}_{n, {\mathfrak{n}}}$ shows that 
\begin{align*}
  \mathrm{im}(\tilde{\Theta}_{n, {\mathfrak{n}}})
= \det(g) \cdot
     \bigcap^{r+\nu({\mathfrak{n}})}_{{\mathcal{O}}/(p^n)}H^1_{{\mathcal{F}}_{\mathrm{can}}^{{\mathfrak{n}}}}(G_{k}, T/p^nT)
= \operatorname{Fitt}^{0}_{{\mathcal{O}}/(p^n)}(H^1(C_{n}^{{\mathfrak{n}}})) \cdot
     \bigcap^{r + \nu({\mathfrak{n}})}_{{\mathcal{O}}/(p^n)}
     H^{1}_{{\mathcal{F}}_{\rm can}^{{\mathfrak{n}}}}(G_k, T/p^n T). 
\end{align*}
It follows from $H^1_{({\mathcal{F}}_{\mathrm{can}}^{{\mathfrak{n}}})^*}(G_{k}, (T/p^nT)^*(1))=0$ 
that $H^1(C_{n}^{{\mathfrak{n}}}) \stackrel{\sim}{\to} \bigoplus_{{\mathfrak{q}} \in S}H^2(G_{k_{\mathfrak{q}}},T/p^nT)$ (see Lemma \ref{mu:lem:boundary_removed}). 
Since $\operatorname{Fitt}^{0}_{{\mathcal{O}}/(p^n)}(H^2(G_{k_{\mathfrak{q}}},T/p^nT)) = \operatorname{Fitt}^{0}_{{\mathcal{O}}}(H^2(G_{k_{\mathfrak{q}}},T)) \cdot {\mathcal{O}}/(p^n)$ for any prime ${\mathfrak{q}}$, we obtain 
$\mathrm{im}(\tilde{\Theta}_{n, {\mathfrak{n}}}) = \bigl(\prod_{{\mathfrak{q}}\in S}\mathrm{Fitt}_{{\mathcal{O}}}^0(H^2(G_{k_{\mathfrak{q}}},T))\bigr)\cdot \bigcap^{r+\nu({\mathfrak{n}})}_{{\mathcal{O}}/(p^n)}H^1_{{\mathcal{F}}_{\mathrm{can}}^{{\mathfrak{n}}}}(G_{k}, T/p^nT)$. 
\end{proof}

\begin{definition}
Define the Tamagawa ideal of $T$ by
\[
\operatorname{Tam}(T):= \prod_{{\mathfrak{q}}}
\mathrm{Fitt}_{{\mathcal{O}}}^0
\bigl(
H^1(I_{\mathfrak{q}},T^*(1))_{\mathrm{tors}}^{\mathrm{Fr}_{\mathfrak{q}}=1}
\bigr). 
\]    
\end{definition}

\begin{lemma}\label{lem:tamagawa}
Let ${\mathfrak{q}}$ be a prime of $k$.
If $H^0(G_{k_{\mathfrak{q}}},T^*(1))=0$, then $P_{\mathfrak{q}}(1) \neq 0$ and 
\[
\mathrm{Fitt}_{{\mathcal{O}}}^0
\bigl(
H^1(I_{\mathfrak{q}},T^*(1))_{\mathrm{tors}}^{\mathrm{Fr}_{\mathfrak{q}}=1}
\bigr) =
P_{\mathfrak{q}}(1)^{-1}
\operatorname{Fitt}_{{\mathcal{O}}}^0(H^2(G_{k_{\mathfrak{q}}},T)).
\]
\end{lemma}

\begin{proof}
    Since $H^0(G_{k_{\mathfrak{q}}},T^*(1))=0$, the endomorphism
$1-\mathrm{Fr}_{\mathfrak{q}}^{-1}$ on 
$(T^*(1))^{I_{\mathfrak{q}}}$ is injective. 
Hence $H^1_{\mathrm{ur}}(G_{k_{\mathfrak{q}}}, T^{*}(1))$ is torsion and $P_{\mathfrak{q}}(1) \neq 0$. 
Moreover, the exact sequence $0 \to H^1_{\mathrm{ur}}(G_{k_{\mathfrak{q}}}, T^{*}(1)) \to H^1(G_{k_{\mathfrak{q}}}, T^{*}(1)) \to H^1(I_{\mathfrak{q}}, T^{*}(1))^{\operatorname{Fr}_{\mathfrak{q}}=1} \to 0$ induces an exact sequence 
\[
0 \to H^1_{\mathrm{ur}}(G_{k_{\mathfrak{q}}}, T^{*}(1)) \to H^1(G_{k_{\mathfrak{q}}}, T^{*}(1))_{\mathrm{tors}} \to H^1(I_{\mathfrak{q}}, T^{*}(1))^{\operatorname{Fr}_{\mathfrak{q}}=1}_{\mathrm{tors}} \to 0. 
\]
Since $H^0(G_{k_{\mathfrak{q}}},T^*(1))=0$, local Tate duality gives $\mathrm{Fitt}_{{\mathcal{O}}}^0(H^1(G_{k_{\mathfrak{q}}}, T^{*}(1))_{\mathrm{tors}}) = \mathrm{Fitt}_{{\mathcal{O}}}^0(H^2(G_{k_{\mathfrak{q}}}, T))$. 
This completes the proof. 
\end{proof}

\begin{theorem}\label{thm:Kolyvagin_derivative_image}
Suppose that 
\begin{itemize}
    \item $r>0$, 
    \item $T\otimes_{\mathcal{O}} Q({\mathcal{O}})$ is irreducible as a
$Q({\mathcal{O}})[G_{k_\infty}]$-module, 
\item  Hypotheses \ref{hyp_tors} and \ref{mu:hyp:arithmetic} hold. 
\end{itemize}
 If  $H^2(G_{k_{\mathfrak{q}}},T)$ is finite for any prime $\mathfrak{q} \in S$, then 
 \[
 \operatorname{im}(\mathcal{D} \colon \mathrm{ES}_r(T) \to \operatorname{KS}_{r}(T, \mathcal{{\mathcal{F}}}_{\operatorname{can}}))
=\prod_{\mathfrak{q}\in S_{\mathrm{ram}}(k_{\infty}/k)}P_{\mathfrak{q}}(1)\cdot\operatorname{Tam}(T)\cdot\operatorname{KS}_{r}(T, \mathcal{{\mathcal{F}}}_{\operatorname{can}}).
\]
\end{theorem}
\begin{proof}
By Theorem \ref{intro:main}(ii),  $\mathrm{ES}_r(T)$ is free of rank 1 over $\Lambda_{\mathcal{K}}$ and ${\mathcal{E}}(\Delta_{\mathcal{K}}(T)) = F_{T} \cdot \mathrm{ES}_r(T)$. 
Here $F_{T} := \prod_{{\mathfrak{q}}\in S\setminus S_{\operatorname{ram}}(k_{\infty}/k)}P_{\mathfrak{q}}(\mathrm{Fr}_{\mathfrak{q}}^{-1})$. 
Hence Proposition \ref{prop:image_of_determinat_module_in_Stark_systems} shows that 
\[
\Biggl(\prod_{{\mathfrak{q}}\in S\setminus S_{\operatorname{ram}}(k_{\infty}/k)}P_{\mathfrak{q}}(1)\Biggr)\operatorname{im}(\mathcal{D})
={\mathcal{O}} \cdot \mathcal{D}(\mathcal{E}(\Delta_{{\mathcal{K}}}(T)) )
=\Biggl(\prod_{{\mathfrak{q}}\in S}
\mathrm{Fitt}_{{\mathcal{O}}}^0(H^2(G_{k_{\mathfrak{q}}},T))\Biggr)\operatorname{KS}_{r}(T, \mathcal{{\mathcal{F}}}_{\operatorname{can}}). 
\]
Finiteness of $H^2(G_{k_{\mathfrak{q}}},T)$ implies $P_{\mathfrak{q}}(1)\ne0$.
Hence it follows from Lemma \ref{lem:tamagawa} that 
\[
\operatorname{im}(\mathcal{D})
= \frac{\prod_{{\mathfrak{q}}\in S}
\mathrm{Fitt}_{{\mathcal{O}}}^0(H^2(G_{k_{\mathfrak{q}}},T))}{\prod_{{\mathfrak{q}}\in S\setminus S_{\operatorname{ram}}(k_{\infty}/k)}P_{\mathfrak{q}}(1)} \cdot \operatorname{KS}_{r}(T, \mathcal{{\mathcal{F}}}_{\operatorname{can}}) = \prod_{\mathfrak{q}\in S_{\mathrm{ram}}(k_{\infty}/k)}P_{\mathfrak{q}}(1) \cdot \operatorname{Tam}(T) \cdot \operatorname{KS}_{r}(T, \mathcal{{\mathcal{F}}}_{\operatorname{can}}). 
\]
\end{proof}

\bibliographystyle{amsalpha}
\bibliography{references}

\end{document}